\documentclass[11pt]{article}

\usepackage[T1]{fontenc}
\usepackage{lmodern}
\usepackage[a4paper,margin=1in]{geometry}
\usepackage{amsmath,amssymb,amsthm,mathtools}
\usepackage{microtype}
\usepackage{xcolor}
\usepackage[colorlinks=true,linkcolor=blue,citecolor=blue,urlcolor=blue]{hyperref}
\mathtoolsset{showonlyrefs}

\DeclareMathOperator{\PPP}{PPP}
\newtheorem{theorem}{Theorem}[section]
\newtheorem{proposition}[theorem]{Proposition}
\newtheorem{lemma}[theorem]{Lemma}
\newtheorem{corollary}[theorem]{Corollary}
\theoremstyle{definition}
\newtheorem{definition}[theorem]{Definition}

\theoremstyle{remark}
\newtheorem{remark}[theorem]{Remark}

\newcommand{\R}{{\mathbb R}}

\title{The Cauchy Distribution of Fixed-Denominator Dedekind Sums}
\author{Daniel El-Baz \and Andreas Str\"ombergsson\thanks{Str\"ombergsson was supported by the Knut and Alice Wallenberg Foundation and also by the Swedish Research Council Grant 2023-03411.} \and Hao Wu\thanks{Wu was supported by the Austrian Science Fund (FWF Grant DOI \href{https://doi.org/10.55776/PAT5120424}{10.55776/PAT5120424}).}}

\hypersetup{
  pdftitle={The Cauchy Distribution of Fixed-Denominator Dedekind Sums},
  pdfauthor={Daniel El-Baz, Andreas Str\"ombergsson, Hao Wu}
}
\date{}

\begin{document}

  \maketitle

  \begin{abstract}
  Let $a$ be chosen uniformly from the reduced residue classes modulo $Q$.
  We prove that the normalized
  Dedekind sum $2\pi D(a/Q)/\log Q$ converges in distribution to the
  standard Cauchy law. This refines Vardi's limit theorem (IMRN, 1993) by removing the averaging over
  denominators. We show that the point processes associated with the large
  digits in the continued fraction expansion converge to a Poisson point
  process. The key arithmetic tool is a power-saving estimate for bilinear
  forms in Kloosterman sums over short intervals, where we extend Shkredov's
  result for prime moduli (J. Number Theory, 2021) to arbitrary moduli. Concurrent independent work of Kim and Lee (arXiv:2612.32020) establishes fixed-denominator central limit theorems using closely related arithmetic estimates and a partially overlapping strategy.
\end{abstract}

\section{Introduction}
\label{sec:introduction}
The theory of continued fractions is widely used in many fields, such as dynamical systems, Diophantine approximations and discrepancy theory. One important aspect of these research interests is the study of the statistical properties of the digits in the continued fraction algorithm. The case of real numbers is extensively studied, and many results were developed over the past decades in the discrete case of Farey fractions. Here we focus on the case of fixed denominators.

Let
\[
  U_Q:=\bigl\{a\in\mathbb{Z}:1\leq a<Q,\ \gcd(a,Q)=1\bigr\}
  \qquad (Q\in\mathbb{Z}_{\geq2})
\]
denote the set of all integers $1 \leq a < Q$ which are coprime with $Q$. For $a\in U_Q$, let
\[
  \frac{a}{Q}=[0;a_1,\ldots,a_r]
\]
be its canonical regular continued-fraction expansion, where
$a_1,\ldots,a_{r-1}\in\mathbb{Z}_{\geq1}$ and $a_r\in\mathbb{Z}_{\geq2}$. Our main object of study is the following alternating sum:
\begin{equation}\label{eq:alternating-sum}
  S_{\mathrm{alt}}\!\left(\frac{a}{Q}\right)
  :=\sum_{i=1}^r(-1)^i a_i.
\end{equation}

This alternating sum is closely related to the classical Dedekind sums in analytic number theory:
\[
  D\!\left(\frac{a}{Q}\right)
  :=\sum_{b=1}^{Q-1}
    \left(\frac{b}{Q}-\frac12\right)
    \left(\left\{\frac{ab}{Q}\right\}-\frac12\right),
  \qquad a\in U_Q,
\]
where $\{x\}:=x-\lfloor x\rfloor$ denotes the fractional part of $x$.
We refer interested readers to Rademacher--Grosswald \cite{RademacherGrosswald1972}.

The precise relation is given by the Barkan--Hickerson identity \cite{Barkan1977,Hickerson1977}:
\[
  D\!\left(\frac{a}{Q}\right)
  =\frac{(-1)^r-1}{8}
   +\frac{1}{12}\left(
      \frac{a}{Q}
      -(-1)^r[0;a_r,a_{r-1},\ldots,a_1]
      -S_{\mathrm{alt}}\!\left(\frac{a}{Q}\right)
    \right).
\]
In particular,
\begin{equation}\label{eq:dedekind-identity}
  D\!\left(\frac{a}{Q}\right)
  =-\frac{1}{12}S_{\mathrm{alt}}\!\left(\frac{a}{Q}\right)+O(1),
\end{equation}
where the implied constant is absolute.

Our first theorem is the following Cauchy limiting distribution for Dedekind sums with fixed denominators.
\begin{theorem}\label{thm:cauchy-limit}
  Let $Q\to\infty$ through the positive integers,
  and let $a$ be uniformly distributed on $U_Q$.
  Then the normalized Dedekind sums $\frac{2\pi}{\log Q}D(a/Q)$ converge to the standard Cauchy distribution,
  that is,
  for every $z\in\mathbb{R}$,
  \[
    \lim_{Q\to\infty}\frac{1}{\varphi(Q)}
    \#\left\{a\in U_Q:
      \frac{2\pi}{\log Q}D\!\left(\frac{a}{Q}\right)\leq z
    \right\}
    =\frac{1}{2}+\frac{1}{\pi}\arctan z,
  \]
  where $\varphi(Q)=\lvert U_Q\rvert$ is Euler's totient function.
\end{theorem}

To our knowledge, the Cauchy limiting distribution for alternating sums
in the case of real numbers was first proved by Guivarc'h--Le~Jan
\cite[Theorem~5.1, Remark~(b)]{GuivarchLeJan1993}. They study the
fixed-length alternating sum
\begin{equation}
  S^{\mathrm{Leb}}_{\mathrm{alt},Q}(x)
  :=\sum_{i=1}^{\lfloor\log Q\rfloor} (-1)^i a_i(x).
\end{equation}
Here $x=[0;a_1(x),a_2(x),\ldots]$, where $x\in(0,1)\setminus\mathbb{Q}$ is distributed
according to Lebesgue measure. Two closely related prior results on the
Cauchy limiting distribution for circle rotation discrepancy were
obtained by Kesten \cite{Kesten1960,Kesten1962}.

For discrete measures, Vardi \cite{Vardi1993} proved the Cauchy limiting
distribution for the Dedekind sums in the case of the Farey fractions
$\{a/q:1\leq a\leq q\leq Q,\ \gcd(a,q)=1\}$. Thus his result involves an
additional average over denominators up to $Q$. Bettin--Drappeau
\cite[Theorem~2.7]{BettinDrappeau2022} recovered the same result (and much
more) via a more dynamical approach using transfer operators, built upon
methods developed by Dolgopyat \cite{Dolgopyat1998} and Baladi--Vall\'ee
\cite{BaladiVallee2005}.

In the case of fixed denominators, much less is known. The closest result
is from Aistleitner--Borda--Hauke \cite{AistleitnerBordaHauke2024},
who gave tail estimates for the Dedekind sums in the same setting.

Our result on Dedekind sums follows from the study of the point process of large partial quotients, which gives the Cauchy law through the Poisson representation, cf. Section~\ref{sec:cauchy-representation} and Proposition~\ref{thm:joint-poisson}. In fact, many more statistical results, such as the distribution and position of the large partial quotients, could be obtained from the Poisson limit theorem of the point process of large partial quotients in the setting of fixed denominators.

To prove the Poisson convergence for the point process of large partial quotients, the most difficult step is to show the asymptotic independence between the first half and the second half of the point processes. These two halves are related by taking modular inverses, thus it is natural for us to study the Kloosterman sums:
\begin{equation}
  \label{eq:kloosterman-sum}
  S_Q(m,n):=\sum_{x\in U_Q}e_Q\!\left(mx+n\overline{x}\right),
  \qquad m,n\in\mathbb{Z}/Q\mathbb{Z},
\end{equation}
where $e_Q(t):=\exp(2\pi i t/Q)$ and $x\overline{x}\equiv1\pmod Q$.
For $Q=1$, set $U_1:=\{0\}$, so $S_1(0,0)=1$.
The most relevant result for our problem is from Shkredov \cite[Theorem~4]{Shkredov2021}, which gives a qualitative power-saving for bilinear forms of Kloosterman sums with the desired support lengths for us, in the case of prime moduli. Our next theorem generalizes his result to all moduli.

\begin{theorem}
  \label{thm:primitive-pairs}
  For every $\eta>0$, there are constants $C(\eta),\delta_0(\eta)>0$ with the
  following property. Let $d\in\mathbb{Z}_{\geq1}$, let
  $w\in U_d$, and let
  $I_d,J_d\subseteq\mathbb{Z}/d\mathbb{Z}$ be translated intervals of lengths
  \[
    M_d=\lvert I_d\rvert,\qquad N_d=\lvert J_d\rvert,\qquad
    \max\{M_d,N_d\}\leq d^{1-\eta}.
  \]
  If $(\alpha_u)$ and $(\beta_v)$ are arbitrary complex sequences supported
  on $I_d$ and $J_d$, respectively, then
  \begin{equation}\label{eq:primitive-pair-bound}
    \left\lvert
      \sum_{\substack{u\in I_d,\ v\in J_d\\\gcd(u,v,d)=1}}
        \alpha_u\beta_v S_d(wu,v)
    \right\rvert
    \leq C(\eta)d^{1-\delta_0(\eta)}
      \lVert\alpha\rVert_2\lVert\beta\rVert_2,
  \end{equation}
  where $\lVert\cdot\rVert_2$ denotes the $\ell^2$ norm, given here by
  \(
    \lVert\alpha\rVert_2=\left(\sum_{u\in I_d}\lvert\alpha_u\rvert^2\right)^{1/2},
    \lVert\beta\rVert_2=\left(\sum_{v\in J_d}\lvert\beta_v\rvert^2\right)^{1/2}.
  \)
We emphasize that the constants are independent of $d$.
\end{theorem}

A closely related bilinear estimate has been obtained independently by Kim and Lee \cite[Proposition~3.3]{KimLee2026}. Their estimate is formulated for the full Kloosterman sum matrix, with one of the frequency supports contained in a short interval centered at zero and excluding the zero frequency, whereas our formulation concerns the matrix associated with primitive pairs $u,v$ and allows both supporting intervals to be arbitrarily translated.

The history for bilinear forms of Kloosterman sums is extremely rich in the
literature, and we refer the interested reader to
\cite{FouvryKowalskiMichel2014,BlomerMilicevic2015,KowalskiMichelSawin2017}
and to the historical overview in \cite[Section~1.1]{Pascadi2025NonAbelian}. More recent development includes \cite{MilicevicQinWu2025,FouvryKowalskiMichelSawin2025,BlomerPascadi2026}.

Shkredov's result \cite[Theorem~4]{Shkredov2021} for the prime-modulus case of
\eqref{eq:primitive-pair-bound}
relies on non-abelian Fourier analysis and expansion of
$\operatorname{SL}_2(\mathbb{Z}/p\mathbb{Z})$, building on his previous work
\cite[Lemma~53 and Theorem~50]{Shkredov2018} and classical results about sum-product growth
\cite{BourgainGamburd2008,Bourgain2012Hyperbolas,Helfgott2008,BalogSzemeredi1994,Gowers1998,Tao2008,TaoVu2006}. Shkredov pushed the expansion method further to the girth-free setting in \cite[Theorem~3]{Shkredov2023GirthFree}.

Our proof follows Shkredov's method \cite[Theorem~4]{Shkredov2021}, with two new ingredients for composite moduli. The first one is the sifted representation theory developed by Pascadi
\cite[Section~3 and Section~4]{Pascadi2025NonAbelian} for non-abelian Fourier analysis for all moduli. The second ingredient is the expansion theory of
$\operatorname{SL}_2(\mathbb{Z}/Q\mathbb{Z})$ for arbitrary modulus $Q$ developed by Zhang
\cite[Theorem~2.4]{Zhang2026Expansion}\footnote{For general moduli, our proof of Theorem~\ref{thm:primitive-pairs} is conditional on Theorem~2.4 of Zhang's preprint \cite{Zhang2026Expansion} for sufficiently large moduli, but not on Shkredov's result on Zaremba's conjecture for prime denominators \cite{Shkredov2026Zaremba}.
For our own reassurance, before finalizing this paper we asked ChatGPT to derive the flattening estimate from classical results. It produced an alternative deduction relying only on Bourgain \cite[Theorem~2]{Bourgain2007GeneralModulus}, Bourgain--Gamburd--Sarnak \cite[Proposition~4.3]{BourgainGamburdSarnak2010} and Tao \cite[Theorem~5.4]{Tao2008}, together with a Lean certificate for the deduction. We plan to carry out a more thorough verification of this alternative deduction.
We note that the squarefree modulus version of Theorem~\ref{thm:primitive-pairs} could be proved using \cite[Propositions~4.2 and~4.3]{BourgainGamburdSarnak2010} in place of Zhang's theorem.}, building on his previous work
\cite{TangZhang2023SuperApproximation,TangZhang2025SumProduct}. We prove Theorem~\ref{thm:primitive-pairs} in Section~\ref{sec:sifted-sums}, and it could be read independently from the rest of the paper.

\paragraph{Concurrent independent work.}
While the present manuscript was being finalized, we learned of the independent work of Kim and Lee \cite{KimLee2026}, who establish central limit theorems for continued fraction costs and modular symbols with fixed denominators, in particular resolving the conjecture on the Gaussian distribution of continued fraction lengths and the Mazur--Rubin conjecture on the Gaussian distribution of modular symbols. There is a substantial overlap between the strategies of the two papers: both exploit the relation between the two halves of the continued fraction expansion via modular inversion and establish their asymptotic independence by means of bilinear estimates for Kloosterman sums of arbitrary modulus. The latter estimates are obtained independently in the two papers by combining Shkredov's method, Pascadi's representation-theoretic approach and Zhang's flattening theorem. The probabilistic arguments are, however, quite different: whereas Kim and Lee study the Gaussian regime, our approach is based on the Poisson statistics of large continued fraction digits, leading to the Cauchy limiting distribution for Dedekind sums.

\subsection{Proof strategy}
To prove
Theorem~\ref{thm:cauchy-limit},
we adopt the Poisson-point-process approach of Dolgopyat--Fayad
\cite{DolgopyatFayad2020}.

In what follows, we view the continued-fraction entries $a_i$, as well as
the expansion length $r$, as random variables depending on the residue
class $a\in U_Q$.

First, we show that for the alternating sum
\eqref{eq:alternating-sum}, the small continued-fraction entries
$\{a_i: a_i\le \varepsilon\log Q,\ 1\le i\le r\}$ are negligible in
probability as $Q\to\infty$ and $\varepsilon\downarrow0$; see
Proposition~\ref{prop:small-digits}. Thus the
limiting distribution is determined by the large continued-fraction entries.

As for the large continued-fraction entries, the philosophy is that, after normalization, their occurrences are similar to the occurrences of independent rare events, which amounts to limiting Poisson behavior. By the Poisson representation of the Cauchy law (Proposition~\ref{prop:poisson-representations}), we obtain the limiting Cauchy distribution.

More precisely, we prove that the set of signed large continued-fraction digits, viewed as
a random point process depending on the residue class $a$,
\[
  \left\{\frac{(-1)^i a_i}{\log Q}: a_i\geq\varepsilon\log Q,\ 1\leq i\leq r\right\},
\]
converges to a Poisson point process with intensity $\frac{1}{\zeta(2)} \lvert x\rvert^{-2}\,dx$ on
$\mathbb{R}\setminus[-\varepsilon,\varepsilon]$. After summing the signed digits and letting $\varepsilon\downarrow0$, we obtain the Cauchy
law by~(\ref{part:inverse-square}) of
Proposition~\ref{prop:poisson-representations}.

{
To simplify so that the intensity of the limiting Poisson process is constant, we will study the random point process of the reciprocals:
\[
  \left\{\frac{(-1)^i \log Q}{a_i}: a_i\geq\varepsilon\log Q,\ 1\leq i\leq r\right\}.
\]

We call such a process the \emph{large digit process}. Using the exponential mixing properties of the continued fraction entries, it is quite direct to prove the convergence to the Poisson point process in the case of Lebesgue measure via the method of factorial moments.

In the averaged denominator case where we consider Farey fractions, we can approximate reasonably well the factorial moments in the case Lebesgue measure by interpolations on the set of Farey fractions, and one can show that the Poisson limit theorem can be transferred from Lebesgue measure to the Farey rationals.
To see the heuristics how the interpolation fails in the case of fixed denominators, and for the purpose of Fourier analysis later, it is more transparent to study a closely related random point process, cf. equation~\eqref{eq:reciprocal-comparison}, which we call the \emph{small divisor process}:
\begin{equation}\label{eq:small-divisor-process}
  \left\{(\log Q)k(k\frac{a}{Q} -n): \left|(\log Q)k(k\frac{a}{Q}-n)\right|\leq 1/\varepsilon,\ 1\leq k\leq Q, (k,n)=1 \right\}.
\end{equation}

Note that the slope of $|\log Q k(kx-n)|$ is of absolute value $\log Q k^2$,
thus we need a uniform discrete probability measure over more than $k^2$ equally spaced points in $(0,1)$ for a reasonable approximation of the Lebesgue measure. For Farey fractions $\{a/q: 1\le a\le q\le Q, (a,q)=1\}$, we have $O(Q^2)$ rationals and the average spacing between consecutive rationals is about $O(Q^{-2})$. Therefore, at least heuristically, we can approximate the Lebesgue measure reasonably well when we restrict $k$ to be smaller than $Q^{1-\eta}$ for small $\eta>0$.

However, when we fix the denominator to be $Q$, there are no more than $O(Q)$ rationals, and the {comparison between Lebesgue measure and uniform probability measure on $U_Q$} makes sense only for $k\le Q^{1/2-\eta}$. To resolve this problem, we apply a key symmetry relation of the modular inverses, also used in \cite{AistleitnerBordaHauke2024}, which allows us consider the two halves, $1\le k \le Q^{1/2}$ and ${Q^{1/2}<k\le Q}$, seperately. In each half we have around $O(Q)$ rationals, and thus the approximation makes sense for $k\le Q^{1/2-\eta}$ with $\eta>0$. In this paper, we take the point of view of symmetry from homogeneous spaces in \cite{EinsiedlerLuethiShah2021}, cf. equation~\eqref{eq:lattice-symmetry}.

The crux of the problem then lies in proving the asymptotic independence between {the two halves of the point process in~\eqref{eq:small-divisor-process}}. For this we use finite Fourier analysis. Because we restrict $k$ to be $O(Q^{1-\eta})$, the support lengths for the Fourier coefficients can also go up to $O(Q^{1-\eta/2})$. This is exactly the scope of the result of \cite{Shkredov2021} on the upper bound for bilinear forms of  Kloosterman sums. The remaining task for us is to generalize Shkredov's result \cite{Shkredov2021} from prime moduli to arbitrary moduli. Again, for the interest for number theorists, the proof strategy is discussed seperately in Section \ref{sec:sifted-sums}.
}

\subsection{The Poisson representation of the Cauchy law}
\label{sec:cauchy-representation}

We record the Poisson representation used in the proof. Let
$(X,\mathcal{A},\mu)$ be a measure space. A random point measure
$\mathcal{P}$ on $X$ is a Poisson point process with intensity measure
$\mu$, if, for every finite collection of pairwise disjoint sets
$A_1,\ldots,A_m\in\mathcal{A}$ such that $\mu(A_i)<\infty$, the random variables
\[
  \mathcal{P}(A_1),\ldots,\mathcal{P}(A_m)
\]
are independent, and $\mathcal{P}(A_i)$ has the Poisson distribution with mean
$\mu(A_i)$, where $\mathcal{P}(A)$ counts the points of the process that lie in $A$. In this case we write $\mathcal P\sim\PPP(\mu)$.

Let us first give the definition for the centered Cauchy distribution with scales:

\begin{definition}\label{def:centered-cauchy}
  For $\sigma>0$, a random variable $C_\sigma$ has the centered Cauchy
  distribution of scale $\sigma$, denoted by
  $C_\sigma\sim\operatorname{Cauchy}(0,\sigma)$, if
  \[
    \mathbb{P}(C_\sigma\leq z)
    =\frac{1}{2}+\frac{1}{\pi}\arctan\!\left(\frac{z}{\sigma}\right).
  \]
  Equivalently, its characteristic function is
  \[
    \mathbb{E}\,e^{iuC_\sigma}=e^{-\sigma|u|}.
  \]
  The case $\sigma=1$ is the standard Cauchy law.
\end{definition}

The following Poisson representations for Cauchy distributions are used in
\cite[Lemma~2.2]{DolgopyatFayad2020}. For detailed proofs, see
\cite[Theorem~1.4.2]{SamorodnitskyTaqqu1994} and
\cite[Appendix~B]{DolgopyatSarig2020}.

\begin{proposition}
  \label{prop:poisson-representations}
  Let $c>0$. The following two principal-value representations have the
  same limiting Cauchy distribution.

  \begin{enumerate}
    \item\label{part:inverse-square}
    Let $P$ be a Poisson point process on $\mathbb{R}^{\ast}$ with
    intensity
    \[
      \nu(dx)=c\lvert x\rvert^{-2}\,dx.
    \]
    For $\varepsilon>0$, set
    \[
      Z_\varepsilon=\int_{\lvert x\rvert>\varepsilon}x\,P(dx)
      =\sum_{x\in P\,:\,\lvert x\rvert>\varepsilon}x.
    \]

    \item\label{part:reciprocal}
    Let $\Pi$ be a Poisson point process on $\mathbb{R}$ with
    constant intensity $c\,dx$. For $\varepsilon>0$, set
    \[
      Y_\varepsilon
      =\int_{0<\lvert x\rvert<\varepsilon^{-1}}\frac{1}{x}\,\Pi(dx)
      =\sum_{x\in\Pi\,:\,0<\lvert x\rvert<\varepsilon^{-1}}\frac{1}{x}.
    \]
  \end{enumerate}

  All of the displayed sums are finite. As $\varepsilon\downarrow0$,
  \[
    Z_\varepsilon\Rightarrow\operatorname{Cauchy}(0,\pi c),
    \qquad
    Y_\varepsilon\Rightarrow\operatorname{Cauchy}(0,\pi c).
  \]
  The equivalence follows because the reciprocal map $x\mapsto 1/x$ sends a
  Poisson point process of constant intensity $c\,dx$ on $\mathbb{R}^{\ast}$
  to one with intensity $c\lvert x\rvert^{-2}\,dx$.
\end{proposition}

\section*{Acknowledgement and AI disclosure}

The authors would like to thank Christoph Aistleitner for suggesting the references \cite{DavidShapira2018,DavidKimMorShapira2025}, Manuel Hauke-Treuer for discussions about their paper \cite{AistleitnerBordaHauke2024}, and Dima Dolgopyat for explaining the heuristics behind \cite{DolgopyatFayad2020}.

The paper is written by the authors. Admittedly the presentation in the current version could be more polished, especially the later subsections in Section 4 and Section 5, which will be improved in the next version.

This project goes back to 2022 when the authors approached the problem by combining homogeneous dynamics ideas from \cite{DolgopyatFayad2020} and the analytic number theory ideas from \cite{AistleitnerBordaHauke2024}.

The AI contribution is as follows: GPT-5.5 was used as an assistant by the authors to understand the related papers, but it was not helpful at a research-level. GPT-5.6 SOL played an important role in Section~\ref{sec:sifted-sums}.
More specifically, the proof of Theorem~\ref{thm:primitive-pairs} was discovered as follows:
The reference \cite{Shkredov2021} was found by GPT-5.6 SOL, but GPT-5.6 SOL could not generalize the result to arbitrary moduli. Through interactions with GPT-5.6 SOL, the authors understood the main ideas of \cite{Shkredov2021}. After the authors realized that the missing $\ell^2$-flattening argument is in \cite{Zhang2026Expansion}, the proof for arbitrary moduli was completed with the help of GPT-5.6 SOL. The credit for Theorem~\ref{thm:primitive-pairs} should go to Shkredov, Pascadi and Zhang, since the key mathematical ingredients are due to them.
More recent models of ChatGPT were used solely to improve the presentation of the paper.

\section{Notation and conventions}
\label{sec:notation}

\paragraph{General conventions.}
We denote $\mathbb N=\{1,2,\ldots\}$ where $0$ is excluded.
For a condition $E$, $\mathbf{1}_E$ is $1$ if $E$ holds and $0$ otherwise.
For a set $S$, $\mathbf{1}_S$ denotes its indicator function, so that
$\mathbf{1}_S(x)=\mathbf{1}_{x\in S}$.
We write $A\ll_\eta B$ or $A=O_\eta(B)$ if $|A|\leq C_\eta B$
for a constant $C_\eta$ that may depend on $\eta$.
Recall that we write $\{x\}=x-\lfloor x\rfloor$ for the fractional part of $x$.

Recall that for $t\in \mathbb Z/Q\mathbb Z=\{1,2, \dots, Q\}$, we write $e_Q(t)=\exp(2\pi i t/Q)$.

\paragraph{Residue classes.}
We write $(m,n)$ for the greatest common divisor of $m$ and $n$. The set of primitive 2-d integer vectors is denoted by
\[\mathbb Z_{\mathrm{prim}}^2=\{(m,n)\in\mathbb Z^2, \quad (m,n)=1\}\]

Recall that for $Q\geq2$, we identify the reduced residue classes
modulo $Q$ with $U_Q=\{1\leq a<Q:(a,Q)=1\}$.
Recall that $\overline a$ denotes the unique element of $U_Q$ such that $a\overline a\equiv1\pmod Q$. Recall that Euler's totient function satisfies $\varphi(Q)=|U_Q|$.

\paragraph{Continued fractions.}
Recall that for $x=a/Q$ with $(a,Q)=1$, the canonical continued fraction is denoted by $x=[0;a_1,\ldots,a_r]$,
where $a_r\geq2$ and $r=r(x)$ is its length. Its convergents are denoted by $p_i/q_i=[0;a_1,\ldots,a_i]$, with $p_0/q_0=0/1$.

\paragraph{Probability and convergence.}
We write $\mathbb P_Q$ and $\mathbb E_Q$ for probability and expectation
when $a$ is uniformly distributed on $U_Q$. Thus
\[
  \mathbb P_Q(E)=\frac{|E|}{\varphi(Q)}\quad(E\subseteq U_Q),
  \qquad
  \mathbb E_Q f(a)=\frac{1}{\varphi(Q)}\sum_{a\in U_Q}f(a).
\]
We use $\mathbb P_{\mathrm{Leb}}$ and $\mathbb E_{\mathrm{Leb}}$ when
$x$ is uniformly distributed on $(0,1)$.
By a slight abuse of notations, the symbol $\Longrightarrow$ denotes both weak convergence of measures or convergence in distribution of random variables.
For random point measures, the symbol $\xRightarrow{\,\mathrm{vague}\,}$ means convergence in distribution with respect to the vague topology of measures.

\paragraph{Point processes and descending factorials}
We denote by $\delta_x$ the unit point mass at $x$.
For a point measure $\Xi=\sum_{j\in J} \delta_{x_j}$, denote $\Xi(B)=\sum_{j\in J} \mathbf{1}_B(x_j)$ the point count in $B$ with
multiplicity. We use the pairing $\langle\Xi,f\rangle=\int f\,d\Xi=\sum_{j\in J} f(x_j)$.
Recall that we write $\PPP(\mu)$ to denote a Poisson point process with
intensity measure $\mu$. For nonnegative integers $n$ and $k$, the $k$-th descending factorials are denoted by $(n)_0=1$ and $(n)_k=n(n-1)\cdots(n-k+1)$ for $k\geq1$.

\section{Negligible contribution from small continued-fraction digits}
\label{sec:small-digits}

The aim of this step is to show that the small digits make a negligible
contribution in probability after normalization by $\log Q$.  For
$a\in U_Q$ and $0<\varepsilon<1$, define the small-digit contribution by
\begin{align}\label{eq:small-digit-contribution}
  S^{\mathrm{alt}}_{Q,\varepsilon}\!\left(\frac{a}{Q}\right)
  =\sum_{i=1}^{r}(-1)^i a_i
    \mathbf{1}_{\{a_i\leq\varepsilon\log Q\}}.
\end{align}
Recall that $r=r(a/Q)$ is the length of the continued fraction expansion of $a/Q$.
\begin{proposition}
  \label{prop:small-digits}
  If $a$ is uniformly distributed over $U_Q$, then, for every
  $\delta>0$,
  \[
    \lim_{\varepsilon\downarrow0}\limsup_{Q\to\infty}
    \mathbb{P}_Q\!\left(
      \left\lvert\frac{1}{\log Q}
      S^{\mathrm{alt}}_{Q,\varepsilon}\!\left(\frac{a}{Q}\right)
      \right\rvert>\delta
    \right)=0.
  \]
\end{proposition}

The idea is to control the second moment of
$S^{\mathrm{alt}}_{Q,\varepsilon}$ and then apply
Chebyshev's inequality. To this end, we decompose
the sum into a contribution from digits in a fixed
compact window $[1,M]$ and a contribution from
intermediate digits in $[M+1,\varepsilon\log Q]$.

For the compact window, we use the equidistribution
theorem of David--Shapira \cite[Theorem~1.1]{DavidShapira2018},
together with a parity
refinement based on the ergodicity of the square
of the Gauss map. For the intermediate digits,
we obtain the required bound by applying the
second-moment estimate of
\cite[Lemma 15]{AistleitnerBordaHauke2024} dyadically.

More precisely, for integer digit thresholds
$1\leq M_-\leq M_+$, write
\begin{equation}
  \label{eq:restricted-sum}
  S^{\mathrm{alt}}_{[M_-,M_+]}\!\left(\frac{a}{Q}\right)
  :=\sum_{i=1}^{r}(-1)^i a_i
    \mathbf{1}_{\{M_-\leq a_i\leq M_+\}}.
\end{equation}
Once a fixed integer $M\geq1$ has been chosen and $Q$ is sufficiently
large, we can decompose the sum in \eqref{eq:small-digit-contribution} as
\begin{equation}
  \label{eq:digit-split}
  S^{\mathrm{alt}}_{Q,\varepsilon}\!\left(\frac{a}{Q}\right)
  =S^{\mathrm{alt}}_{[1,M]}\!\left(\frac{a}{Q}\right)
   +S^{\mathrm{alt}}_{[M+1,\lfloor\varepsilon\log Q\rfloor]}
      \!\left(\frac{a}{Q}\right).
\end{equation}
Proposition~\ref{prop:small-digits} follows once the following two second-moment estimates are established.

\begin{lemma}
  \label{lem:bounded-digits}
  For every fixed integer $M\geq1$,
  \begin{equation}
    \label{eq:bounded-digit-cancellation}
    \frac{1}{\varphi(Q)}\sum_{a\in U_Q}
    \left\lvert
      \frac{S^{\mathrm{alt}}_{[1,M]}(a/Q)}{\log Q}
    \right\rvert^2
    \longrightarrow0
    \qquad(Q\to\infty).
  \end{equation}
\end{lemma}

\begin{lemma}
  \label{lem:intermediate-digits}
  Let $0<\varepsilon<1$, let $u_0\geq1$ be an integer and put $M=2^{u_0}-1$.  Then
  \begin{equation}
    \label{eq:intermediate-second-moment}
    \limsup_{Q\to\infty}
    \left(
      \frac{1}{\varphi(Q)}\sum_{a\in U_Q}
      \left\lvert
        \frac{S^{\mathrm{alt}}_{[M+1,\lfloor\varepsilon\log Q\rfloor]}(a/Q)}
          {\log Q}
      \right\rvert^2
    \right)^{1/2}
    \ll \sqrt\varepsilon+M^{-1/2},
  \end{equation}
with an absolute implied constant.
\end{lemma}

\begin{proof}[Proof of Proposition~\ref{prop:small-digits} using Lemma~\ref{lem:bounded-digits} and Lemma~\ref{lem:intermediate-digits}]

By Minkowski's inequality,
\eqref{eq:digit-split},
\eqref{eq:bounded-digit-cancellation},
and
\eqref{eq:intermediate-second-moment},
we obtain, for every fixed $M=2^{u_0}-1$,
\[
  \limsup_{Q\to\infty}
  \left(
    \frac{1}{\varphi(Q)}\sum_{a\in U_Q}
    \left\lvert
      \frac{S^{\mathrm{alt}}_{Q,\varepsilon}(a/Q)}{\log Q}
    \right\rvert^2
  \right)^{1/2}
  \ll\sqrt\varepsilon+M^{-1/2}.
\]
Letting $M\to\infty$ through values $2^{u_0}-1$ and then applying
Chebyshev's inequality gives, for every $\delta>0$,
\[
  \limsup_{Q\to\infty}
  \mathbb P_Q\!\left(
    \left\lvert
      \frac{S^{\mathrm{alt}}_{Q,\varepsilon}(a/Q)}{\log Q}
    \right\rvert>\delta
  \right)
  \ll\frac{\varepsilon}{\delta^2}.
\]
Letting $\varepsilon\downarrow0$ proves
Proposition~\ref{prop:small-digits}.
\end{proof}

It remains to prove the two lemmas. We begin with the Intermediate-digit estimate, whose proof is shorter.

\subsection{Intermediate-digit second moment}
Lemma~\ref{lem:intermediate-digits} is a direct consequence of the following second-moment estimate from \cite[Lemma 15]{AistleitnerBordaHauke2024}.
\begin{lemma}   \label{lem:restricted-second-moment}
For any integers $Q\geq3$ and
$1\leq M_-\leq M_+\leq\log Q$,
\begin{align}
  \frac{1}{\varphi(Q)}\sum_{a\in U_Q}
  \left\lvert S^{\mathrm{alt}}_{[M_-,M_+]}
    \!\left(\frac{a}{Q}\right)\right\rvert^2
  \ll{}&
  \frac{1+\log(M_+/M_-)}{M_-}(\log Q)^2+M_+\log Q\notag\\
  &+(1+\log(M_+/M_-))^2\log Q(\log\log Q)^3,
\end{align}
where the implied constant is absolute.
\end{lemma}

\begin{proof}[Proof of Lemma~\ref{lem:intermediate-digits}]
For $1\leq M_-\leq M_+\leq\log Q$ with
$M_+/M_-\leq2$,
Lemma~\ref{lem:restricted-second-moment}
gives
\[
  \frac{1}{\varphi(Q)}\sum_{a\in U_Q}
  \left|S^{\mathrm{alt}}_{[M_-,M_+]}(a/Q)\right|^2
  \ll
  \frac{(\log Q)^2}{M_-}+M_+\log Q
  +\log Q(\log\log Q)^3.
\]
The last term can be absorbed into the first two,
since $2(\log Q)^{3/2}\leq \frac{(\log Q)^2}{M_-}+M_+\log Q$.
Hence
\[
  \left(
    \frac{1}{\varphi(Q)}\sum_{a\in U_Q}
    \left|
      \frac{S^{\mathrm{alt}}_{[M_-,M_+]}(a/Q)}
           {\log Q}
    \right|^2
  \right)^{1/2}
  \ll M_-^{-1/2}+\sqrt{\frac{M_+}{\log Q}}.
\]

Put $L=\lfloor\varepsilon\log Q\rfloor$ and partition
$[M+1,L]$ into the blocks
\[
  [2^u,\min(2^{u+1}-1,L)],
  \qquad u\geq u_0,\quad 2^u\leq L.
\]
Applying the preceding estimate to each block and using Minkowski's inequality, we obtain
\[
  \left(
    \frac{1}{\varphi(Q)}\sum_{a\in U_Q}
    \left|
      \frac{S^{\mathrm{alt}}_{[M+1,L]}(a/Q)}
           {\log Q}
    \right|^2
  \right)^{1/2}
  \ll
  \sum_{\substack{u\geq u_0\\2^u\leq L}}
  \left(2^{-u/2}+\sqrt{\frac{2^u}{\log Q}}\right)
  \ll M^{-1/2}+\sqrt{\varepsilon},
\]
where the last estimate follows by summing the two
geometric series. This proves
\eqref{eq:intermediate-second-moment}.
\end{proof}

\subsection{Cancellation for bounded digits}

The cancellation estimate for bounded digits relies on the equidistribution theorem of
David--Shapira and the ergodicity of the square of the Gauss map.
The latter allows us to refine full-orbit equidistribution to
equidistribution of the even and odd suborbits, which gives cancellation
in the alternating sum.

Let $\mathcal G$ denote the Gauss map on $[0,1]$ and let $\mu_{\mathrm G}$
be its invariant probability measure, which is known as the Gauss measure:
\begin{equation}
  \label{eq:gauss-map}
  \mathcal G(x)=\{1/x\}\quad(0<x\leq1),\qquad
  \mathcal G(0)=0,\qquad
  d\mu_{\mathrm G}(x)=\frac{dx}{(1+x)\log 2}.
\end{equation}
For a rational $x=[0;a_1,\ldots,a_r]\in(0,1)$, with the canonical
continued-fraction expansion, we have
\begin{align}\label{eq:digit-orbit}
  a_{k+1}=\left\lfloor\frac{1}{\mathcal G^k x}\right\rfloor
  \quad(0\leq k<r),\qquad \mathcal G^r x=0.
\end{align}
Write $r=r(x)$ and define the orbit empirical measure
\begin{equation}
  \label{eq:orbit-measure}
  \mathcal E_x=\frac1{r(x)}\sum_{k=0}^{r(x)-1}\delta_{\mathcal G^k x}.
\end{equation}
The following is \cite[Theorem~1.1]{DavidShapira2018}:
\begin{theorem}\label{thm:typical-rationals}
There exist sets $W_Q\subseteq U_Q$ ($Q\geq 2$) with
  \begin{equation}
    \label{eq:density-one}
    \frac{\lvert W_Q\rvert}{\varphi(Q)}\longrightarrow1
  \end{equation}
such that for every choice of $b_Q\in W_Q$,
\begin{align}  \label{eq:typical-length}     \frac{r(b_Q/Q)}{\log Q}&\longrightarrow
  \frac{2\log 2}{\zeta(2)}
\qquad\text{and}\qquad
\mathcal E_{b_Q/Q}\Longrightarrow\mu_{\mathrm G}
\end{align}
as $Q\to\infty$. Recall that $\Longrightarrow$ denotes weak convergence of measures.
\end{theorem}
We will also use the fact that $\mathcal G^2$ is ergodic with respect to
$\mu_{\mathrm G}$, a consequence of the mixing property of the Gauss map;
see, e.g., \cite[Section~4]{Billingsley1965},
\cite[p.~174]{CornfeldFominSinai1982}, \cite[Corollary~1.3.15, p.~49]{IosifescuKraaikamp2002},
and \cite[Corollary~2.39]{EinsiedlerWard2011}.

\begin{proof}[Proof of Lemma~\ref{lem:bounded-digits}]
Fix $M\geq1$.
Choose subsets $W_Q$ as in Theorem \ref{thm:typical-rationals}.
We first establish cancellation along any sequence
$x_j=b_j/Q_j$ with $Q_j\to\infty$ and $b_j\in W_{Q_j}$.
Put $r_j=r(x_j)$; by \eqref{eq:typical-length},
$r_j\to\infty$ as $j\to\infty$. For $e\in\{0,1\}$, let
\[
  \nu_{j,e}=\frac1{r_j}
  \sum_{\substack{0\leq k<r_j\\ k\equiv e\pmod 2}}
  \delta_{\mathcal G^k x_j}.
\]
We claim that
\begin{equation}
  \label{eq:parity-measures}
  \nu_{j,e}\Longrightarrow\tfrac12\mu_{\mathrm G}
\quad\text{as }\: j\to\infty
  \qquad(e=0,1).
\end{equation}
To prove this, note first that, since $[0,1]$ is compact
and the measures $\nu_{j,e}$ have uniformly bounded
masses, the sequence $(\nu_{j,0},\nu_{j,1})$ is
relatively compact in the weak topology.
Let $(\nu_0,\nu_1)$ be any joint subsequential limit.
Since $\nu_{j,0}+\nu_{j,1}=\mathcal E_{x_j}$ and
$\nu_{j,e}([0,1])=\frac12+O(r_j^{-1})$ for $e=0,1$,
it follows from
the second relation in \eqref{eq:typical-length}
and $r_j\to\infty$ that
\[
  \nu_0+\nu_1=\mu_{\mathrm G}
\qquad\text{and}\qquad
  \nu_0([0,1])=\nu_1([0,1])=\frac12.
\]
In particular, $\nu_0,\nu_1\ll\mu_{\mathrm G}$. Shifting each parity
suborbit by two iterates changes only its endpoint terms, so for every
continuous function $h$ on $[0,1]$,
\[
  \left|\int h\circ\mathcal G^2\,d\nu_{j,e}
        -\int h\,d\nu_{j,e}\right|
  \leq\frac{2\|h\|_\infty}{r_j}\to 0.
\]
The discontinuities of $\mathcal G^2$ are contained in
$\mathcal D\cup\mathcal G^{-1}(\mathcal D)$, where
$\mathcal D=\{0\}\cup\{1/n:n\geq1\}$.
Since $\mathcal G$ is countable-to-one, this set is
countable and hence $\nu_e$-null, by the absolute
continuity established above.
Consequently, $h\circ\mathcal G^2$ is bounded and
continuous $\nu_e$-almost everywhere.
By the Portmanteau theorem, we may therefore pass
to the limit along the chosen subsequence to obtain
\[
  \int h\circ\mathcal G^2\,d\nu_e
  =\int h\,d\nu_e.
\]
Since this holds for every continuous $h$ on $[0,1]$,
we have $(\mathcal G^2)_*\nu_e=\nu_e$.

Since $\mu_{\mathrm G}$ is ergodic for $\mathcal G^2$,
it is an extreme point of the set of
$\mathcal G^2$-invariant probability measures
(see, e.g., \cite[Theorem~4.4]{EinsiedlerWard2011}).
As $2\nu_0$ and $2\nu_1$ are both $\mathcal G^2$-invariant probability measures,
and $\mu_{\mathrm G}=\tfrac12(2\nu_0)+\tfrac12(2\nu_1)$,
it follows that that $2\nu_0=2\nu_1=\mu_{\mathrm G}$.
This identifies every joint subsequential limit and proves
\eqref{eq:parity-measures}.

Define the bounded observable
\[
  f_M(t)=\left\lfloor\frac1t\right\rfloor
  \mathbf 1_{\{\lfloor1/t\rfloor\leq M\}}\quad(0<t\leq1),
  \qquad f_M(0)=0.
\]
The function $f_M$ is bounded and has only finitely many discontinuities.
This set has $\mu_{\mathrm G}$-measure zero. Thus it follows
from \eqref{eq:parity-measures}
that
\[
  \int f_M\,d\nu_{j,e}
  \longrightarrow\frac12\int f_M\,d\mu_{\mathrm G},
  \qquad e=0,1.
\]
Recall that the point with index $k$ on the orbit corresponds to the
digit with index $k+1$ (see \eqref{eq:digit-orbit}). Thus
\[
  \frac{S^{\mathrm{alt}}_{[1,M]}(x_j)}{r_j}
  =\int f_M\,d\nu_{j,1}-\int f_M\,d\nu_{j,0}
  \longrightarrow0.
\]
Using the asymptotic formula for the length in
\eqref{eq:typical-length}, we get
$S^{\mathrm{alt}}_{[1,M]}(x_j)/\log Q_j\to0$. This holds for any sequence
$x_j=b_j/Q_j$ with
$Q_j\to\infty$ and $b_j\in W_{Q_j}$. Thus
\begin{align}\label{eq:uniform-cancellation}
  \epsilon_{Q,M}:=\sup_{b\in W_Q}
  \left|\frac{S^{\mathrm{alt}}_{[1,M]}(b/Q)}{\log Q}\right|
  \longrightarrow0
\qquad\text{as }\: Q\to\infty.
\end{align}

Finally, since
\[
  |S^{\mathrm{alt}}_{[1,M]}(a/Q)|\leq Mr(a/Q),
\]
the standard bound $r(a/Q)\ll\log Q$   (following from $q_{k+2}\geq2q_k$ for convergent
denominators) implies, uniformly for $a\in U_Q$,
\[
  \left|\frac{S^{\mathrm{alt}}_{[1,M]}(a/Q)}
        {\log Q}\right|\ll M.
\]
Splitting the second moment over $W_Q$ and its complement, we obtain
\[
  \frac1{\varphi(Q)}\sum_{a\in U_Q}
  \left|\frac{S^{\mathrm{alt}}_{[1,M]}(a/Q)}{\log Q}\right|^2
  \leq \epsilon_{Q,M}^2+
  O\!\left(M^2\frac{|U_Q\setminus W_Q|}{\varphi(Q)}\right)
  \longrightarrow0,
\]
by \eqref{eq:density-one}, since $M$ is fixed.
\end{proof}

\section{Poisson limit theorem for the two halves of the point processes}
\label{sec:poisson-halves}
\newcounter{proofstep}[theorem]

{
To study the small divisor process in \eqref{eq:small-divisor-process}, we include the {\emph{time coordinate}} and define the {\emph{first half}} of the point process on $[0,1/2]\times\mathbb{R}$ as:
\begin{equation}
  \label{eq:first-half}
  \Xi_Q^+({a})
  =\sum_{\substack{(k,n)\in\mathbb{Z}_{\mathrm{prim}}^2\\
                   1\leq k\leq Q^{1/2}}}
    \delta_{\left(\log k/\log Q,\,(\log Q)k\left(k{\frac{a}{Q}}-n\right)\right)},
\end{equation}
where we recall that $\mathbb{Z}_{\mathrm{prim}}^2=\{(k,n)\in\mathbb{Z}^2:(k,n)=1\}$, and the second coordinate, also called the {\emph{mark}}, is not restricted.

The {\emph{second half}} of the small divisor process before modular inversion is
\[
  \Xi_Q^{+,2}({a})
  =\sum_{\substack{(k,n)\in\mathbb{Z}_{\mathrm{prim}}^2\\
                   Q^{1/2}< k\leq Q}}
    \delta_{\left(\log k/\log Q,\,(\log Q)k\left(k{\frac{a}{Q}}-n\right)\right)}.
\]

{Recall that $\overline a\in U_Q$ is the inverse of $a$ modulo $Q$.
We could relate $\Xi_Q^{+,2}(a)$ to the following point process
obtained by modular inversion.}
\begin{equation}
  \label{eq:second-half}
  \Xi_Q^-({a})
  =\sum_{\substack{(k,n)\in\mathbb{Z}_{\mathrm{prim}}^2\\
                   1\leq k< Q^{1/2}}}
    \delta_{\left(\log k/\log Q,\,-(\log Q)k\left(k{\frac{Q-\overline a}{Q}}-n\right)\right)}.
\end{equation}

{To relate} {$a/Q$ and $(Q-\overline a)/Q$}, {let}
\[
  u_x=\begin{pmatrix}1&x\\0&1\end{pmatrix},
  \qquad
  g_y=\begin{pmatrix}y&0\\0&y^{-1}\end{pmatrix},
\]
and set
\[
  c=\frac{1-a\overline a}{Q},
  \qquad
  \gamma=\begin{pmatrix}Q&-a\\ \overline a&c\end{pmatrix}\in\operatorname{SL}_2(\mathbb Z).
\]
{We use the following identity, as in Einsiedler--L\"uthi--Shah} \cite{EinsiedlerLuethiShah2021}.
\begin{equation}\label{eq:lattice-symmetry}
  \gamma u_{a/Q}g_{e^{-(\log Q-s)}}
  =\bigl(u_{-\overline a/Q}g_{e^{-s}}\bigr)^{-T}
  \qquad(s\in\mathbb R).
\end{equation}
}

{We omit the argument $a$ when writing $\Xi_Q^\pm$ as random point measures.}
The goal of this section is to prove the following Poisson limit theorem for {the processes $\Xi_Q^+$ and $\Xi_Q^-$ associated with the two halves, considered separately}.

\begin{theorem}
  \label{thm:poisson-halves}
  Let $\Pi$ be a Poisson point process on $[0,1/2]\times\mathbb R$
  with intensity measure $\zeta(2)^{-1}\,dT\,dv$.
  Let $Q\to\infty$ through the positive integers, and let $a$ be uniformly
  distributed on $U_Q$. For each sign $\sigma\in\{+,-\}$,
  \[
    \Xi_Q^\sigma
    \xRightarrow{\,\mathrm{vague}\,}
    \Pi.
  \]
  Equivalently, for every $f\in C_c([0,1/2]\times\mathbb R)$, we have
  \[
  \langle\Xi_Q^\sigma,f\rangle
  \xRightarrow[Q\to\infty]{}
  \langle\Pi,f\rangle.
  \]
  Recall that the pairing between a random locally finite point measure $\Xi$ and a compactly supported function $f$, both defined on $[0,1/2]\times\mathbb R$, means that $\langle \Xi,f\rangle=\int_{[0,1/2]\times\mathbb R} f\,d\Xi$.

\end{theorem}

We first prove the Poisson limit theorem for Lebesgue measure using factorial moment convergence.
{For the fixed-denominator process, fix \(0<\eta<1/2\).
On the {\emph{truncated time window}} \([0,1/2-\eta]\), we compare Lebesgue
averages with reduced-residue averages. A first-moment estimate on the
{remaining interval \([1/2-\eta,1/2]\)} then gives the discrete Poisson
limit theorem above.}

\subsection{Poisson limit theorem for Lebesgue measure}
In Dolgopyat--Fayad \cite{DolgopyatFayad2020}, the Rogers identity used
there requires the dimension of the lattice to be $\geq 3$, or the torus dimension to be $\geq 2$; thus,
we cannot directly apply their result about the Poisson limit theorem for
one-dimensional Lebesgue measure.

Nevertheless, by the Gibbs--Markov property of the Gauss map, we can establish the following Poisson limit theorem in dimension one for Lebesgue measure using continued fractions. More specifically, we can repeat the argument from \cite{DolgopyatFayad2020} using factorial moments and the $\psi$-mixing properties of the continued fraction algorithm.

First, we show that the contribution from {tuples of indices that are close to each other} is small, since the number of {such tuples} {in the expansion of a factorial moment of order \(k\)} is $o((\log Q)^{k})$, while each tuple has probability $O((\log Q)^{-k})$.

Then, for {well-separated tuples of indices}, we have asymptotic independence via mixing. With $O((\log Q)^{k})$ tuples, each of probability $O((\log Q)^{-k})$ with the right intensity, the factorial moment convergence follows.

To state the Lebesgue Poisson limit theorem, we define the precise random point process first. Let $P>1$, and let ${x}$ be uniformly distributed on $(0,1)$. Define the
{\emph{marked primitive small-divisor point process}}
{
\begin{equation}
  \label{eq:lebesgue-process}
  \mathcal{X}_P({x})
  =\sum_{\substack{(k,n)\in\mathbb Z_{\mathrm{prim}}^2\\
                    k\geq1}}
    \delta_{\left(\log k/\log P,\,(\log P)k(k{x}-n)\right)}
\end{equation}
on $[0,\infty)\times\mathbb{R}$. We call the first coordinate the
{time coordinate and the second the
mark}.
{The latter serves as the denominator in part~(\ref{part:reciprocal}) of Proposition~\ref{prop:poisson-representations}.} It is locally finite because on a compact time window contained in
\([0,T]\), only denominators \(k\leq P^T\) can occur, and a compact
mark window permits only finitely many values of \(n\) for each \(k\).
}

{The following is the Poisson limit theorem under Lebesgue measure.}
Recall that we write
\(\mathbb P_{\mathrm{Leb}}\) and \(\mathbb E_{\mathrm{Leb}}\) for
probability and expectation when \({x}\) is Lebesgue-uniform on
\((0,1)\).
For nonnegative integers \(n\) and \(k\), recall that we write \((n)_k\) for the \(k\)-th descending factorial of \(n\),
i.e.\ \((n)_0=1\) and \((n)_k=n(n-1)\cdots(n-k+1)\) for \(k\geq1\).
By a \textit{bounded product rectangle} in \([0,\infty)\times\mathbb R\), we mean a set \(R=I\times B\), where \(I\subset[0,\infty)\)
and \(B\subset\mathbb R\) are bounded intervals.

\begin{theorem}
  \label{thm:lebesgue-poisson}
  Under Lebesgue measure, as $P\to\infty$,
  \begin{equation}
    \label{eq:lebesgue-limit}
    \mathcal X_P
    \xRightarrow{\,\mathrm{vague}\,}
    \PPP\!\left(\frac{1}{\zeta(2)}\,dt\,dz\right)
  \end{equation}
  on $[0,\infty)\times\mathbb R$. Moreover, for any pairwise disjoint bounded
  product rectangles $R_1,\ldots,R_s\subset[0,\infty)\times\mathbb R$
  and fixed nonnegative integers
  $k_1,\ldots,k_s$, we have
  \begin{equation}
    \label{eq:lebesgue-moments}
    \lim_{P\to\infty}
    \mathbb E_{\mathrm{Leb}}\!\left[
      \prod_{i=1}^s\bigl(\mathcal X_P(R_i)\bigr)_{k_i}
    \right]
    =
    \prod_{i=1}^s\left(\frac{|R_i|}{\zeta(2)}\right)^{k_i}.
  \end{equation}
  In particular, for every compact set $K\subset[0,\infty)\times\mathbb R$
  and every fixed integer $H\geq1$,
  \[
    \sup_{P\geq3}\mathbb E_{\mathrm{Leb}}\!\left[\mathcal X_P(K)^H\right]
    <\infty.
  \]
\end{theorem}
{
To prove Theorem~\ref{thm:lebesgue-poisson}, we need to return to the continued-fraction coding. More specifically, we introduce the corresponding point process of large continued fraction digits in \eqref{eq:symbolic-process}, and prove the Poisson point-process limit for the {large-digit process} via mixing properties of the Gauss map. Then we show that the difference is negligible between the {large-digit process} and the {small-divisor process} \(\mathcal X_P\).

The reason for the detour is that we would like to take advantages of both worlds.
The {large-digit process} has already a mixing
mechanism for proving the Poisson limit theorem for the Lebesgue measure, which then could be transferred to the \emph{two halves} of the point processes, seperately. To prove asymptotic independence \emph{between the two halves}, we need to turn to
Kloosterman-sum estimates, and the {small-divisor process} has a more desirable Fourier structure.
}

\subsubsection{\texorpdfstring{{A large-digit Poisson point process theorem}}{A large-digit Poisson point process theorem}}

{The goal of this subsection is to prove that for Lebesgue randomly chosen ${x}\in (0,1)$, its large continued fraction digits converge to a Poisson point process.}
Since both Lebesgue measure and the Gauss measure give zero mass to the rationals, we may disregard rational values of \({x}\) when considering the infinite continued-fraction expansion.
Recall that for an irrational ${x}\in(0,1)$ we write
\[
{x}=[0;a_1({x}),a_2({x}),\ldots]
\]
for the regular continued-fraction expansion of \({x}\).

For $\ell>0$, define the {\emph{signed large-digit point process}} on
\([0,\infty)\times\mathbb R\) by
\begin{equation}
  \label{eq:symbolic-process}
  \widetilde\Xi_\ell({x})
  :=\sum_{j\geq0}
    \delta_{\left(\lambda_Gj/\ell,\,(-1)^j\ell/a_{j+1}({x})\right)},
\end{equation}
where $\lambda_G=\frac{\pi^2}{12\log 2}$ is the Lévy-Khinchine constant. Similar to the {small-divisor process}, we call the first coordinate the {\emph{time coordinate}}, and call the second coordinate the \emph{mark} or {\emph{digit-mark coordinate}} for distinction.

The normalization $\lambda_Gj/\ell$ is natural, since the Lévy-Khinchine constant governs the mean exponential growth of the denominators: up to logarithmic denominator time $\ell$, one expects approximately $\ell/\lambda_G$ continued-fraction digits for almost every ${x}\in(0,1)$, as shown later in \eqref{eq:gauss-clock}. We have already seen a similar statement in \eqref{eq:typical-length}. The sign $(-1)^j$ matches the alternating sums and the alternating sides from which consecutive convergents approximate ${x}$.

In later applications, we put \(\ell=\log P\) to compare the
{signed large-digit point process} $\widetilde\Xi_{\log P}$
with the {marked primitive small-divisor point process}
$\mathcal{X}_P$. {The time coordinate is the rescaled
digit index \(\lambda_Gj/\ell\) in \(\widetilde\Xi_{\log P}\) and the
logarithmic denominator coordinate \(\log k/\log P\) in \(\mathcal X_P\).}
For brevity, we call the two processes the
{\emph{small-divisor process}} and the
{\emph{large-digit process}}.

Before stating the Proposition, we note that the vague convergence in distribution to the Poisson point process for a closely related point process $\sum_{j\ge0} \delta_{(j/\ell, a_j/\ell)}$ is already obtained in \cite[Theorem~10.2(b) and Proposition~10.4]{Zweimueller2022}; see also Tyran-Kami\'nska~\cite[Section 4]{TyranKaminska2010}. Here we show the convergence of factorial moments, using the $\psi$-mixing property of the Gauss map.

\begin{proposition}
  \label{prop:symbolic-moments}
Let \(R_1,\ldots,R_s\subset[0,\infty)\times\mathbb R\) be pairwise disjoint bounded product rectangles,
and let \(k_1,\ldots,k_s\) be nonnegative integers. Then, as \(\ell\to\infty\),
  \begin{equation}
    \label{eq:symbolic-moments}
    \mathbb E_{\mathrm{Leb}}
\left[    \prod_{i=1}^s\bigl(\widetilde\Xi_\ell(R_i)\bigr)_{k_i}\right]
    \longrightarrow
    \prod_{i=1}^s\left(\frac{|R_i|}{\zeta(2)}\right)^{k_i}.
  \end{equation}
  In particular, under \(\mathbb P_{\mathrm{Leb}}\),
  \begin{equation}
    \label{eq:symbolic-limit}
    \widetilde\Xi_\ell
    \xRightarrow[\ell\to\infty]{\,\mathrm{vague}\,}
    \PPP\!\left(\frac1{\zeta(2)}\,dt\,dv\right)
  \end{equation}
  on \([0,\infty)\times\mathbb R\).
Moreover, for every compact set \(K\subset[0,\infty)\times\mathbb R\)
  and every integer \(H\geq1\),
\begin{align}\label{eq:uniform-moments}
    \sup_{\ell\geq1}
    \mathbb E_{\mathrm{Leb}}\!\left[\widetilde\Xi_\ell(K)^H\right]
    <\infty.
\end{align}
\end{proposition}

Although the proposition is stated for ${x}$ distributed according to Lebesgue measure, the same conclusion holds for the Gauss measure, since its mechanism is the mixing of the Gauss map with respect to the Gauss measure.

Recall that the Gauss map \(\mathcal G\) and its invariant probability measure \(\mu_{\mathrm G}\) are defined in
\eqref{eq:gauss-map}. For irrational ${x}$,
\[
  a_{j+1}({x})
  =\left\lfloor\frac{1}{\mathcal G^j{x}}\right\rfloor
  \qquad(j\geq0).
\]

The proof of Proposition \(\ref{prop:symbolic-moments}\) relies on three properties of the large-digit events: the asymptotics of their one-time probabilities, a uniform upper bound for their joint probabilities at distinct times, and approximate independence at well-separated times. We first establish the required estimates.

For any bounded interval \(B\subset[0,\infty)\), define
\begin{equation}
  \label{eq:rare-digit}
  E_\ell(B)
  :=\left\{{x}\in(0,1):\frac{\ell}{a_1({x})}\in B\right\}.
\end{equation}

\begin{lemma}
  \label{lem:one-digit}
  For every bounded interval \(B\subset[0,\infty)\), as \(\ell\to\infty\),
  \begin{equation}
    \label{eq:one-digit}
    \mathbb P_{\mathrm{Leb}}\bigl(E_\ell(B)\bigr)
    =\frac{|B|}{\ell}+O_B(\ell^{-2}),
    \qquad
    \mu_{\mathrm G}\bigl(E_\ell(B)\bigr)
    =\frac{|B|}{\ell\log 2}+O_B(\ell^{-2}).
  \end{equation}
\end{lemma}

\begin{proof}
  For \(v>0\) and $\ell>v$, putting \(m=\lceil\ell/v\rceil\), we have
  \[
    E_\ell([0,v])
    =\{{x}\in(0,1):a_1({x})\geq m\}
    =(0,1/m].
  \]
  Hence
  \begin{align*}
    \mathbb P_{\mathrm{Leb}}\bigl(E_\ell([0,v])\bigr)
    &=\frac1m=\frac v\ell+O_v(\ell^{-2}),\\
    \mu_{\mathrm G}\bigl(E_\ell([0,v])\bigr)
    &=\frac{\log(1+1/m)}{\log 2}
    =\frac{v}{\ell\log 2}+O_v(\ell^{-2}).
  \end{align*}
  These estimates hold trivially also for \(v=0\).
  Furthermore, for any fixed \(v>0\), the set \(E_\ell(\{v\})\) is empty
unless \(d:=\ell/v\) is a positive integer,
  in which case it is an interval of length
  \(1/(d(d+1))=O_v(\ell^{-2})\), and hence has measure
  \(O_v(\ell^{-2})\) with respect to both Lebesgue measure and
  \(\mu_{\mathrm G}\).
  The desired estimates for arbitrary bounded intervals
  \(B\subset[0,\infty)\) now follow by subtraction and the endpoint
  estimates.
\end{proof}

To estimate joint probabilities of large-digit events, we use the uniform cylinder mixing property of the Gauss map.
For a word \(\boldsymbol d=(d_1,\ldots,d_j)\in\mathbb N^j\),
with all \(d_i\geq1\), the corresponding \emph{\(j\)-cylinder} is
\[
  [\boldsymbol d]
  :=\{x\in(0,1):a_i(x)=d_i\text{ for }1\leq i\leq j\}.
\]
The unique \(0\)-cylinder is \((0,1)\).

We use the following form of the classical Gauss--Kuzmin theorem with
$\psi$-mixing. See, for example, \cite[p.~97]{IosifescuKraaikamp2002}
and \cite[around equation (5), p.~7]{BordaFruehwirthHauke2025}.
\begin{lemma}
  \label{lem:cylinder-mixing}
  There exist absolute constants \(C<\infty\) and \(\theta\in(0,1)\)
  such that for any \(j,n\geq0\), any union \(A\) of \(j\)-cylinders,
  and any measurable set \(H\subset(0,1)\),
  \begin{equation}
    \label{eq:cylinder-mixing}
    \left\lvert
      \mathbb P_{\mathrm{Leb}}\bigl(A\cap\mathcal G^{-(j+n)}H\bigr)
      -\mathbb P_{\mathrm{Leb}}(A)\mu_{\mathrm G}(H)
    \right\rvert
    \leq C\theta^n\mathbb P_{\mathrm{Leb}}(A)\mu_{\mathrm G}(H).
  \end{equation}
\end{lemma}

Note that for any bounded interval \(B\subset[0,\infty)\), the set \(E_\ell(B)\) is a union of \(1\)-cylinders. Combining Lemmas \(\ref{lem:one-digit}\) and \(\ref{lem:cylinder-mixing}\), we obtain the following joint probability estimates.

\begin{lemma}
  \label{lem:rare-digits}
  Fix \(K\geq1\) and bounded intervals
  \(B_1,\ldots,B_K\subset[0,\infty)\).   Write \(\boldsymbol B=(B_1,\ldots,B_K)\).
  For distinct indices \(0\leq j_1<\cdots<j_K\),
  \begin{equation}
    \label{eq:joint-digit-bound}
    \mathbb P_{\mathrm{Leb}}\!\left(
      \bigcap_{u=1}^K\mathcal G^{-j_u}E_\ell(B_u)
    \right)
    \ll_{K,\boldsymbol B}\ell^{-K}.
  \end{equation}
  If, in addition, for some integer \(L\geq0\),
  \begin{equation}
    \label{eq:separation}
    j_1\geq L,
    \qquad
    j_{u+1}-j_u\geq L+1
    \quad(1\leq u<K),
  \end{equation}
  then
  \begin{equation}
    \label{eq:separated-digits}
    \mathbb P_{\mathrm{Leb}}\!\left(
      \bigcap_{u=1}^K\mathcal G^{-j_u}E_\ell(B_u)
    \right)
    =
    \biggl(\prod_{u=1}^K\mu_{\mathrm G}\bigl(E_\ell(B_u)\bigr)\biggr)\,
    \bigl(1+O_{K}(\theta^L)\bigr).
  \end{equation}
Here $\theta\in(0,1)$ is the same absolute constant as in
Lemma \ref{lem:cylinder-mixing}.
\end{lemma}

\begin{proof}
  Put \(j_0=-1\), \(A_0=(0,1)\), and for \(1\leq u\leq K\), set
  \[
    A_u:=\bigcap_{r=1}^u\mathcal G^{-j_r}E_\ell(B_r).
  \]
  Since each \(E_\ell(B_r)\) is a union of \(1\)-cylinders,
  \(A_u\) is a union of \((j_u+1)\)-cylinders for \(0\leq u\leq K\).
  Applying Lemma~\ref{lem:cylinder-mixing} with
  \[
    j=j_{u-1}+1,\qquad n=j_u-j_{u-1}-1,\qquad H=E_\ell(B_u),
  \]
  we obtain, for \(1\leq u\leq K\),
  \begin{equation}
    \label{eq:digit-recursion}
    \mathbb P_{\mathrm{Leb}}(A_u)
    =\mathbb P_{\mathrm{Leb}}(A_{u-1}) \,
    \mu_{\mathrm G}(E_\ell(B_u)) \,
    \bigl(1+O(\theta^{j_u-j_{u-1}-1})\bigr).
  \end{equation}
  Since \(j_u-j_{u-1}-1\geq0\), it follows that
  \[
    \mathbb P_{\mathrm{Leb}}(A_K)
    \ll_K\prod_{u=1}^K\mu_{\mathrm G}(E_\ell(B_u))
    \ll_{K,\boldsymbol B}\ell^{-K},
  \]
  where the last estimate follows from
  \eqref{eq:one-digit}.
  This proves \eqref{eq:joint-digit-bound}.

  Under the separation condition
  \eqref{eq:separation}, we have
  \(j_u-j_{u-1}-1\geq L\) for all \(1\leq u\leq K\).
  Hence, iterating \eqref{eq:digit-recursion}, we obtain
  \[
    \mathbb P_{\mathrm{Leb}}(A_K)
    =\biggl(\prod_{u=1}^K\mu_{\mathrm G}(E_\ell(B_u))\biggr)
    \bigl(1+O_K(\theta^L)\bigr),
  \]
  which proves \eqref{eq:separated-digits}.
\end{proof}

\begin{proof}[Proof of Proposition~\ref{prop:symbolic-moments}]
  Write $R_i=I_i\times B_i$, and put $K_0=k_1+\cdots+k_s$.
  We may assume that $K_0\geq1$.

  For each $i\in\{1,\ldots,s\}$, put
  \[
    J_{\ell,i}:=\{j\geq0:\lambda_Gj/\ell\in I_i\},
    \qquad
    B_{i,j}:=(-1)^jB_i\,\cap\,\R_{>0}
\qquad (j\geq0).    \]
  Thus the point of $\widetilde\Xi_\ell$ indexed by $j$ in
  \eqref{eq:symbolic-process} lies in $R_i$ if and only if
  $j\in J_{\ell,i}$ and
  \[
    {x}\in\mathcal G^{-j}E_\ell(B_{i,j}).
  \]

  The descending factorial $(\widetilde\Xi_\ell(R_i))_{k_i}$ counts
  ordered $k_i$-tuples of distinct indices $j\geq0$ for which the
  corresponding points lie in $R_i$. Since the rectangles are pairwise
  disjoint, the indices occurring in such tuples for different rectangles
  are necessarily distinct as well. Thus, choosing a map
  \[
    \iota:\{1,\ldots,K_0\}\longrightarrow\{1,\ldots,s\}
  \]
  such that $\#\iota^{-1}(\{i\})=k_i$ for each $i$, we have
  \begin{equation}
    \label{eq:moment-expansion}
    \begin{aligned}
      &\mathbb E_{\mathrm{Leb}}
      \left[\prod_{i=1}^s(\widetilde\Xi_\ell(R_i))_{k_i}\right]
=
      \sum_{\substack{j_u\in J_{\ell,\iota(u)}\ (1\leq u\leq K_0)\\
                      j_1,\ldots,j_{K_0}\ \mathrm{distinct}}}
      \mathbb P_{\mathrm{Leb}}\left(
        \bigcap_{u=1}^{K_0}
        \mathcal G^{-j_u}E_\ell(B_{\iota(u),j_u})
      \right).
    \end{aligned}
  \end{equation}

  Put $\mathcal J_\ell:=\prod_{u=1}^{K_0}J_{\ell,\iota(u)}$, and
let $L=L(\ell)$ be a positive integer such that $L\to\infty$ and
  $L/\ell\to0$ as $\ell\to\infty$. We call a tuple $\boldsymbol j\in\mathcal J_\ell$
  {\emph{separated}} if
  \[
    j_u\geq L\quad(1\leq u\leq K_0),
    \qquad
    |j_u-j_v|>L\quad(u\neq v),
  \]
  and denote the set of separated tuples by
  $\mathcal J_\ell^{\mathrm{sep}}$.

  Since all the indices under consideration are $O(\ell)$, we have
  \begin{equation}
    \label{eq:close-indices}
    \#(\mathcal J_\ell\setminus\mathcal J_\ell^{\mathrm{sep}})
    \ll L\ell^{K_0-1}.
  \end{equation}
  Indeed, for every nonseparated tuple, either some index is less than
  $L$, or two indices differ by at most $L$.

Note that \(B_{i,j}\) depends only on the parity of \(j\), so that the intervals \(B_{i,j}\) range over a fixed finite family.
  By the estimate \eqref{eq:joint-digit-bound}
(applied after rearranging the indices in increasing order), each
  tuple of distinct indices contributes $O(\ell^{-K_0})$ to the sum in
  \eqref{eq:moment-expansion}. Thus the total
  contribution of the nonseparated tuples in
  \eqref{eq:moment-expansion} is $O(L/\ell)$.

  On the other hand, putting
  \[
    p_{\ell,i}(j):=\mu_{\mathrm G}(E_\ell(B_{i,j})),
  \]
  we have by \eqref{eq:separated-digits},
  for every $\boldsymbol j\in\mathcal J_\ell^{\mathrm{sep}}$,
\begin{align}
\mathbb P_{\mathrm{Leb}}\left(
        \bigcap_{u=1}^{K_0}
        \mathcal G^{-j_u}E_\ell(B_{\iota(u),j_u})
      \right)
=\biggl(\prod_{u=1}^{K_0}p_{\ell,\iota(u)}(j_u)\biggr)\, \bigl(1+O(\theta^L)\bigr)
=\prod_{u=1}^{K_0}p_{\ell,\iota(u)}(j_u)+O\bigl(\ell^{-K_0}\theta^L\bigr).
\end{align}
Here the last equality holds since $p_{\ell,i}(j)\ll\ell^{-1}$
by \eqref{eq:one-digit}.
Using \(\eqref{eq:close-indices}\) and \(p_{\ell,i}(j)\ll\ell^{-1}\),
extending the sum of products from \(\mathcal J_\ell^{\mathrm{sep}}\)
to all of \(\mathcal J_\ell\) incurs an error of \(O(L/\ell)\).
Combining the above estimates
and using \(\#\mathcal J_\ell=O(\ell^{K_0})\), we obtain
\begin{align}
\mathbb E_{\mathrm{Leb}}
      \left[\prod_{i=1}^s(\widetilde\Xi_\ell(R_i))_{k_i}\right]
=\sum_{\boldsymbol j\in\mathcal J_\ell}
      \prod_{u=1}^{K_0}p_{\ell,\iota(u)}(j_u)
      +O\left(\frac L\ell+\theta^L\right)
\hspace{50pt}
\\\label{eq:separated-moments}
=\prod_{i=1}^s \left(\sum_{j\in J_{\ell,i}}p_{\ell,i}(j)\right)^{k_i}+o(1).
\end{align}

  It remains to evaluate the sums in
  \eqref{eq:separated-moments}. Since $B_{i,j}$ depends only on the parity of $j$ and
  \[
    \#\{j\in J_{\ell,i}\: :\: j\equiv e\pod{2}\}     =\frac{\ell|I_i|}{2\lambda_G}+O(1)
\qquad (e=0,1),
  \]
  we obtain, using \eqref{eq:one-digit},
  \[
    \begin{aligned}
      \sum_{j\in J_{\ell,i}}p_{\ell,i}(j)
      &=\sum_{e=0}^1
      \left(\frac{\ell|I_i|}{2\lambda_G}+O(1)\right)
      \left(\frac{|B_{i,e}|}{\ell\log2}+O(\ell^{-2})\right)\\
      &=\frac{|I_i|}{2\lambda_G\log2}
      \sum_{e=0}^1|B_{i,e}|+O(\ell^{-1})\\
      &=\frac{|R_i|}{\zeta(2)}+O(\ell^{-1}),
    \end{aligned}
  \]
  where we have used $|B_{i,0}|+|B_{i,1}|=|B_i|$ and
  $2\lambda_G\log2=\zeta(2)$.

  Inserting this into \eqref{eq:separated-moments}
  proves the factorial-moment convergence in \eqref{eq:symbolic-moments},
and the vague convergence to a Poisson point process
in \eqref{eq:symbolic-limit}
follows by the standard factorial-moment criterion.

  Finally, let $K\subset[0,\infty)\times\mathbb R$ be compact and choose
  a bounded product rectangle $R=[0,T]\times[-M,M]$ containing $K$.
  Since \(n^H\) is a linear combination of the descending factorials \((n)_h\), \(0\leq h\leq H\), it follows from the convergence of the factorial moments for $R$ that
  \[
    \limsup_{\ell\to\infty}
    \mathbb E_{\mathrm{Leb}}[\widetilde\Xi_\ell(R)^H]<\infty.
  \]
Note also that for every $\ell\geq1$ we have the trivial bound
$\widetilde\Xi_\ell(K)\leq\widetilde\Xi_\ell(R)\leq 1+T\ell/\lambda_G$.
Hence the uniform moment bound in \eqref{eq:uniform-moments} follows.
\end{proof}

\subsubsection{Transfer from the large-digit process to the small-divisor process}

In this subsection, our goal is to transfer Poisson convergence from
the large-digit process to the
small-divisor process.
The guiding principle is that, on bounded time and mark windows,
the points of $\widetilde\Xi_{\log P}$ and $\mathcal X_P$
can be matched with negligible discrepancies in both coordinates.

The next lemma compares the point indexed by $j$ in
$\widetilde\Xi_\ell$ with the point indexed by $(q_j,p_j)$
in $\mathcal X_P$, where $\ell=\log P$.
Recall the definitions of these processes in
\eqref{eq:symbolic-process} and
\eqref{eq:lebesgue-process}.

First we recall the standard continued fraction identities. Let \(p_j/q_j=[0;a_1,\ldots,a_j]\) be the convergents of \(x\),
with
\[
  p_{-1}=1,\quad p_0=0,\qquad
  q_{-1}=0,\quad q_0=1,
\]
and
\[
  p_j=a_jp_{j-1}+p_{j-2},
  \qquad
  q_j=a_jq_{j-1}+q_{j-2}
\qquad (j\geq 1).
\]

\begin{lemma}
  \label{lem:coordinates}
  For an irrational $x\in(0,1)$, $\ell>0$ and $j\geq0$,
  define the small-divisor coordinates
  \begin{equation}
    \label{eq:divisor-coordinates}
    t_j^{\mathrm{sd}}:=\frac{\log q_j}{\ell},
    \qquad
    z_j^{\mathrm{sd}}:=\ell q_j(q_jx-p_j),
  \end{equation}
  and the large-digit coordinates
  \[
    t_j^{\mathrm{dig}}:=\frac{\lambda_Gj}{\ell},
    \qquad
    z_j^{\mathrm{dig}}:=\frac{(-1)^j\ell}{a_{j+1}}.
  \]
  Then
  \begin{equation}
    \label{eq:exact-mark}
    z_j^{\mathrm{sd}}
    =\frac{(-1)^j\ell}{a_{j+1}+c_j},
    \qquad
    c_j:=\mathcal G^{j+1}x+\frac{q_{j-1}}{q_j}
    \in(0,2).
  \end{equation}
In particular, $|z_j^{\mathrm{sd}}|<|z_j^{\mathrm{dig}}|$.

Suppose now that $M>0$ and $\ell\geq4M$.
  If $(q,n)\in\mathbb Z_{\mathrm{prim}}^2$ satisfies
  \begin{equation}
    \label{eq:bounded-mark}
    |\ell q(qx-n)|\leq M,\qquad q\geq1,
  \end{equation}
  then $(q,n)=(q_j,p_j)$ for some $j\geq0$.
Moreover, if $|z_j^{\mathrm{sd}}|\leq M$, then
  \begin{equation}
    \label{eq:mark-error}
    |z_j^{\mathrm{sd}}-z_j^{\mathrm{dig}}|    \leq\frac{4M^2}{\ell}.
  \end{equation}
  Finally, for Lebesgue-almost every $x\in(0,1)$
  and every $C>0$, we have
  \begin{equation}
    \label{eq:clock-comparison}
    \max_{0\leq j\leq C\ell}
    |t_j^{\mathrm{sd}}-t_j^{\mathrm{dig}}|
    \longrightarrow0
    \qquad\text{as }\ell\to\infty.
  \end{equation}
\end{lemma}

\begin{proof}
  The standard continued-fraction identities
  \[
    x
    =\frac{p_j[a_{j+1};a_{j+2},\ldots]+p_{j-1}}
           {q_j[a_{j+1};a_{j+2},\ldots]+q_{j-1}},
    \qquad
    p_{j-1}q_j-p_jq_{j-1}=(-1)^j,
  \]
  give \eqref{eq:exact-mark}, since
$[a_{j+1};a_{j+2},\ldots]=a_{j+1}+\mathcal G^{j+1}x$,
where $\mathcal G^{j+1}x\in(0,1)$ and
  $0\leq q_{j-1}/q_j\leq1$.

  Suppose that $M>0$ and $\ell\geq4M$.
  Condition \eqref{eq:bounded-mark} implies
  \[
    \left|x-\frac nq\right|
    \leq\frac{M}{\ell q^2}<\frac1{2q^2}.
  \]
  Hence, by Legendre's continued-fraction criterion
  \cite[Chapter~I, Cor.\ 2 to Thm.\ 6]{Lang1995}, the reduced fraction $n/q$
  is a convergent of $x$.

  If $|z_j^{\mathrm{sd}}|\leq M$, then by
  \eqref{eq:exact-mark},
$a_{j+1}+c_j\geq\frac{\ell}{M}$,
and so $a_{j+1}>\frac{\ell}{M}-2\geq\frac{\ell}{2M}$.
  Consequently,
  \[
    |z_j^{\mathrm{sd}}-z_j^{\mathrm{dig}}|
    =\frac{\ell c_j}{a_{j+1}(a_{j+1}+c_j)}
    \leq\frac{4M^2}{\ell},
  \]
  proving \eqref{eq:mark-error}.

Finally, the identity
  \[
    \prod_{m=0}^{j-1}\mathcal G^m x
    =\frac1{q_j+q_{j-1}\mathcal G^j x},
  \]
  which follows by induction using
  $1/\mathcal G^j x=a_{j+1}+\mathcal G^{j+1}x$
  and the recurrence relation for $q_j$, implies
  \[
    \log q_j
    =\sum_{m=0}^{j-1}-\log\mathcal G^m x+O(1).
  \]
  By Birkhoff's ergodic theorem for the Gauss map,
  \begin{equation}
    \label{eq:gauss-clock}
    \frac1j\sum_{m=0}^{j-1}-\log\mathcal G^m x
    \longrightarrow
    \int_0^1-\log u\,d\mu_{\mathrm G}(u)
    =\lambda_G
  \end{equation}
  for $\mu_{\mathrm G}$-almost every $x$, and hence for
  Lebesgue-almost every $x$, by equivalence of the two measures.
  Thus $\log q_j-\lambda_Gj=o(j)$ for Lebesgue-almost every $x$,
  and for each such $x$ and every $C>0$,
  \[
    \max_{0\leq j\leq C\ell}|t_j^{\mathrm{sd}}-t_j^{\mathrm{dig}}|
    =\frac1\ell\max_{0\leq j\leq C\ell}|\log q_j-\lambda_Gj|
    \longrightarrow0.
  \]
  This proves \eqref{eq:clock-comparison}.
\end{proof}

\begin{proof}[Proof of Theorem~\ref{thm:lebesgue-poisson}]
  Put $\ell=\log P$, and use the notation of
  Lemma~\ref{lem:coordinates}.

  First, fix a compact set $K\subset[0,\infty)\times\mathbb R$,
  and choose $T\geq1$ and $M>0$ such that
  $K\subset[0,T]\times[-M,M]$.
  Since $q_j\geq F_{j+1}$, where $(F_j)$ is the Fibonacci sequence
($F_0=0$, $F_1=1$),
  there exists a constant $C>0$ such that, for $\ell\geq1$,
  \[
    q_j\leq e^{T\ell}\ \Longrightarrow\ j\leq C\ell.
  \]
  We also take $C\geq T/\lambda_G$.
  For $\ell\geq\max(1,4M)$, Lemma~\ref{lem:coordinates}
  implies that every point of $\mathcal X_P$ in $K$ corresponds to a term
in the sum \eqref{eq:lebesgue-process} indexed by
$(k,n)=(q_j,p_j)$ for some $0\leq j\leq C\ell$.
For this $j$ we have $|z_j^{\mathrm{sd}}|\leq M$ (see \eqref{eq:divisor-coordinates})
and by \eqref{eq:mark-error},
  \[
    |z_j^{\mathrm{dig}}|
    \leq M+\frac{4M^2}{\ell}\leq2M.
  \]
  Hence, with $K_*:=[0,\lambda_G C]\times[-2M,2M]$, we have
  \begin{equation}
    \label{eq:count-comparison}
    \mathcal X_P(K)\leq\widetilde\Xi_\ell(K_*).
  \end{equation}
Combining this with \eqref{eq:uniform-moments}, we obtain
uniform bounds for every fixed moment of $\mathcal X_P(K)$
for all sufficiently large $P$.
 For $P$ in a bounded subinterval
  of $[3,\infty)$, the count $\mathcal X_P(K)$ is bounded uniformly
  in $P$ and $x$, since both $k$ and $n$ are bounded for the
  pairs $(k,n)$ contributing to the count (see \eqref{eq:lebesgue-process}).
  Thus
  \begin{equation}
    \label{eq:exact-moments}
    \sup_{P\geq3}\mathbb E_{\mathrm{Leb}}[\mathcal X_P(K)^H]
    <\infty
    \qquad(H\geq1).
  \end{equation}

Next, let $f\in C_c([0,\infty)\times\mathbb R)$, and choose
$T,M,C,K_*$ as above with $K=\operatorname{supp}f$.
By \eqref{eq:lebesgue-process},
\eqref{eq:symbolic-process} and
Lemma~\ref{lem:coordinates},
for $\ell\geq\max(1,4M)$ we have
\[
    \int f\,d\mathcal X_P-\int f\,d\widetilde\Xi_\ell
    =\sum_{0\leq j\leq C\ell}
      \bigl(f(t_j^{\mathrm{sd}},z_j^{\mathrm{sd}})
      -f(t_j^{\mathrm{dig}},z_j^{\mathrm{dig}})\bigr).
  \]
  If a summand is nonzero, at least one of the two points lies
  in $K$. Since $|z_j^{\mathrm{sd}}|<|z_j^{\mathrm{dig}}|$,
  we then have $|z_j^{\mathrm{sd}}|\leq M$, and hence, by
  \eqref{eq:mark-error},
  \[
    |z_j^{\mathrm{sd}}-z_j^{\mathrm{dig}}|\leq\frac{4M^2}{\ell},
    \qquad (t_j^{\mathrm{dig}},z_j^{\mathrm{dig}})\in K_*.
  \]
  Let $\omega_f$ be the modulus of continuity of $f$ with respect
  to the $\ell^1$-metric, and put
  \[
    \Delta_\ell:=\max_{0\leq j\leq C\ell}
      |t_j^{\mathrm{sd}}-t_j^{\mathrm{dig}}|+\frac{4M^2}{\ell}.
  \]
  It follows that
  \[
    \left|\int f\,d\mathcal X_P-\int f\,d\widetilde\Xi_\ell\right|
    \leq\omega_f(\Delta_\ell)\,\widetilde\Xi_\ell(K_*).
  \]
  By \eqref{eq:clock-comparison},
  $\Delta_\ell\to0$ almost surely, and hence
  $\omega_f(\Delta_\ell)\to0$ almost surely. Moreover, by
  \eqref{eq:uniform-moments}, $\widetilde\Xi_\ell(K_*)$ is
  bounded in probability. Thus the difference of the two integrals
  tends to zero in probability.
  Let $\Pi$ be a Poisson point process with intensity
  $\zeta(2)^{-1}\,dt\,dz$. By
  \eqref{eq:symbolic-limit}
  and Slutsky's theorem, we obtain
  \[
    \int f\,d\mathcal X_P\ \xRightarrow{}\ \int f\,d\Pi.
  \]
  Applying this to every nonnegative $f\in C_c([0,\infty)\times\mathbb R)$,
we obtain the vague convergence in distribution
asserted in \eqref{eq:lebesgue-limit}
(see, e.g.,\ \cite[Theorem~16.16]{Kallenberg2002}).

Finally, let $R_1,\ldots,R_s$ and $k_1,\ldots,k_s$ be as in
  the statement of the theorem. To prove
  \eqref{eq:lebesgue-moments}, put
  $K_0:=\sum_{i=1}^s k_i$. We may assume that $K_0\geq1$,
  since otherwise both sides of
  \eqref{eq:lebesgue-moments} equal $1$.
  Since the intensity measure of $\Pi$ is absolutely continuous,
  $\Pi(\partial R_i)=0$ almost surely for each $i$, and hence
  \[
    (\mathcal X_P(R_1),\ldots,\mathcal X_P(R_s))
    \xRightarrow{}(\Pi(R_1),\ldots,\Pi(R_s))
  \]
(see, e.g., \cite[Theorem~16.16]{Kallenberg2002}).
  In particular, setting
  \[
    Y_P:=\prod_{i=1}^s(\mathcal X_P(R_i))_{k_i},
    \qquad
    Y:=\prod_{i=1}^s(\Pi(R_i))_{k_i},
  \]
  we have $Y_P\xRightarrow{}Y$.
  Choosing a compact set $K$ containing all the $R_i$,
  we have
  \[
    Y_P^2\leq\mathcal X_P(K)^{2K_0}.
  \]
  Thus, by \eqref{eq:exact-moments},
  the random variables $Y_P$ are uniformly integrable,
  and consequently
  \[
    \mathbb E_{\mathrm{Leb}}[Y_P]
    \longrightarrow\mathbb E[Y]
 =\prod_{i=1}^s\left(\frac{|R_i|}{\zeta(2)}\right)^{k_i}.
  \]
\end{proof}

\subsection{{The Poisson limit theorem for reduced fractions with a fixed denominator}}
To prove {the Poisson limit for the fixed denominator point processes $\Xi_Q^{\pm}$ in Theorem~\ref{thm:poisson-halves}}, we will cover the time window $[0,1/2]$ in two steps.

First, on the {truncated time window \([0,1/2-\eta]\)}, we can transfer the factorial-moment convergence from the Lebesgue Poisson theorem~\ref{thm:lebesgue-poisson} to the fixed-denominator process.
{The functions \(F_{Q,Y}^{\sigma}\) defined below are step functions of \(x\).}
{We use reduced-residue discrepancy to compare their
reduced-residue averages with their Lebesgue averages.}

For the {remaining interval $[1/2-\eta, 1/2]$, we will use the first moment method to show that for every fixed $M>0$, the probability that $\Xi_Q^\pm$ has at least one point in $[1/2-\eta,1/2]\times[-M,M]$ is small when $\eta$ is small and $Q$ is sufficiently large}. Combining with the first point, the vague convergence follows as $\eta\downarrow 0$.

\subsubsection{Factorial moment convergence {on the truncated time window}}
We have the following elementary estimate for step functions.
{For the discrepancy inequality for functions of
bounded variation, see \cite[Lemma~9]{AistleitnerBordaHauke2024}.}

Let $\tau(Q)$ denote the number of positive divisors of $Q$. For a bounded function $G:[0,1]\to\mathbb{C}$, write $\lVert G\rVert_\infty=\sup_{x\in[0,1]}\lvert G(x)\rvert$.

{
\begin{lemma}
  \label{lem:residue-discrepancy}
  For every \(Q\geq2\),
  \[
    \sup_{0\leq x\leq1}
    \left|
      \frac1{\varphi(Q)}
        \#\{1\leq a\leq xQ:(a,Q)=1\}-x
    \right|
    \leq\frac{\tau(Q)}{\varphi(Q)}.
  \]
  Consequently, if \(G:[0,1]\to\mathbb C\) is a bounded step function
  with at most \(J\) discontinuities, then
  \[
    \left\lvert
      \frac{1}{\varphi(Q)}\sum_{a\in U_Q}G(a/Q)
      -\int_0^1G({x})\,d{x}
    \right\rvert
    \leq 2J\lVert G\rVert_\infty\frac{\tau(Q)}{\varphi(Q)}.
  \]
\end{lemma}

\begin{proof}
{
Recall that the M\"obius function is defined by
\[
  \mu(d)=
  \begin{cases}
    1, & d=1,\\
    (-1)^r, & d\text{ is a product of \(r\) distinct primes},\\
    0, & d\text{ is divisible by the square of a prime}.
  \end{cases}
\]
}

We use the following identity for the M\"obius function,
\[  \mathbf1_{(m,Q)=1}
    =\sum_{d\mid(m,Q)}\mu(d),
\]
and the following identity that comes from it,
\[
   \varphi(Q)=\sum_{d\mid Q}\mu(d)\frac Qd.
\]
Thus we have that uniformly for \(0\leq x\leq1\),
\[
  \#\{1\leq a\leq xQ:(a,Q)=1\}
  =\sum_{d\mid Q}\mu(d)
    \left\lfloor\frac{xQ}{d}\right\rfloor
  =x\varphi(Q)+O(\tau(Q)),
\]
which proves the first assertion. For each \(d\mid Q\), put \(m=Q/d\)
and compare \(G(j/m)\) with \(G(x)\) on the cell
\(((j-1)/m,j/m]\). The two agree on every cell containing no
discontinuity. There are at most \(J\) other cells, and the error on
each is at most \(2\lVert G\rVert_\infty/m\). Thus
\[
  \left|\sum_{j=1}^m G(j/m)-m\int_0^1 G(x)\,dx\right|
  \leq 2J\lVert G\rVert_\infty.
\]
By M\"obius inversion, the error before normalization is the sum of
the above errors with weights \(\mu(d)\). Dividing by
\(\varphi(Q)\) gives the second assertion.
\end{proof}
}

{
{
{For the rest of this section, we fix finitely many pairwise disjoint bounded product
rectangles
\[
  R_i=I_i\times B_i
  \subset[0,1/2]\times[-M,M],
  \qquad 1\leq i\leq s,
\]
where we may include or exclude either endpoint of each interval. }
}
We also fix the factorial moment orders
\((k_1,\ldots,k_s)\in\mathbb Z_{\geq0}^s\) with
\({K_0}:=\sum_{i=1}^s k_i\geq1\). {
{For \(1\leq Y\leq\sqrt Q\) and \(x\in[0,1)\), define the truncated processes}
\begin{equation}
  \label{eq:truncated-processes}
  \begin{aligned}
    \Xi_{Q,Y}^{+}(x)
      &:=
      \sum_{\substack{(q,n)\in\mathbb Z_{\mathrm{prim}}^2\\
                      1\leq q\leq Y}}
      \delta_{\left(
        \log q/\log Q,\,(\log Q)q(qx-n)
      \right)},\\
    \Xi_{Q,Y}^{-}(x)
      &:=
      \sum_{\substack{(q,n)\in\mathbb Z_{\mathrm{prim}}^2\\
                      1\leq q\leq Y}}
      \delta_{\left(
        \log q/\log Q,\,-(\log Q)q(qx-n)
      \right)}.
  \end{aligned}
\end{equation}
{
Let \(\rho(T,v):=(T,-v)\).  The definitions give the reflection identity
\begin{equation}
  \label{eq:reflection}
  \Xi_{Q,Y}^{-}(x)=\rho_{\#}\Xi_{Q,Y}^{+}(x).
\end{equation}
}
Define the {mixed factorial}
\[
  F_{Q,Y}^{\sigma}(x)
    :=\prod_{i=1}^s
      \bigl(\Xi_{Q,Y}^{\sigma}(x)(R_i)\bigr)_{k_i}.
\]
}

{
\begin{lemma}
  \label{lem:step-complexity}
  Uniformly for \(1\leq Y\leq\sqrt Q\) and
  \(\sigma\in\{+,-\}\), for all sufficiently large \(Q\),
  \[
    \lVert F_{Q,Y}^{\sigma}\rVert_\infty
      {\ll_{{K_0}}}(\log Q)^{{K_0}},
    \qquad
    \#\operatorname{disc}\!\left(F_{Q,Y}^{\sigma}\right)
      {\ll_{s,M}}Y^2,
  \]
  {Here \(\#\operatorname{disc}(F)\) denotes the number
  of discontinuities of \(F\).}
\end{lemma}
\begin{proof}
If a point in the process \(\Xi_{Q,Y}^{\sigma}\), indexed by
\((q,n)\), lies in one of the fixed rectangles $  R_i
  \subset[0,1/2]\times[-M,M]$, then $q\le Q^{\frac 12}$ and
\[
  \left|x-\frac nq\right|
    \leq\frac{M}{(\log Q)q^2}
    <\frac1{2q^2}
\]
for all sufficiently large \(Q\). Legendre's criterion therefore makes
\(n/q\) a continued-fraction convergent of \(x\). Since consecutive
convergent denominators grow at least at the Fibonacci rate, there are
only \(O(\log Q)\) relevant pairs $(q,n)$ with $q\le Q^{\frac 12}$ for any \(x\).
{Since the rectangles are pairwise disjoint, the total
number of their points is therefore \(O(\log Q)\), with an absolute
implied constant.  Taking the degree-\({K_0}\) product gives the stated
\(L^\infty\) bound with implied constant depending only on \({K_0}\).}

{
Recall \(R_i=I_i\times B_i\), and put
\(\varepsilon_+=1\) and \(\varepsilon_-=-1\). The number of points of $ \Xi_{Q,Y}^{\sigma}(x)$ in the rectangle \(R_i\)
is
\begin{equation}
  \label{eq:truncated-count}
   \Xi_{Q,Y}^{\sigma}(x)(R_i)
  =\sum_{\substack{(q,n)\in\mathbb Z_{\mathrm{prim}}^2\\
                    1\leq q\leq Y\\
                    \log q/\log Q\in I_i}}
      \mathbf1_{B_i}\!\left(
        \varepsilon_\sigma(\log Q)q(qx-n)
      \right).
\end{equation}
Thus we need to count the discontinuities of the above function of $x$, then sum over $1\le i\le s$ as there are $s$ disjoint rectangles.

For each pair \((q,n)\), {the summand in \eqref{eq:truncated-count}} is an indicator of an interval in \(x\), whose discontinuities are
\[
  x=\frac nq+
    \frac{\varepsilon_\sigma v}{(\log Q)q^2},
  \qquad v\in\partial B_i.
\]

{Thus summing over \(1\leq i\leq s\) gives at most
\(2s\) possible discontinuities for each \((q,n)\).}

For each \(q\), only \(O_M(q)\) integers \(n\) are allowed as
\(x\in[0,1]\). Summing over all pairs \((q,n)\) with \(q\leq Y\) gives
\[
  \sum_{q\leq Y}{O_{s,M}}(q)
  ={O_{s,M}}(Y^2)
\]
possible discontinuity points.
}
Forming {descending factorials} and products creates no new discontinuity
locations.
\end{proof}
}

{
\begin{corollary}
  \label{cor:moment-transfer}
  {
  Fix \(\eta\in(0,1/2)\), suppose that
  \(R_i\subset[0,1/2-\eta]\times[-M,M]\) for every \(1\le i\le s\). Then, for either
  \(\sigma\in\{+,-\}\), {as \(Q\to\infty\) through the
  positive integers,}
  \begin{equation}
    \label{eq:truncated-moments}
    \frac1{\varphi(Q)}
      \sum_{a\in U_Q}
        \prod_{i=1}^s
        \bigl(\Xi_Q^\sigma({a})(R_i)\bigr)_{k_i}
    \longrightarrow
      \prod_{i=1}^s
        \left(\frac{|R_i|}{\zeta(2)}\right)^{k_i}.
  \end{equation}
  }
\end{corollary}

\begin{proof}
{For all sufficiently large positive integers \(Q\)
and every \(Y\) with \(1\leq Y\leq\sqrt Q\), apply
Lemma~\ref{lem:residue-discrepancy} with
the bounds from
Lemma~\ref{lem:step-complexity}. This gives}
  \begin{equation}
    \label{eq:grid-transfer}
    \left|
      \frac1{\varphi(Q)}
      \sum_{a\in U_Q}
        \prod_{i=1}^s
        \bigl(\Xi_{Q,Y}^{\sigma}({a/Q})(R_i)\bigr)_{k_i}
      -\int_0^1
        \prod_{i=1}^s
        \bigl(\Xi_{Q,Y}^{\sigma}(x)(R_i)\bigr)_{k_i}\,dx
    \right|
    {\ll_{{K_0},s,M}}
      (\log Q)^{{K_0}}Y^2\frac{\tau(Q)}{\varphi(Q)}.
  \end{equation}
{For \(Y=\lfloor Q^{1/2-\eta}\rfloor\), the right-hand side of
\eqref{eq:grid-transfer} is}
  \[
    Q^{-2\eta+o(1)}=o(1).
  \]
{Here we used
\(\tau(Q)Q/\varphi(Q)=Q^{o(1)}\). Since the rectangles lie in
the {truncated time window},} {for every \(a\in U_Q\) and
\(1\leq i\leq s\),
\[
  {
  \begin{aligned}
    \Xi_Q^+(a)(R_i)&=\Xi_{Q,Y}^+(a/Q)(R_i),\\
    \Xi_Q^-(a)(R_i)&=\Xi_{Q,Y}^-\bigl((Q-\overline a)/Q\bigr)(R_i).
  \end{aligned}}
\]
}{Since \(a\mapsto Q-\overline a\) permutes \(U_Q\), the average
for the second half equals the average of the truncated product at \(a/Q\)
in \eqref{eq:grid-transfer}.}
{For {the first half $\Xi_Q^+$}, the Lebesgue integral in
\eqref{eq:grid-transfer} is therefore the
corresponding factorial moment of \(\mathcal X_Q\), and
\eqref{eq:lebesgue-moments} in
Theorem~\ref{thm:lebesgue-poisson} gives the limit
in \eqref{eq:truncated-moments}. For the
{second half \(\Xi_Q^-\)}, use
\eqref{eq:reflection}; reflection in the
mark coordinate preserves both rectangle area and the intensity
\(\zeta(2)^{-1}\,dT\,dv\). Thus we get the same Poisson factorial
moment for the second half.}
\end{proof}
}
}

{We have now estimated the error in the factorial moments for
the {truncated time window} \(q\leq Q^{1/2-\eta}\).}

{We now consider the remaining interval $[1/2-\eta, 1/2]$}. We use an $L^1$ estimate to show that the probability of finding a point in {$[1/2-\eta,1/2]\times[-M,M]$ for fixed $M>0$} is small.
{Heuristically, the average contribution of each denominator \(q\) is
\(O(M/((\log Q)q))\). Since the harmonic sum over {\(Q^{1/2-\eta}\leq q\leq Q^{1/2}\)} is \(\eta\log Q+O(1)\), we expect the first moment to be \(O(M\eta)\).}
{
\begin{proposition}
  \label{prop:endpoint-count}
  Fix \({M}\geq0\) and
  \(0<{\eta}<{1/2}\).
  {
  Let \(D_{\eta,M}=[1/2-\eta,1/2]\times[-M,M]\).}
  For \(\sigma\in\{+,-\}\) and every \(\delta>0\), uniformly in \({\eta}\),
  \begin{equation}
    \label{eq:endpoint-mean}
    \frac1{\varphi(Q)}
      \sum_{a\in U_Q}\Xi_Q^\sigma(a)(D_{\eta,M})
    \leq
      \frac{2{M}}{\log Q}\bigl({\eta}\log Q+O(1)\bigr)
      +O_\delta(Q^{-{\frac12}+\delta}).
  \end{equation}
  Consequently,
  \[
    \lim_{{\eta}\downarrow0}\limsup_{Q\to\infty}
      \frac1{\varphi(Q)}
      \sum_{a\in U_Q}\Xi_Q^\sigma(a)(D_{\eta,M})=0,
  \]
  {and by Markov's inequality
  we have}
  {
  \begin{equation}
    \label{eq:endpoint-probability}
    \mathbb P_Q\bigl(\Xi_Q^\sigma(D_{\eta,M})\geq1\bigr)
    \leq\frac1{\varphi(Q)}
      \sum_{a\in U_Q}\Xi_Q^\sigma(a)(D_{\eta,M})
    \leq\frac{2{M}}{\log Q}
      \bigl({\eta}\log Q+O(1)\bigr)
      +O_\delta(Q^{-1/2+\delta}).
  \end{equation}
  It follows that
  \[
    \lim_{{\eta}\downarrow0}\limsup_{Q\to\infty}
      \mathbb P_Q\bigl(\Xi_Q^\sigma(D_{\eta,M})\geq1\bigr)=0.
  \]
  }
\end{proposition}

{
\begin{proof}
\noindent\emph{Reduction to a congruence.}
If \((q,n)\) contributes to
\(\Xi_Q^+(a)(D_{\eta,M})\), then, with \(u=aq-Qn\),
\[
  |u|\leq\frac{{M}Q}{({\log Q})q}.
\]
Since we only need an upper bound, we drop the condition \((q,n)=1\).
Once we fix \(a,q,u\), the equation determines \(n\) uniquely.
This value is an integer if and only if \(qa\equiv u\pmod Q\). Thus
\begin{equation}
  \label{eq:congruence-bound}
  \frac1{\varphi(Q)}
    \sum_{a\in U_Q}\Xi_Q^+(a)(D_{\eta,M})
  \leq
  \frac1{\varphi(Q)}
  \sum_{\substack{{Q^{1/2-{\eta}}\leq q\leq Q^{1/2}}}}
  \sum_{\substack{u\in\mathbb Z\\|u|\leq {M}Q/(({\log Q})q)}}
    \#\{a\in U_Q:qa\equiv u\pmod Q\}.
\end{equation}

\smallskip
\noindent\emph{Counting the solutions.}
Fix \(q\) and put
\[
  g=(q,Q),\qquad {Q_1}:=\frac Qg,\qquad q_1=\frac qg.
\]
Then \((q_1,{Q_1})=1\). {If the congruence
\(qa\equiv u\pmod Q\) has a solution \(a\in U_Q\), then
\(u=gu_1\) for some \(u_1\in\mathbb Z\)}. Dividing by the common factor, we get
\(q_1a\equiv u_1\pmod{{Q_1}}\). The unique solution
modulo \({Q_1}\) is a unit if and only if
\((u_1,{Q_1})=1\). By the Chinese
remainder theorem, reduction from
\((\mathbb Z/Q\mathbb Z)^\times\) onto
\((\mathbb Z/{Q_1}\mathbb Z)^\times\) is surjective and every fiber has
size \(\varphi(Q)/\varphi({Q_1})\). Therefore
\begin{equation}
  \label{eq:unit-solutions}
  \frac1{\varphi(Q)}
  \#\{a\in U_Q:qa\equiv u\pmod Q\}
  =
  \begin{cases}
    1/\varphi({Q_1}), & u=gu_1\text{ and }(u_1,{Q_1})=1,\\
    0, & \text{otherwise}.
  \end{cases}
\end{equation}
For \(Q_1\geq Q/q>1\) and \(X\geq0\), an application of M\"obius inversion as in
Lemma~\ref{lem:residue-discrepancy} gives
\begin{equation}
  \label{eq:residue-count}
  \#\{v\in\mathbb Z:|v|\leq X,\ (v,{Q_1})=1\}
  =\frac{2X\varphi({Q_1})}{{Q_1}}
    +O(\tau({Q_1})).
\end{equation}

Taking
\(X={M}{Q_1}/(({\log Q})q)\) in
\eqref{eq:residue-count}, equations
\eqref{eq:congruence-bound} and
\eqref{eq:unit-solutions} show that a fixed \(q\)
contributes at most
{
\begin{equation}
  \label{eq:denominator-bound}
  \begin{aligned}
  &\frac1{\varphi(Q)}
    \sum_{\substack{u\in\mathbb Z\\
      |u|\leq gX}}
      \#\{a\in U_Q:qa\equiv u\pmod Q\}\\
  ={}&\frac1{\varphi(Q_1)}
    \#\{u_1\in\mathbb Z:|u_1|\leq X,\ (u_1,Q_1)=1\}\\
  ={}&\frac{2{M}}{(\log Q)q}
    +O\!\left(\frac{\tau(Q_1)}{\varphi(Q_1)}\right),
  \qquad \text{with } Q_1=\frac{Q}{(q,Q)}.
\end{aligned}
\end{equation}
}

\smallskip
\noindent\emph{Summation over {\(Q^{1/2-\eta}\leq q\leq Q^{1/2}\)}.}
{For the main term in
\eqref{eq:denominator-bound}, summation over \(q\)
gives}
\[
  \frac{2{M}}{{\log Q}}
  \sum_{\substack{{Q^{1/2-{\eta}}\leq q\leq Q^{1/2}}}}\frac1q
  \leq
  \frac{2{M}}{{\log Q}}
    \bigl({\eta}\log Q+O(1)\bigr).
\]
For the error term, we can bound its sum loosely by
\[
  \mathcal E_Q
    :=\sum_{1\leq q\leq Q^{\frac12}}
      \frac{\tau(Q/(q,Q))}{\varphi(Q/(q,Q))}.
\]

For each fixed value of \(g\mid Q\), we group all the \(q\) with
\((q,Q)=g\). There are at most \(\sqrt Q/g\) such \(q\), so
\[
  \mathcal E_Q
  \leq
  \sum_{\substack{g\mid Q\\g\leq\sqrt Q}}
    \frac{\sqrt Q}{g}\frac{\tau(Q/g)}{\varphi(Q/g)}
  \ll_\delta \frac1{\sqrt Q}
    \sum_{\substack{g\mid Q\\g\leq\sqrt Q}}(Q/g)^{\delta/2}
  \ll_\delta Q^{-1/2+\delta},
\]
where we used \(n\tau(n)/\varphi(n)\ll_\delta n^{\delta/2}\) and
\(\tau(Q)\ll_\delta Q^{\delta/2}\). This proves
\eqref{eq:endpoint-mean} for {the first half $\Xi_Q^+$}.

\smallskip
\noindent\emph{{The second half \(\Xi_Q^-\).}}
{Note that replacing \(a\) by \(Q-\overline a\) permutes \(U_Q\).
Since \([-M,M]\) is symmetric about zero, changing the sign of the mark does not affect the count. Thus the same bound holds for {the average of the count for \(\Xi_Q^-\)}.}
{For either choice of $\sigma\in\{+,-\}$, Markov's inequality gives \eqref{eq:endpoint-probability}.}
\end{proof}
}
}

{
\begin{proof}[Proof of Theorem~\ref{thm:poisson-halves}]
{
Fix \(\sigma\in\{+,-\}\), \(\eta\in(0,1/2)\), and \(M>0\). We first
consider the {restricted region}
\([0,1/2-\eta]\times[-{M},{M}]\). Let
{\(R_1,\ldots,R_s\) be pairwise disjoint bounded product rectangles}
with arbitrary endpoint conventions, all contained in
\([0,1/2-\eta]\times[-{M},{M}]\).
{By Corollary~\ref{cor:moment-transfer},
we have}
\[
  \frac1{\varphi(Q)}\sum_{a\in U_Q}
    \prod_{i=1}^s
      \bigl(\Xi_Q^\sigma({a})(R_i)\bigr)_{k_i}
  \longrightarrow
  \prod_{i=1}^s
    \left(\frac{|R_i|}{\zeta(2)}\right)^{k_i}.
\]

Thus the restriction of \(\Xi_Q^\sigma\) to the {truncated time window with marks in \([-M,M]\)}
converges vaguely to the corresponding restriction of
\(\PPP(\zeta(2)^{-1}\,dT\,dv)\).
More explicitly,
\[
  \left.\Xi_Q^\sigma\right|_{[0,1/2-\eta]\times
    [-{M},{M}]}
  {\xRightarrow[Q\to\infty]{\,\mathrm{vague}\,}}
  \left.\PPP\!\left(\zeta(2)^{-1}\,dT\,dv\right)\right|_{
    [0,1/2-\eta]\times[-{M},{M}]}.
\]
}

{
{It remains to prove that the contribution from \([1/2-\eta,1/2]\)} is negligible and then apply the converging-together argument.
{For every fixed \(M>0\),} by \eqref{eq:endpoint-probability}, {we have}
\[
  \lim_{\eta\downarrow0}\limsup_{Q\to\infty}
  \mathbb P_Q\!\left(
    \Xi_Q^\sigma({[1/2-\eta,1/2]\times[-M,M]})\geq1
  \right)=0.
\]
For the Poisson point process \(\Pi\) in
Theorem~\ref{thm:poisson-halves}, we also have
\[
  \mathbb P\!\left(
    \Pi({[1/2-\eta,1/2]\times[-M,M]})\geq1
  \right)
  \leq\frac{2{M}\eta}{\zeta(2)}
  \longrightarrow0.
\]

{
The {convergence on the truncated time window} and the
two {estimates for {\([1/2-\eta,1/2]\times[-M,M]\)}} above show that, for every
\(f\in C_c([0,1/2]\times\mathbb R)\),
\[
  \langle\Xi_Q^\sigma,f\rangle
  \xRightarrow[Q\to\infty]{}
  \langle\Pi,f\rangle.
\]

{
This also implies that for every \(f\in C_c^+([0,1/2]\times\mathbb R)\),
\[
  \mathbb E e^{-\langle\Xi_Q^\sigma,f\rangle}
  \longrightarrow
  \mathbb E e^{-\langle\Pi,f\rangle},
\]
which is the Laplace-functional criterion for convergence in distribution for random point processes.
It follows that
\begin{equation}
  \label{eq:half-limit}
  \Xi_Q^\sigma
  \xRightarrow[Q\to\infty]{\,\mathrm{vague}\,}
  \Pi
\end{equation}
on \([0,1/2]\times\mathbb R\). Hence the proof is finished. In Lemma~\ref{lem:converging-together} we provide more details for this probabilistic converging-together argument.
}
}
}
{
}
\end{proof}
}

\section{Joint convergence of the two halves to independent Poisson point processes}
\label{sec:joint-limit}

In this section, {we prove that $\Xi_Q^+$ and $\Xi_Q^-$, associated with the first and second halves, respectively, converge jointly to independent Poisson point processes. To do so, we generalize} Shkredov's result \cite{Shkredov2021} on bilinear forms in Kloosterman sums over short intervals to arbitrary moduli.

{
{Recall that for \(a\in U_Q\), \(\overline a\in U_Q\) denotes its inverse modulo \(Q\).
Recall from \eqref{eq:first-half} and
\eqref{eq:second-half} that}
\begin{equation}
  \begin{aligned}
  \Xi_Q^+(a)
  &=\sum_{\substack{(k,n)\in\mathbb Z_{\mathrm{prim}}^2\\
                    1\leq k\leq Q^{1/2}}}
    \delta_{\left(
      \log k/\log Q,\,
      (\log Q)k\left(k\frac{a}{Q}-n\right)
    \right)},\\
  \Xi_Q^-({a})
  &=\sum_{\substack{(k,n)\in\mathbb Z_{\mathrm{prim}}^2\\
                    1\leq k{<} Q^{1/2}}}
    \delta_{\left(
      \log k/\log Q,\,
      -(\log Q)k
        \left(k\frac{Q-\overline a}{Q}-n\right)
    \right)}.
  \end{aligned}
  \label{eq:rational-processes}
\end{equation}
{Both processes depend on the same random residue \(a\). The first uses
\(a/Q\) and the second uses \((Q-\overline a)/Q\). This relation leads
to Kloosterman sums in the mixed factorial moments of
\((\Xi_Q^+(a),\Xi_Q^-(a))\).}

Before stating the main theorem, we recall a few definitions. For a Borel set \(B\subset[0,1/2]\times\mathbb R\), we write
\[
  \Xi_Q^\sigma(a)(B)
  :=\int\mathbf1_B\,d\Xi_Q^\sigma(a)
\]
for its number of atoms in \(B\).
{
For nonnegative integers \(n\) and \(k\), recall that \((n)_k\) is the
\(k\)-th descending factorial of \(n\), with \((n)_0\) interpreted as \(1\).
\begin{equation}
  (n)_0:=1,
  \qquad
  (n)_k:=n(n-1)\cdots(n-k+1)\quad(k\geq1).
  \label{eq:falling-factorial}
\end{equation}
}
Finally, put
\(
  \lambda(dT\,dv):=\zeta(2)^{-1}\,dT\,dv.
\)}

{Recall that for \(0<\eta<1/2\), we call \([0,1/2-\eta]\) the
truncated time window. {The remaining interval is \([1/2-\eta,1/2]\).}}

{The proof below establishes the
joint vague-convergence assertion and the mixed factorial-moment limits
on each fixed {truncated time window}, using
\eqref{eq:truncated-moments} and
\eqref{eq:endpoint-probability}.
The arbitrary-modulus Kloosterman estimate is proved in
Section~\ref{sec:sifted-sums}.}
\begin{theorem}
  \label{thm:joint-poisson}
Let $a$ be uniformly distributed on $U_Q$.
  Then, as $Q\to\infty$ through the positive integers,
  \[
    \bigl(\Xi_Q^+,\Xi_Q^-\bigr)
    \xRightarrow{\,\mathrm{vague}\,}
    \bigl(\Pi^+,\Pi^-\bigr)
  \]
  in the product vague topology on point measures on $[0,1/2]\times\mathbb{R}$, where $\Pi^+$ and $\Pi^-$ are independent Poisson point processes with intensity $\lambda$.

\end{theorem}

{Let $A_i$ and $B_j$, $ 1\le i\le m$ and $1\le j\le n$ be bounded rectangles contained in a
fixed {truncated time window}, by the {factorial-moment limits for each half}
\eqref{eq:truncated-moments}, it suffices to prove the following covariance estimate}
\begin{equation}
  \label{eq:mixed-covariance}
 \mathbb{E}\!\left[
      \prod_{i=1}^m\bigl(\Xi_Q^+(A_i)\bigr)_{r_i}
      \prod_{{j}=1}^n
        \bigl(\Xi_Q^-(B_{{j}})\bigr)_{s_{{j}}}
    \right]
    -
     \mathbb{E}\!\left[
      \prod_{i=1}^m\bigl(\Xi_Q^+(A_i)\bigr)_{r_i}\right]
    \mathbb{E}\!\left[
      \prod_{{j}=1}^n
        \bigl(\Xi_Q^-(B_{{j}})\bigr)_{s_{{j}}}
    \right]
    \xrightarrow[Q\to\infty]{} 0.
\end{equation}
{In fact, we could take the family of rectangles $B_j$ to be identical with the family $A_i$, which is more standard since we are considering the pair of random measures. Here we keep the two families distinct for transparency.}\subsection{{A formula for the covariance in terms of Kloosterman sums}}
To proceed, we first restrict to the {truncated time window}
$[0,1/2-{\eta}]$ for some $\eta>0$.
{On this window, we smooth in the mark coordinate and
truncate the resulting Fourier expansions to short intervals.}
{At the end, we recover joint vague
convergence on {\([0,1/2]\) using the bound in \eqref{eq:endpoint-probability}}
{for the probability of having at least one point in \([1/2-\eta,1/2]\times[-M,M]\) for fixed \(M>0\).}}

Fix $0<{\eta}<1/2$. Given the rectangles $A_i$ and $B_j$ in $[0,1/2]\times \mathbb R$,
{with pairwise disjointness required separately among the
\(A_i\)'s and among the \(B_j\)'s, allowing intersections between the two families,}
we define the {region over the truncated time window
and the {\emph{restricted rectangles}}} by
\begin{equation}
\label{eq:restricted-rectangles}
  E_{{\eta}}^{\mathrm{core}}
  :=\left[0,\frac12-{\eta}\right]\times\mathbb{R},
  \qquad
  A_i^{\mathrm{core}}:=A_i\cap E_{{\eta}}^{\mathrm{core}},
  \qquad
  B_{{j}}^{\mathrm{core}}
  :=B_{{j}}\cap E_{{\eta}}^{\mathrm{core}}.
\end{equation}

Define the {functions \(F\) and \(G\)} by
\begin{equation}
\label{eq:factorial-functions}
  F(a):=\prod_{i=1}^m
    \bigl(\Xi_Q^+(a)(A_i^{\mathrm{core}})\bigr)_{r_i},
  \qquad
  G(-\overline a):=\prod_{{j}=1}^n
    \bigl(\Xi_Q^-({a})
      (B_{{j}}^{\mathrm{core}})\bigr)_{s_{{j}}},
\end{equation}
{where both functions are integer-valued on
\((\mathbb{Z}/Q\mathbb{Z})^{\times}\).} By \eqref{eq:mixed-covariance},
our goal is to prove
\begin{equation}
  \label{eq:covariance}
  \frac{1}{\varphi(Q)}\sum_{a\in U_Q}F(a)G(-\overline{a})
  -\left(\frac{1}{\varphi(Q)}\sum_{a\in U_Q}F(a)\right)
   \left(\frac{1}{\varphi(Q)}\sum_{b\in U_Q}G(b)\right)
  =o(1).
\end{equation}

We use finite Fourier analysis to relate the covariance in
\eqref{eq:covariance} to Kloosterman sums,
{
thus we need to extend \(F\) and \(G\) to all residue classes. Take \(Y=Q^{1/2-\eta}\)
in the truncated processes with Lebesgue variables in \eqref{eq:truncated-processes}. On the restricted
rectangles, the two processes in \eqref{eq:rational-processes}
agree with \(\Xi_{Q,Y}^+(a/Q)\) and \(\Xi_{Q,Y}^-(b/Q)\), respectively,
when \(b=Q-\overline a\). Thus we can replace $\Xi_Q^{\pm}$ by $\Xi_{Q,Y}^{\pm}$ in
\eqref{eq:factorial-functions} to define \(F(a)\)
and \(G(b)\) for \(a,b\in\{0,\ldots,Q-1\}\).}

Now, for $F:\mathbb{Z}/Q\mathbb{Z}\to\mathbb{C}$, and similarly for any function
on $\mathbb{Z}/Q\mathbb{Z}$, set
\[
  \widehat F(m)=\frac{1}{Q}\sum_{x\bmod Q}F(x)e_Q(-mx),
  \qquad
  e_Q(x)=e^{2\pi i x/Q}.
\]
The Fourier inversion and Parseval identity follow from direct calculation:
{
\begin{align}
  F(x) &=\sum_{m\bmod Q}\widehat F(m)e_Q(mx),
  \label{eq:fourier-inversion}\\
  \sum_{m\bmod Q}|\widehat F(m)|^2 &=\frac1Q\sum_{x\bmod Q}|F(x)|^2.
  \label{eq:parseval}
\end{align}
}
Recall the Kloosterman sum from
\eqref{eq:kloosterman-sum}:
\[S_Q(m,n)=\sum_{x\in U_Q}e_Q\!\left(mx+n\overline{x}\right).\]  We define the Ramanujan sum by
\begin{equation}
  \label{eq:ramanujan-sum}
  c_Q(m)=\sum_{x\in U_Q}e_Q(mx),
\end{equation}
and the {\emph{centered Kloosterman sum}} by
\begin{equation}
  \label{eq:centered-sum}
  H_Q(m,n)=S_Q(m,n)-\frac{c_Q(m)c_Q(n)}{\varphi(Q)}.
\end{equation}
\begin{proposition}
  \label{prop:fourier-covariance}
  For any two functions $F,G:\mathbb{Z}/Q\mathbb{Z}\to\mathbb{C}$,
  we can write the left-hand side of
  \eqref{eq:covariance} in terms of their Fourier coefficients as follows.
\begin{align}
  \label{eq:fourier-covariance}
  \frac{1}{\varphi(Q)}\sum_{a\in U_Q}F(a)G(-\overline a) -\left(\frac{1}{\varphi(Q)}\sum_{a\in U_Q}F(a)\right)
   &\left(\frac{1}{\varphi(Q)}\sum_{b\in U_Q}G(b)\right) \notag\\
  &=\frac{1}{\varphi(Q)}\sum_{m,n\bmod Q}
    \widehat F(m)\widehat G(n)H_Q(m,-n).
\end{align}
\end{proposition}
{
\begin{proof}
The proof is direct by Fourier inversion.

\end{proof}
}

By Proposition~\ref{prop:fourier-covariance}, the covariance
estimate \eqref{eq:covariance} is equivalent to
\begin{equation}\label{eq:fourier-goal}
\sum_{m,n\bmod Q}
    \widehat F(m)\widehat G(n)H_Q(m,-n)=o(\varphi(Q)).
\end{equation}
The proof for the above equation takes up the remainder of this section. The main steps are the following. We first introduce the smoothing of $F$ and $G$, and truncate the Fourier series of the
{smooth approximations of \(F\) and \(G\)} to
{a short interval centered at zero}, cf. Lemma~\ref{lem:fourier-truncation}.
{Then we decompose the set $\{m,n \mod Q\}$ according to different values of \((m,n,Q)\)} so that we only need to consider primitive pairs {modulo \(Q/(m,n,Q)\)}.
For each value of \((m,n,Q)\), we use the Kloosterman sum estimates in Theorem~\ref{thm:primitive-pairs}
to get a power saving. By summing over the
{divisors of \(Q\)} which lie in the short support intervals, we obtain a smooth version of \eqref{eq:fourier-goal}, cf. Proposition~\ref{prop:smooth-covariance}.
{Finally, we use the inequalities \(F_{-,\kappa}\leq F\leq F_{+,\kappa}\)
and \(G_{-,\kappa}\leq G\leq G_{+,\kappa}\)} in
\eqref{eq:smooth-bounds}
to get the result for \(F\) and \(G\).

\subsection{Step 1: {Fourier support on a short interval centered at zero}}

The restriction to the {truncated time window} in
\eqref{eq:restricted-rectangles} bounds every contributing
denominator by \(Q^{1/2-\eta}\). For a fixed primitive pair \((k,p)\),
{the mark of \(\Xi_Q^+\)} is \((\log Q)k^2(a/Q-p/k)\), so a smooth cutoff in
the mark has rapid Fourier decay beyond the scale \(k^2\log Q\).
We use upper and lower cutoffs {to approximate \(F\)
and \(G\) as defined in} \eqref{eq:factorial-functions}
and expand the resulting sums over distinct denominators. The product of a fixed
number of truncated factors then {has Fourier support
in a short interval centered at zero}.

\noindent\textbf{{Smooth approximations.}}
\smallskip
{

{
{We first extend the notation for descending factorials
to integrals with respect to point measures.} Let \(E=[0,1/2]\times\mathbb R\).
If \(D\subset E\) is Borel and \({a,b\in\{0,\ldots,Q-1\}}\), write
\begin{align}
  {\Xi_{Q,Y}^+(a/Q)}(\mathbf 1_D)
  &:={\Xi_{Q,Y}^+(a/Q)}(D), \notag\\
  {\Xi_{Q,Y}^-(b/Q)}(\mathbf 1_D)
  &:={\Xi_{Q,Y}^-(b/Q)}(D),
  \label{eq:indicator}
\end{align}
where the right-hand side is the set count defined by the point measures in
\eqref{eq:truncated-processes}.}
More generally, if
\(\nu=\sum_{\omega\in\mathcal J}\delta_{z_\omega}\) is a locally finite
point measure on \(E\) and \(h\geq0\) is bounded and compactly supported,
write
\[
  \nu(h):=\int_E h\,d\nu=\sum_{\omega\in\mathcal J}h(z_\omega).
\]
{For \(r\geq1\), we define \((\nu(h))_r\) by}
\begin{equation}
  \bigl(\nu(h)\bigr)_r
  :=\sum_{\substack{(\omega_1,\ldots,\omega_r)\in\mathcal J^r\\
                    \omega_1,\ldots,\omega_r\ {\rm pairwise\ distinct}}}
       \prod_{\ell=1}^r h(z_{\omega_\ell}),
  \qquad \bigl(\nu(h)\bigr)_0:=1.
  \label{eq:weighted-count}
\end{equation}
For several nonnegative, bounded and compactly supported functions \(h_1,\ldots,h_m\) and orders \(\boldsymbol r=(r_1,\ldots,r_m)\), let
\[
  \mathcal P_{\boldsymbol r}
  :=\{(i,u):1\leq i\leq m,\ 1\leq u\leq r_i\}.
\]
{For mixed factorials, we use the convention}
\begin{equation}
 \prod_{i=1}^m\bigl(\nu(h_i)\bigr)_{r_i}
 :=
 \sum_{\substack{
       (\omega_{i,u})_{(i,u)\in\mathcal P_{\boldsymbol r}}
          \in\mathcal J^{\mathcal P_{\boldsymbol r}}\\
       \omega_{i,u}\ {\rm pairwise\ distinct\ over\ all}\ (i,u)}}
 \prod_{(i,u)\in\mathcal P_{\boldsymbol r}}h_i(z_{\omega_{i,u}}).
 \label{eq:mixed-count}
\end{equation}
The notation \((\nu(h))_r\) refers to the distinct-atom sum in
\eqref{eq:weighted-count}. The product in
\eqref{eq:mixed-count} requires distinctness
across different \(i\)'s as well as within each factor.
When \(h=\mathbf1_D\), the first convention agrees with the usual
{descending factorials} in
\eqref{eq:falling-factorial}.
\[
  \nu(\mathbf1_D)=\nu(D),
  \qquad
  \bigl(\nu(\mathbf1_D)\bigr)_r=\bigl(\nu(D)\bigr)_r.
\]
{For pairwise disjoint \(D_1,\ldots,D_m\), we have}
{
\begin{equation}
 \prod_{i=1}^m\bigl(\nu(\mathbf1_{D_i})\bigr)_{r_i}
 =\prod_{i=1}^m\bigl(\nu(D_i)\bigr)_{r_i}.
 \label{eq:indicator-identity}
\end{equation}
}

{
{To construct the smooth approximations of \(F\) and \(G\),
we replace \(\mathbf 1_D\) in \eqref{eq:indicator}
by smooth upper and lower cutoffs in the mark coordinate.}
Fix \(0<\kappa<\eta/4\). Given a nonempty {rectangle in the
truncated time window}
\(R=I\times J\), with intervals \(I\subset[0,1/2-\eta]\) and \(J\subset\mathbb R\)
bounded, choose smooth lower and upper approximations
\(\mathbf 1^\pm_{J,\kappa}\in C_c^\infty(\mathbb R)\) to \(\mathbf 1_J\)
such that
\[
  0\leq\mathbf 1^-_{J,\kappa}\leq\mathbf 1_J
  \leq\mathbf 1^+_{J,\kappa}\leq1,
  \qquad
  \operatorname{supp}\mathbf 1^\pm_{J,\kappa}
  \subseteq J_\kappa
  :=\{v\in\mathbb R:\operatorname{dist}(v,J)\leq\kappa\},
\]
and
\begin{equation}
 |J|-\kappa
 \leq\int_{\mathbb R}\mathbf 1^-_{J,\kappa}(v)\,dv
 \leq |J|
 \leq\int_{\mathbb R}\mathbf 1^+_{J,\kappa}(v)\,dv
 \leq |J|+\kappa.
 \label{eq:mark-integral}
\end{equation}
Define
\begin{equation}
  \mathbf 1^\diamond_{R,\kappa}(T,v)
  :=\mathbf 1_I(T)\mathbf 1^\diamond_{J,\kappa}(v),
  \qquad \diamond\in\{-,+\}.
  \label{eq:smooth-rectangle}
\end{equation}
Then
\begin{equation}
 \mathbf 1^-_{R,\kappa}\leq\mathbf 1_R
 \leq\mathbf 1^+_{R,\kappa},
 \qquad
 {
  0\leq\int_E
    \bigl(\mathbf 1^+_{R,\kappa}-\mathbf 1^-_{R,\kappa}\bigr)\,dT\,dv
    \leq 2|I|\kappa.}
 \label{eq:rectangle-integral}
\end{equation}
For an empty {restricted rectangle}, both approximating functions are defined
to be zero.

{In particular, we have}
\begin{align}
 {\Xi_{Q,Y}^+(a/Q)}\bigl(\mathbf 1^\diamond_{R,\kappa}\bigr)
 &:=
 \int_E \mathbf 1^\diamond_{R,\kappa}(T,v)\,
        {\Xi_{Q,Y}^+(a/Q)}(dT\,dv) \notag\\
 &=\sum_{\substack{(k,p)\in\mathbb Z_{\mathrm{prim}}^2\\
                   1\leq k\leq Q^{1/2-\eta}}}
 \mathbf 1^\diamond_{R,\kappa}\!\left(
       \frac{\log k}{\log Q},
       (\log Q)k\left(k\frac{a}{Q}-p\right)\right).
 \label{eq:smooth-count}
\end{align}
{The formula for
\({\Xi_{Q,Y}^-(b/Q)}(\mathbf 1^\diamond_{R,\kappa})\) follows from the second
expression in \eqref{eq:truncated-processes}.}

Recall the {restricted rectangles} \(A_i^{\mathrm{core}}\) and
\(B_j^{\mathrm{core}}\) from
\eqref{eq:restricted-rectangles}, and
{the functions \(F\) and \(G\)} from
\eqref{eq:factorial-functions}. For {the second half \(\Xi_Q^-\)}, put
\[
  \mathcal P_{\boldsymbol s}
  :=\{(j,w):1\leq j\leq n,\ 1\leq w\leq s_j\}.
\]
Using the conventions \eqref{eq:weighted-count} and
\eqref{eq:mixed-count},
{we define the smooth approximations of \(F\) and \(G\)
for \(\diamond,\diamond'\in\{-,+\}\) by}
\begin{align}
 F_{\diamond,\kappa}(a)
 &:=
 \prod_{i=1}^m
 \Bigl({\Xi_{Q,Y}^+(a/Q)}
   \bigl(\mathbf 1^\diamond_{A_i^{\mathrm{core}},\kappa}\bigr)
 \Bigr)_{r_i},
 \label{eq:smooth-f}\\
 G_{\diamond',\kappa}(b)
 &:=
 \prod_{j=1}^n
 \Bigl({\Xi_{Q,Y}^-(b/Q)}
   \bigl(\mathbf 1^{\diamond'}_{B_j^{\mathrm{core}},\kappa}\bigr)
 \Bigr)_{s_j}.
 \label{eq:smooth-g}
\end{align}
{The pointwise inequalities in
\eqref{eq:rectangle-integral} and the indicator
identity \eqref{eq:indicator-identity}
give the following bounds term by term in
\eqref{eq:mixed-count}.}
\begin{equation}
 0\leq F_{-,\kappa}\leq F\leq F_{+,\kappa},
 \qquad
 0\leq G_{-,\kappa}\leq G\leq G_{+,\kappa}.
 \label{eq:smooth-bounds}
\end{equation}
{
For each fixed \(0<\kappa<\eta/4\), the limits of the averaged differences
satisfy
\begin{align}
 0&\leq\lim_{Q\to\infty}\frac1{\varphi(Q)}\sum_{a\in U_Q}
   \bigl(F_{+,\kappa}(a)-F_{-,\kappa}(a)\bigr)
   \ll_{\mathcal A,\boldsymbol r,\eta}\kappa,
 \label{eq:f-gap}\\
 0&\leq\lim_{Q\to\infty}\frac1{\varphi(Q)}\sum_{b\in U_Q}
   \bigl(G_{+,\kappa}(b)-G_{-,\kappa}(b)\bigr)
   \ll_{\mathcal B,\boldsymbol s,\eta}\kappa,
 \label{eq:g-gap}
\end{align}
where  \(\mathcal A=(A_1,\ldots,A_m)\),
\(\mathcal B=(B_1,\ldots,B_n)\),
\(\boldsymbol r=(r_1,\ldots,r_m)\), and
\(\boldsymbol s=(s_1,\ldots,s_n)\).
}
{
To see this, we use
\eqref{eq:rectangle-integral}. For
\(R=I\times J\), we have
\[
 0\leq\int_E
   \bigl(\mathbf1^+_{R,\kappa}-\mathbf1^-_{R,\kappa}\bigr)\,d\lambda
 \leq\frac{2|I|\kappa}{\zeta(2)}.
\]
Replacing one factor at a time and using the above bound, we get
\[
 0\leq
 \prod_{i=1}^m
   \left(\int_E\mathbf1^+_{A_i^{\mathrm{core}},\kappa}\,d\lambda\right)^{r_i}
 -
 \prod_{i=1}^m
   \left(\int_E\mathbf1^-_{A_i^{\mathrm{core}},\kappa}\,d\lambda\right)^{r_i}
 \ll\kappa,
\]
and similarly for \(B_j^{\mathrm{core}}\) and the corresponding
orders \(s_j\). We obtain the {limits for the two halves} in
\eqref{eq:smooth-f-limit}
and \eqref{eq:smooth-g-limit} from
Corollary~\ref{cor:moment-transfer} by
approximating the cutoffs by step functions. Thus the products above are the
limits of the corresponding averages of \(F_{\pm,\kappa}\) and
\(G_{\pm,\kappa}\). This proves both estimates.
By \eqref{eq:smooth-bounds}, the same bounds hold for
the integral error in replacing \(F\) by either approximation,
and similarly for \(G\).
}
}
}

\begin{proposition}
 \label{prop:smooth-bounds}
 For every \(N\geq0\), every \(0<\kappa<\eta/4\), every nonempty
 {restricted rectangle} \(R=I\times J\), and \(\diamond\in\{-,+\}\),
 \begin{equation}
  \label{eq:cutoff-decay}
  \begin{gathered}
   \operatorname{supp}\mathbf 1^\diamond_{R,\kappa}
   \subseteq\overline I\times J_\kappa
   \subseteq[0,1/2-\eta]\times J_\kappa,\\
   \bigl|\widehat{\mathbf 1^\diamond_{J,\kappa}}(\xi)\bigr|
   \leq C_{N,J,\kappa}(1+|\xi|)^{-N},
  \end{gathered}
 \end{equation}
 where
 \[
  \widehat{\mathbf 1^\diamond_{J,\kappa}}(\xi)
  :=\int_{\mathbb R}\mathbf 1^\diamond_{J,\kappa}(v)
       e^{-2\pi i\xi v}\,dv.
 \]
\end{proposition}

\begin{proof}
 The support assertion follows directly from
 \eqref{eq:smooth-rectangle}.  For \(|\xi|>1\) and
 integers \(N\geq0\), integration by parts \(N\) times gives
 \[
  \bigl|\widehat{\mathbf 1^\diamond_{J,\kappa}}(\xi)\bigr|
  \leq (2\pi|\xi|)^{-N}
       \bigl\|(\mathbf 1^\diamond_{J,\kappa})^{(N)}\bigr\|_{L^1},
 \]
 whereas for \(|\xi|\leq1\) it is bounded by
 \(\|\mathbf 1^\diamond_{J,\kappa}\|_{L^1}\).  This proves
 \eqref{eq:cutoff-decay} for integer \(N\), and hence
 for every \(N\geq0\).
\end{proof}

\begin{lemma}
 \label{lem:fourier-truncation}
 Fix \(0<\kappa<\eta/4\), the {restricted rectangles}
 \(A_i^{\mathrm{core}}\) and \(B_j^{\mathrm{core}}\), and the factorial orders
 \(\boldsymbol r=(r_1,\ldots,r_m)\) and
 \(\boldsymbol s=(s_1,\ldots,s_n)\).
 Let \(F_{\diamond,\kappa}\) and \(G_{\diamond',\kappa}\) be defined in
 \eqref{eq:smooth-f} and
 \eqref{eq:smooth-g}, respectively, with
 \(\mathbf 1^\diamond_{R,\kappa}(T,v)=\mathbf 1_I(T)\mathbf 1^\diamond_{J,\kappa}(v)\)
 for nonempty \(R=I\times J\) as in \eqref{eq:smooth-rectangle}
 and \(\diamond,\diamond'\in\{-,+\}\).
 Then for every \(N>0\) and all sufficiently large \(Q\), we can write the finite
 Fourier coefficients as
 \[
  \widehat F_{\diamond,\kappa}
   =\widehat F_{\diamond,\kappa}^{\mathrm{tr}}
    +\widehat F_{\diamond,\kappa}^{\mathrm{err}},
  \qquad
  \widehat G_{\diamond',\kappa}
   =\widehat G_{\diamond',\kappa}^{\mathrm{tr}}
    +\widehat G_{\diamond',\kappa}^{\mathrm{err}},
 \]
 with
 \begin{equation}
  \label{eq:fourier-tails}
  \begin{gathered}
   \operatorname{supp}\widehat F_{\diamond,\kappa}^{\mathrm{tr}},\quad
   \operatorname{supp}\widehat G_{\diamond',\kappa}^{\mathrm{tr}}
   \subseteq\{\xi\bmod Q:|\xi|\leq Q^{1-\eta}\},\\
   \|\widehat F_{\diamond,\kappa}^{\mathrm{err}}\|_2+
   \|\widehat G_{\diamond',\kappa}^{\mathrm{err}}\|_2
   \ll_{N,\kappa} Q^{-N},
  \end{gathered}
 \end{equation}
 where \(|\xi|\) denotes the least absolute value of a representative
 modulo \(Q\).

 Put \(K_*:=\max\{\sum_{i=1}^m r_i,\sum_{j=1}^n s_j\}\). Then we also have
 \begin{equation}
  \label{eq:truncated-norms}
  \|\widehat F_{\diamond,\kappa}^{\mathrm{tr}}\|_2+
  \|\widehat G_{\diamond',\kappa}^{\mathrm{tr}}\|_2
  \ll_\kappa(\log Q)^{K_*}\ll Q^{o(1)}.
 \end{equation}
 The implied constants and the lower bound on \(Q\) may also depend on
 \(\eta\), the fixed rectangles and the factorial orders.
\end{lemma}

\begin{remark}
 More precisely, on either truncated support, the proof gives the bound
 \begin{equation}
  \label{eq:frequency-bound}
  |\xi|\leq K_*(\log Q)Q^{1-3\eta/2}
       \ll_{\eta,\boldsymbol r,\boldsymbol s}Q^{1-\eta}.
 \end{equation}
\end{remark}

\begin{proof}
 For the finite Fourier transform, we use the same formulas for
 \(F_{\diamond,\kappa}(a)\) and \(G_{\diamond',\kappa}(b)\) for all
 \(a,b\bmod Q\), without restricting to \(U_Q\).
 {If the total order is zero for \(F_{\diamond,\kappa}\)
 or \(G_{\diamond',\kappa}\), that function is identically \(1\) and has
 Fourier support \(\{0\}\).}

 \refstepcounter{proofstep}\label{step:distinct-denominators}
 \textbf{Step \theproofstep. Expansion over distinct denominators.}
 For a nonempty {restricted rectangle} \(R=I\times J\) and \(k\geq1\), put
 \[
  X^\diamond_{R,k}(x):=
  \mathbf 1_I\!\left(\frac{\log k}{\log Q}\right)
  \sum_{\substack{p\in\mathbb Z\\(k,p)=1}}
  \mathbf 1^\diamond_{J,\kappa}\!\left((\log Q)k^2
       \left(x-\frac pk\right)\right).
 \]
 If the {restricted rectangle} is empty, we put \(X^\diamond_{R,k}=0\).
 Since the sum is locally finite, \(X^\diamond_{R,k}\) is smooth in \(x\).
 Replacing \(p\) by \(p+k\), we see that the function is \(1\)-periodic. It is zero
 for \(k>Q^{1/2-\eta}\). By \eqref{eq:smooth-count}, we have
 \[
  {\Xi_{Q,Y}^+(a/Q)}(\mathbf 1^\diamond_{R,\kappa})
  =\sum_{k\geq1}X^\diamond_{R,k}(a/Q).
 \]
 For the second half, we use the second identity in
 \eqref{eq:truncated-processes} and replace
 \(p\) by \(-p\) in the sum. This gives
 \[
  {\Xi_{Q,Y}^-(b/Q)}(\mathbf 1^\diamond_{R,\kappa})
  =\sum_{k\geq1}X^\diamond_{R,k}(-b/Q).
 \]

 We choose \(C>0\) large enough so that all the functions \(\mathbf 1^\pm_{J,\kappa}\)
 corresponding to \(A_i^{\mathrm{core}}\) and
 \(B_j^{\mathrm{core}}\) are supported in \([-C,C]\).
 For each fixed \(x\) and \(k\), at most one integer \(p\) can give a
 nonzero term in any of these functions when evaluated at
 \((\log Q)k(kx-p)\). Indeed, if two integers \(p,p'\) give nonzero
 terms, then
 \[
  |kx-p|,\ |kx-p'|\leq\frac{C}{k\log Q},
  \qquad
  |p-p'|\leq\frac{2C}{k\log Q}<1
 \]
 for sufficiently large \(Q\). Thus, in every nonzero term
 {in the expansions of \(F_{\diamond,\kappa}\) and
 \(G_{\diamond',\kappa}\)}, the pairs \((k,p)\) are pairwise distinct if
 and only if their denominators \(k\) are pairwise distinct.
 By \eqref{eq:mixed-count},
 \eqref{eq:smooth-f} and
 \eqref{eq:smooth-g}, we have
 \begin{align}
  F_{\diamond,\kappa}(a)
  &=\sum_{\substack{(k_{i,u})\in\mathbb Z^{\mathcal P_{\boldsymbol r}}\\
                    1\leq k_{i,u}\leq Q^{1/2-\eta}\\
                    k_{i,u}\ \mathrm{pairwise\ distinct}}}
    \prod_{(i,u)\in\mathcal P_{\boldsymbol r}}
    X^\diamond_{A_i^{\mathrm{core}},k_{i,u}}(a/Q),
  \label{eq:f-expansion}\\
  G_{\diamond',\kappa}(b)
  &=\sum_{\substack{(k_{j,w})\in\mathbb Z^{\mathcal P_{\boldsymbol s}}\\
                    1\leq k_{j,w}\leq Q^{1/2-\eta}\\
                    k_{j,w}\ \mathrm{pairwise\ distinct}}}
    \prod_{(j,w)\in\mathcal P_{\boldsymbol s}}
    X^{\diamond'}_{B_j^{\mathrm{core}},k_{j,w}}(-b/Q).
  \label{eq:g-expansion}
 \end{align}
 In particular, as \(0\leq\mathbf 1^\diamond_{J,\kappa}\leq1\),
 \(\|X^\diamond_{R,k}\|_\infty\leq1\) for all the rectangles in these
 sums.

 \refstepcounter{proofstep}\label{step:factor-truncation}
 \textbf{Step \theproofstep. Fourier truncation for a fixed denominator.}
 Let \(e(x):=e^{2\pi ix}\). We compute the Fourier coefficients of
 \(X^\diamond_{R,k}\) on \(\mathbb R/\mathbb Z\) for a nonempty rectangle
 \(R=I\times J\) and \(1\leq k\leq Q^{1/2-\eta}\). Writing \(p=c+tk\),
 with \(0\leq c<k\) and \(t\in\mathbb Z\), we obtain, for \(\xi\in\mathbb Z\),
 \begin{align*}
  \widehat X^\diamond_{R,k}(\xi)
  &=\int_0^1 X^\diamond_{R,k}(x)e(-\xi x)\,dx\\
  &=\mathbf 1_I\!\left(\frac{\log k}{\log Q}\right)
    \sum_{\substack{0\leq c<k\\(c,k)=1}}\sum_{t\in\mathbb Z}
    \int_0^1
     \mathbf 1^\diamond_{J,\kappa}\!\left((\log Q)k^2
             \left(x-\frac ck-t\right)\right)e(-\xi x)\,dx\\
  &=\mathbf 1_I\!\left(\frac{\log k}{\log Q}\right)
    \sum_{\substack{0\leq c<k\\(c,k)=1}}
    \int_{\mathbb R}
     \mathbf 1^\diamond_{J,\kappa}\!\left((\log Q)k^2
             \left(y-\frac ck\right)\right)e(-\xi y)\,dy\\
  &=\frac{\mathbf 1_I\!\left(\frac{\log k}{\log Q}\right)}{k^2\log Q}
    \widehat{\mathbf 1^\diamond_{J,\kappa}}\!\left(\frac{\xi}{k^2\log Q}\right)
    \sum_{\substack{0\leq c<k\\(c,k)=1}}
      e\!\left(-\frac{\xi c}{k}\right).
 \end{align*}
 The third equality follows by setting \(y=x-t\) in each integral
 and using \(e(-\xi t)=1\). The last equality follows from the
 change of variables \(v=(\log Q)k^2(y-c/k)\).
 The last sum is the Ramanujan sum \(c_k(-\xi)\) in
 \eqref{eq:ramanujan-sum}.

 By \eqref{eq:cutoff-decay} and the trivial bound
 \(k\) for the last sum, for every integer \(N_0\geq2\),
 \[
  |\widehat X^\diamond_{R,k}(\xi)|
  \ll_{N_0,J,\kappa}\frac{k}{k^2\log Q}
     \left(1+\frac{|\xi|}{k^2\log Q}\right)^{-N_0}.
 \]
 In particular, the Fourier series converges absolutely. We now truncate it at
 \begin{equation}
  |\xi|\leq Q^{\eta/2}k^2\log Q.
  \label{eq:truncated-factor}
 \end{equation}
 Let
 \[
  (X^\diamond_{R,k})^{\mathrm{tr}}(x)
  :=\sum_{|\xi|\leq Q^{\eta/2}k^2\log Q}
     \widehat X^\diamond_{R,k}(\xi)e(\xi x),
  \qquad
  (X^\diamond_{R,k})^{\mathrm{err}}
  :=X^\diamond_{R,k}-(X^\diamond_{R,k})^{\mathrm{tr}}.
 \]
 Summing the above bound over the remaining frequencies, we get
 \begin{align*}
  \|(X^\diamond_{R,k})^{\mathrm{err}}\|_\infty
  &\leq\sum_{|\xi|>Q^{\eta/2}k^2\log Q}|\widehat X^\diamond_{R,k}(\xi)|\\
  &\ll_{N_0,J,\kappa}\frac{k}{k^2\log Q}
    \sum_{|\xi|>Q^{\eta/2}k^2\log Q}
     \left(1+\frac{|\xi|}{k^2\log Q}\right)^{-N_0}\\
  &\ll_{N_0,J,\kappa} kQ^{-(N_0-1)\eta/2}.
 \end{align*}
 Since \(k\leq Q^{1/2-\eta}\), we can take \(N_0>1+(2N+1)/\eta\) to get
 \[
  \|(X^\diamond_{R,k})^{\mathrm{err}}\|_\infty
  \ll_{N,\kappa} Q^{-N}
 \]
 for every \(N>0\), uniformly in \(k\) and over all the rectangles under consideration.
 By Step~\ref{step:distinct-denominators}, we also have
 \(\|(X^\diamond_{R,k})^{\mathrm{tr}}\|_\infty=O(1)\).

 For the frequencies in \eqref{eq:truncated-factor},
 we have
 \[
  |\xi|\leq Q^{\eta/2}k^2\log Q
       \leq(\log Q)Q^{1-3\eta/2}.
 \]
 At \(x=a/Q\), the term \(e(\xi x)\) becomes
 \(e_Q(\xi a)\). Thus the only frequencies that can occur in the finite Fourier expansion of
 \((X^\diamond_{R,k})^{\mathrm{tr}}(a/Q)\) are the above frequencies
 reduced modulo \(Q\). We get the same bound at \(x=-b/Q\), since we only replace
 \(\xi\) by \(-\xi\).

 \refstepcounter{proofstep}
 \textbf{Step \theproofstep. {Fourier truncation for
 \(F_{\diamond,\kappa}\) and \(G_{\diamond',\kappa}\).}}
 We replace each \(X^\diamond_{A_i^{\mathrm{core}},k_{i,u}}\) in
 \eqref{eq:f-expansion} by its
 truncated Fourier series and put
 \begin{equation}
  F_{\diamond,\kappa}^{\mathrm{tr}}(a)
  :=\sum_{\substack{(k_{i,u})\in\mathbb Z^{\mathcal P_{\boldsymbol r}}\\
                    1\leq k_{i,u}\leq Q^{1/2-\eta}\\
                    k_{i,u}\ \mathrm{pairwise\ distinct}}}
    \prod_{(i,u)\in\mathcal P_{\boldsymbol r}}
    (X^\diamond_{A_i^{\mathrm{core}},k_{i,u}})^{\mathrm{tr}}(a/Q),
  \label{eq:truncated-f}
 \end{equation}
 and let \(F_{\diamond,\kappa}^{\mathrm{err}}
 :=F_{\diamond,\kappa}-F_{\diamond,\kappa}^{\mathrm{tr}}\).
 We decompose \(G_{\diamond',\kappa}\) in the same way,
 using \eqref{eq:g-expansion}.

 Since "the Fourier transform of the product of two functions is the convolution of their Fourier transforms", the supports of the products in equation~\eqref{eq:truncated-f} are contained in the sumset of the supports of each individual set. Since we are using finite Fourier analysis, we give some details here.

 Let \(U,V\) be two functions on
 \(\mathbb Z/Q\mathbb Z\). By Fourier inversion
 \eqref{eq:fourier-inversion}, we have
 \begin{align*}
  \widehat{UV}(\xi)
  &=\frac1Q\sum_{x\bmod Q}
    \sum_{\xi_1,\xi_2\bmod Q}\widehat U(\xi_1)\widehat V(\xi_2)
        e_Q((\xi_1+\xi_2-\xi)x)\\
  &=\sum_{\substack{\xi_1,\xi_2\bmod Q\\\xi_1+\xi_2\equiv\xi\pmod Q}}
        \widehat U(\xi_1)\widehat V(\xi_2).
 \end{align*}
 Now choose a single product term in \eqref{eq:truncated-f} and denote the factors in the product by \(X_1^{\mathrm{tr}},\ldots,X_{K_F}^{\mathrm{tr}}\), where
 \(K_F:=|\mathcal P_{\boldsymbol r}|=\sum_{i=1}^m r_i\).
 Apply the above formula repeatedly and we get
 \[
  \widehat{\prod_{\ell=1}^{K_F}X_\ell^{\mathrm{tr}}}(\xi)
  =\sum_{\substack{\xi_1,\ldots,\xi_{K_F}\bmod Q\\
                   \xi_1+\cdots+\xi_{K_F}\equiv\xi\pmod Q}}
        \prod_{\ell=1}^{K_F}\widehat X_\ell^{\mathrm{tr}}(\xi_\ell).
 \]
 Thus, for this coefficient to be nonzero, \(\xi\) must be the sum
 modulo \(Q\) of one frequency from the Fourier support of each factor.
 Step~\ref{step:factor-truncation} bounds the smallest absolute representative of each such
 frequency by \((\log Q)Q^{1-3\eta/2}\). Choosing these representatives gives
 \[
  |\xi|\leq |\xi_1|+\cdots+|\xi_{K_F}|
       \leq K_F(\log Q)Q^{1-3\eta/2}
       \leq Q^{1-\eta}
 \]
 for all sufficiently large \(Q\). Taking the sum over all terms in \eqref{eq:truncated-f} does not change this support bound. The same argument for
 \(G_{\diamond',\kappa}\) uses \(\sum_{j=1}^n s_j\) in place of \(K_F\).
 This proves the claim of support range in
 \eqref{eq:fourier-tails} and the bound in
 \eqref{eq:frequency-bound}.

 For the error terms, consider the factors \(X_\ell\) before truncation
 for a fixed tuple of denominators, and let
 \(X_\ell^{\mathrm{err}}=X_\ell-X_\ell^{\mathrm{tr}}\).
 Since \(X_\ell\) and \(X_\ell^{\mathrm{tr}}\) are uniformly bounded, the
 following telescoping identity bounds the error in each product:
 \[
  \prod_{\ell=1}^{K_F}X_\ell-\prod_{\ell=1}^{K_F}X_\ell^{\mathrm{tr}}
  =\sum_{\ell=1}^{K_F} X_\ell^{\mathrm{err}}
    \prod_{1\leq\ell'<\ell}X_{\ell'}
    \prod_{\ell<\ell'\leq K_F}X_{\ell'}^{\mathrm{tr}}.
 \]
 By Step~\ref{step:factor-truncation}, the right-hand side is \(O_{N,\kappa}(Q^{-N})\) for every
 \(N>0\). There are at most \(Q^{K_F/2}\) tuples of denominators in
 \eqref{eq:f-expansion}.
 Applying the error estimate with \(N+K_F/2\) in place of \(N\), and
 arguing similarly for \(G_{\diamond',\kappa}\) with \(\sum_{j=1}^n s_j\)
 in place of \(K_F\), gives
 \[
  \|F_{\diamond,\kappa}^{\mathrm{err}}\|_\infty+
  \|G_{\diamond',\kappa}^{\mathrm{err}}\|_\infty
  \ll_{N,\kappa}Q^{-N}.
 \]
 Parseval's identity \eqref{eq:parseval} gives
 \[
  \|\widehat F_{\diamond,\kappa}^{\mathrm{err}}\|_2^2
  =\frac1Q\sum_{a\bmod Q}|F_{\diamond,\kappa}^{\mathrm{err}}(a)|^2
  \leq\|F_{\diamond,\kappa}^{\mathrm{err}}\|_\infty^2,
 \]
 and similarly for \(G_{\diamond',\kappa}^{\mathrm{err}}\).
 This proves the error estimate in
 \eqref{eq:fourier-tails}.

 {
 Put \(D=[0,1/2]\times[-C,C]\). For each of the above rectangles, we have
 \(0\leq\mathbf 1^\diamond_{R,\kappa}\leq\mathbf 1_D\).
 Applying Lemma~\ref{lem:step-complexity} {with \(Y=Q^{1/2-\eta}\)},
 \(R_1=D\) and \(k_1=1\), we obtain, for \(1\leq a<Q\) and \(\sigma\in\{+,-\}\),
 \[
  0\leq {\Xi_{Q,Y}^\sigma(a/Q)}(\mathbf 1^\diamond_{R,\kappa})
  {\leq \Xi_{Q,Y}^\sigma(a/Q)(D)}
  \ll_\kappa \log Q.
 \]
 For \(a=0\), any pair that contributes satisfies \(k|p|\leq C/\log Q<1\)
 for large \(Q\). Thus the only primitive pair is \((k,p)=(1,0)\), and
 \({\Xi_{Q,Y}^\sigma(0)}(\mathbf 1^\diamond_{R,\kappa})\leq1\).
 If we drop the condition that the denominators be distinct in
 \eqref{eq:mixed-count}, we get}
 \[
  \|F_{\diamond,\kappa}\|_\infty+
  \|G_{\diamond',\kappa}\|_\infty
  \ll_\kappa(\log Q)^{K_*}.
 \]
 By Parseval's identity and the error estimate above,
 we get
 \[
  \|\widehat F_{\diamond,\kappa}^{\mathrm{tr}}\|_2+
  \|\widehat G_{\diamond',\kappa}^{\mathrm{tr}}\|_2
  \ll_\kappa(\log Q)^{K_*},
 \]
 as required.
\end{proof}

\subsection{Step 2: Reduction to primitive pairs}

{We group the frequency pairs \((m,n)\) according to
their greatest common divisor with \(Q\). Put \(q=(m,n,Q)\),
\(d=Q/q\), \(m=qu\), and \(n=qv\). Then \((u,v,d)=1\).}
{We call a pair \((u,v)\) \emph{primitive modulo \(d\)} if \((u,v,d)=1\).}

\begin{lemma}
  \label{lem:modulus-reduction}
  If $q\mid Q$ and {$d=Q/q$}, then
  \[
    S_Q(qu,qv)=\frac{\varphi(Q)}{\varphi(d)}S_d(u,v),
    \qquad
    c_Q(qu)=\frac{\varphi(Q)}{\varphi(d)}c_d(u),
  \]
  and hence
  \begin{equation}\label{eq:modulus-reduction}
    \frac{H_Q(qu,qv)}{\varphi(Q)}
    =\frac{H_d(u,v)}{\varphi(d)}.
  \end{equation}
\end{lemma}

{
\begin{proof}
Note that the phase in \(S_Q(qu,qv)\) depends
only on \(x\) modulo \(d=Q/q\). The reduction map
\(U_Q\to U_d\) is onto, and each class has
\(\varphi(Q)/\varphi(d)\) preimages. This is clear for prime powers. The general case
follows from the Chinese remainder theorem.  This proves
the identity for \(S_Q\), and setting \(v=0\) proves the identity for
\(c_Q\).  Substitution in the definition of \(H_Q\) gives
\eqref{eq:modulus-reduction}.
\end{proof}
}

It follows from \eqref{eq:fourier-tails} that
{\(d\geq Q^\eta\) for every nonzero pair of frequencies
in the truncated Fourier series.}

\begin{lemma}
  \label{lem:modulus-bound}
  Let
  \[
    (m,n)\in
    \operatorname{supp}{\widehat F_{\diamond,\kappa}^{\mathrm{tr}}}
    \times\operatorname{supp}{\widehat G_{\diamond',\kappa}^{\mathrm{tr}}},
    \qquad
    q=(m,n,Q),
    \qquad
    d=\frac{Q}{q}.
  \]
  {If \((m,n)\neq(0,0)\), then}
  \begin{equation}
    \label{eq:modulus-bound}
    q\leq Q^{1-{\eta}},
    \qquad
    d\geq Q^{{\eta}}.
  \end{equation}
\end{lemma}

{
\begin{proof}
For \(m,n\), we choose representatives of smallest absolute value.
{At least one of \(m,n\) is nonzero,}
and \(q=(m,n,Q)\) divides both. Thus, using
the support bound in
\eqref{eq:fourier-tails}, we get
\[
  q\leq\max(|m|,|n|)\leq Q^{1-\eta}.
\]
It follows that \(d=Q/q\geq Q^\eta\), proving
\eqref{eq:modulus-bound}.
\end{proof}
}

\subsection{{Step 3: Power saving for primitive pairs}}

{ We now estimate the two terms separately for primitive pairs. We use the sifted Kloosterman estimate in Theorem~\ref{thm:primitive-pairs} to bound the Kloosterman sum in \(H_d\). For
the Ramanujan term, an elementary Hilbert--Schmidt bound suffices.}

\begin{proposition}
  \label{prop:primitive-saving}
  Fix $0<\eta<1/2$ and let the truncated Fourier coefficients
  $\widehat F_{\diamond,\kappa}^{\mathrm{tr}}$ and
  $\widehat G_{\diamond',\kappa}^{\mathrm{tr}}$ be as in
  Lemma~\ref{lem:fourier-truncation}.
  There are constants $C(\eta),\delta(\eta)>0$ such that for all
  sufficiently large $Q$ and every {modulus} $d=Q/q$ with $q\mid Q$,
  \begin{equation}
    \label{eq:primitive-saving}
    \left\lvert
      \sum_{\substack{u\in I_d,\ v\in J_d\\(u,v,d)=1}}
        {\widehat F_{\diamond,\kappa}^{\mathrm{tr}}}(qu)
        {\widehat G_{\diamond',\kappa}^{\mathrm{tr}}}(qv)H_d(u,-v)
    \right\rvert
    \leq C(\eta)d^{1-\delta(\eta)}
      \bigl\lVert{\widehat F_{\diamond,\kappa}^{\mathrm{tr}}}(q\,\cdot)\bigr\rVert_2
      \bigl\lVert{\widehat G_{\diamond',\kappa}^{\mathrm{tr}}}(q\,\cdot)\bigr\rVert_2,
  \end{equation}
  where $I_d=\{u\bmod d:qu\in \operatorname{supp}{\widehat F_{\diamond,\kappa}^{\mathrm{tr}}}\}$ and $J_d=\{v\bmod d:qv\in \operatorname{supp}{\widehat G_{\diamond',\kappa}^{\mathrm{tr}}}\}$ are the supports of ${\widehat F_{\diamond,\kappa}^{\mathrm{tr}}}(q\,\cdot)$ and ${\widehat G_{\diamond',\kappa}^{\mathrm{tr}}}(q\,\cdot)$, respectively.
\end{proposition}

\begin{proof}
  For \(1<d<Q^\eta\), the sum is empty by
  Lemma~\ref{lem:modulus-bound}. For \(d=1\),
  \(H_1(0,0)=0\). For \(d\geq Q^\eta\), recall that
  {centered Kloosterman sum} is
  \[
  H_d(u,v)=S_d(u,v)-\frac{c_d(u)c_d(v)}{\varphi(d)}.
  \]

  By \eqref{eq:frequency-bound}, the smallest absolute
  representatives satisfy
  \[
    |u|,|v|\leq K_*(\log Q)dQ^{-3\eta/2}
      \leq K_*(\log Q)Q^{-\eta/2}d^{1-\eta}
    \qquad(u\in I_d,\ v\in J_d).
  \]
  Both \(I_d\) and \(-J_d\) are therefore contained in intervals of
  length at most \(2K_*(\log Q)Q^{-\eta/2}d^{1-\eta}+1\), which is at
  most \(d^{1-\eta}\) for all sufficiently large \(Q\), since
  \(d\geq Q^\eta\). Applying
  Theorem~\ref{thm:primitive-pairs}
  with \(w=1\) and extending the weights
  \(\widehat F_{\diamond,\kappa}^{\mathrm{tr}}(qu)\) and
  \(\widehat G_{\diamond',\kappa}^{\mathrm{tr}}(-qv)\) by zero on these
  intervals gives
  \begin{equation}
    \label{eq:kloosterman-saving}
    \left\lvert
      \sum_{\substack{u\in I_d,\ v\in J_d\\(u,v,d)=1}}
        {\widehat F_{\diamond,\kappa}^{\mathrm{tr}}}(qu)
        {\widehat G_{\diamond',\kappa}^{\mathrm{tr}}}(qv)S_d(u,-v)
    \right\rvert
    \leq C_0(\eta)d^{{1-\delta_0(\eta)}}
      \bigl\lVert{\widehat F_{\diamond,\kappa}^{\mathrm{tr}}}(q\,\cdot)\bigr\rVert_2
      \bigl\lVert{\widehat G_{\diamond',\kappa}^{\mathrm{tr}}}(q\,\cdot)\bigr\rVert_2.
  \end{equation}

  The Ramanujan part can be bounded loosely, since we have the following bound on primitive pairs:
  \begin{equation}
    \label{eq:ramanujan-bound}
    \left\lvert\frac{c_d(u)c_d(v)}{\varphi(d)}\right\rvert\leq 1
    \qquad\text{whenever }(u,v,d)=1.
  \end{equation}
Indeed, by Möbius inversion and decomposition into prime powers, we have
\[
  c_d(u)
  =\mu\!\left(\frac{d}{(d,u)}\right)
   \frac{\varphi(d)}{\varphi\!\left(d/(d,u)\right)},
\]
where $\mu$ is the Möbius function. Recall that
\[
  \mu(n)=
  \begin{cases}
    1, & n=1,\\
    (-1)^k, & n \text{ is squarefree with } k \text{ distinct prime factors},\\
    0, & \text{otherwise}.
  \end{cases}
\]

Set
\[
  r=\frac{d}{(d,u)},
  \qquad
  s=\frac{d}{(d,v)}.
\]
When $(u,v,d)=1$, we have $\operatorname{lcm}(r,s)=d$. Together with
\[
  \varphi(r)\varphi(s)
  =\varphi((r,s))\varphi(\operatorname{lcm}(r,s)),
\]
this gives
\[
  \left\lvert\frac{c_d(u)c_d(v)}{\varphi(d)}\right\rvert
  =\left\lvert
    \frac{\mu(r)\mu(s)\varphi(d)}{\varphi(r)\varphi(s)}
   \right\rvert
  =\left\lvert\frac{\mu(r)\mu(s)}{\varphi((r,s))}\right\rvert
  \leq 1.
\]

  Thus, setting
  $R_d(u,v):=\mathbf1_{(u,v,d)=1}c_d(u)c_d(-v)/\varphi(d)$,
  we have:
  \[
    \left\|\left(R_d(u,v)\right)_{I_d\times J_d}\right\|_{\mathrm{op}}
    \leq
    \left\|\left(R_d(u,v)\right)_{I_d\times J_d}\right\|_{\mathrm{HS}}
    \leq \sqrt{\lvert I_d\rvert\lvert J_d\rvert}
    \ll d^{1-{\eta}}.
  \]
  Here $\|\cdot\|_{\mathrm{HS}}$ denotes the Hilbert--Schmidt norm, namely the square root of the sum of the squares of all matrix entries.
  {Since $c_d(-v)=c_d(v)$, Cauchy--Schwarz gives}
  the bound for the Ramanujan part:
  \begin{equation}
    \label{eq:ramanujan-saving}
     \left\lvert
      \sum_{\substack{u\in I_d,\ v\in J_d\\(u,v,d)=1}}
        {\widehat F_{\diamond,\kappa}^{\mathrm{tr}}}(qu)
        {\widehat G_{\diamond',\kappa}^{\mathrm{tr}}}(qv)\frac{c_d(u)c_d(v)}{\varphi(d)}
    \right\rvert
    \leq {C_1(\eta)d^{1-\eta}
      \bigl\lVert\widehat F_{\diamond,\kappa}^{\mathrm{tr}}(q\,\cdot)\bigr\rVert_2
      \bigl\lVert\widehat G_{\diamond',\kappa}^{\mathrm{tr}}(q\,\cdot)\bigr\rVert_2.}
  \end{equation}

  {
  Combining \eqref{eq:kloosterman-saving} and
  \eqref{eq:ramanujan-saving} by the triangle inequality proves
  \eqref{eq:primitive-saving}
  with $\delta(\eta)=\min\{\delta_0(\eta),\eta\}>0$ and
  $C(\eta)=C_0(\eta)+C_1(\eta)$.}
\end{proof}
\subsection{Step 4: Summing over the divisors and {excluding small moduli}}
{
Now we can prove the following smooth analogue of the covariance estimate \eqref{eq:fourier-goal}.

\begin{proposition}
  \label{prop:smooth-covariance}
  Fix $0<\eta<1/2$. Let the factorial orders and the bounded {restricted rectangles}
  be as in Lemma~\ref{lem:fourier-truncation}.
  {For fixed \(0<\kappa<\eta/4\) and
  \(\diamond,\diamond'\in\{-,+\}\), we have, as \(Q\to\infty\),}
  \begin{equation}
    \label{eq:smooth-fourier-bound}
    \frac{1}{\varphi(Q)}\sum_{m,n\bmod Q}
      \widehat F_{\diamond,\kappa}(m)
      \widehat G_{\diamond',\kappa}(n)H_Q(m,-n)
    ={O_{\eta,\kappa}}\!\left(Q^{-{\delta'(\eta)}+o(1)}\right)={o_{\eta,\kappa}}(1),
  \end{equation}
  where ${\delta'(\eta)=\eta\delta(\eta)/2>0}$ and $\delta(\eta)$ is the
  exponent from
  Proposition~\ref{prop:primitive-saving}.
  The implied constant may also depend on the fixed rectangles,
  factorial orders and $\eta$.
\end{proposition}
\begin{proof}
{First we group the frequency pairs for the truncated coefficients by \((m,n,Q)\).}
The pair $(m,n)=(0,0)$ contributes zero, since
$H_Q(0,0)=\varphi(Q)-\varphi(Q)=0$.
For every remaining pair, put $q=(m,n,Q)$ and $d=Q/q$.
Lemma~\ref{lem:modulus-bound} gives $d\geq Q^\eta$.
Thus \eqref{eq:modulus-reduction}, the triangle inequality and
\eqref{eq:primitive-saving} give
{
\begin{align*}
  &{\left|\frac{1}{\varphi(Q)}\sum_{m,n\bmod Q}
       \widehat F_{\diamond,\kappa}^{\mathrm{tr}}(m)
       \widehat G_{\diamond',\kappa}^{\mathrm{tr}}(n)H_Q(m,-n)
       \right|}\\
  \mathmakebox[2.5em][l]{\overset{\mathclap{\eqref{eq:modulus-reduction}}}{=}}&\left|
    \sum_{\substack{q\mid Q,\ d=Q/q\\d\geq Q^\eta}}
    \frac{1}{\varphi(d)}
    \sum_{\substack{u\in I_d,\ v\in J_d\\(u,v,d)=1}}
      \widehat F_{\diamond,\kappa}^{\mathrm{tr}}(qu)
      \widehat G_{\diamond',\kappa}^{\mathrm{tr}}(qv)H_d(u,-v)
    \right|\\
  \mathmakebox[2.5em][l]{\leq}&
    \sum_{\substack{q\mid Q,\ d=Q/q\\d\geq Q^\eta}}
    \frac{1}{\varphi(d)}
    \left|\sum_{\substack{u\in I_d,\ v\in J_d\\(u,v,d)=1}}
      \widehat F_{\diamond,\kappa}^{\mathrm{tr}}(qu)
      \widehat G_{\diamond',\kappa}^{\mathrm{tr}}(qv)H_d(u,-v)
    \right|\\
  \mathmakebox[2.5em][l]{\overset{\mathclap{\eqref{eq:primitive-saving}}}{\ll}_{\eta}}&
    \sum_{\substack{q\mid Q,\ d=Q/q\\d\geq Q^\eta}}
    \frac{d^{1-\delta(\eta)}}{\varphi(d)}
    \bigl\|\widehat F_{\diamond,\kappa}^{\mathrm{tr}}(q\,\cdot)\bigr\|_2
    \bigl\|\widehat G_{\diamond',\kappa}^{\mathrm{tr}}(q\,\cdot)\bigr\|_2\\
  \mathmakebox[2.5em][l]{\overset{\mathclap{\eqref{eq:truncated-norms}}}{\ll}_{\eta,\kappa}}&Q^{o(1)}
    \sum_{\substack{d\mid Q\\d\geq Q^\eta}}d^{-\delta(\eta)}\\
  \mathmakebox[2.5em][l]{\overset{\mathclap{\eqref{eq:modulus-bound}}}{\ll}_{\eta,\kappa}}&Q^{-\eta\delta(\eta)+o(1)}.
\end{align*}
}
Here each restricted coefficient norm is bounded by its full norm in
\eqref{eq:truncated-norms}; also
$d/\varphi(d)$ and the number of divisors of $Q$ are $Q^{o(1)}$,
uniformly for $d\mid Q$.

Now we prove the powersaving estimate for the untruncated coefficients, using
 \[
  \widehat F_{\diamond,\kappa}
   =\widehat F_{\diamond,\kappa}^{\mathrm{tr}}
    +\widehat F_{\diamond,\kappa}^{\mathrm{err}},
  \qquad
  \widehat G_{\diamond',\kappa}
   =\widehat G_{\diamond',\kappa}^{\mathrm{tr}}
    +\widehat G_{\diamond',\kappa}^{\mathrm{err}}.
 \]

When we expand the bilinear form and subtract the truncated part,
we are left with three terms, corresponding to the pairs
$(\widehat F^{\mathrm{err}},\widehat G^{\mathrm{tr}})$,
$(\widehat F^{\mathrm{tr}},\widehat G^{\mathrm{err}})$ and
$(\widehat F^{\mathrm{err}},\widehat G^{\mathrm{err}})$. {Apply the Cauchy--Schwarz inequality and Parseval's identity to each term, and by
\eqref{eq:fourier-tails} and
\eqref{eq:truncated-norms} we get that for every fixed $N>0$,
\begin{align*}
  &{\left|
    \frac{1}{\varphi(Q)}\sum_{m,n\bmod Q}
      \Bigl(\widehat F(m)\widehat G(n)
       -\widehat F^{\mathrm{tr}}(m)\widehat G^{\mathrm{tr}}(n)\Bigr)
      H_Q(m,-n)\right|}\\
  \mathmakebox[1.5em][l]{\leq}&\frac{Q}{\varphi(Q)}\Bigl(
    \|\widehat F^{\mathrm{err}}\|_2\|\widehat G^{\mathrm{tr}}\|_2
   +\|\widehat F^{\mathrm{tr}}\|_2\|\widehat G^{\mathrm{err}}\|_2
   +\|\widehat F^{\mathrm{err}}\|_2\|\widehat G^{\mathrm{err}}\|_2\Bigr)\\
  \mathmakebox[1.5em][l]{=}&O_{N,\eta,\kappa}(Q^{-N+o(1)}).
\end{align*}}

Taking $N>{\delta'(\eta)}$ and combining this tail estimate with the
truncated bound proves \eqref{eq:smooth-fourier-bound}.
\end{proof}
}

\subsection{{Completion of the proof of Theorem \ref{thm:joint-poisson}}}

{
{
\begin{proof}[{Proof of Theorem~\ref{thm:joint-poisson}}]
Let \(A_1,\ldots,A_m\) and \(B_1,\ldots,B_n\) be two families of bounded product rectangles in \([0,1/2]\times\mathbb R\), pairwise disjoint within each family. Fix nonnegative integers \(r_1,\ldots,r_m\) and \(s_1,\ldots,s_n\). We first prove convergence of the mixed factorial moments on the truncated time window.

Fix \(0<\eta<1/2\), restrict every
rectangle to \(E_\eta^{\mathrm{core}}\)
{as defined in
\eqref{eq:restricted-rectangles},} and fix
\(0<\kappa<\eta/4\).  Recall the functions
\(\mathbf 1^\diamond_{A_i^{\mathrm{core}},\kappa}\) and
\(\mathbf 1^{\diamond'}_{B_{{j}}^{\mathrm{core}},\kappa}\)
{constructed in
\eqref{eq:smooth-rectangle}}, where
\(\diamond,\diamond'\in\{-,+\}\).
{We use \(F_{\diamond,\kappa}\) and \(G_{\diamond',\kappa}\)
as defined in
\eqref{eq:smooth-f} and
\eqref{eq:smooth-g}}.

{For each fixed \(\kappa\),
the exact covariance representation
\eqref{eq:fourier-covariance} and
Proposition~\ref{prop:smooth-covariance} give,
with \(\delta'(\eta)>0\) as in \eqref{eq:smooth-fourier-bound},}
\begin{equation}
  \label{eq:smooth-covariance}
  \mathbb E_Q[F_{\diamond,\kappa}(a)
                  G_{\diamond',\kappa}(-\overline a)]
  -\mathbb E_Q[F_{\diamond,\kappa}(a)]
   \mathbb E_Q[G_{\diamond',\kappa}(-\overline a)]
  ={O_{\eta,\kappa}}(Q^{{-\delta'(\eta)}+o(1)})={o_{\eta,\kappa}}(1).
\end{equation}

{To pass from \eqref{eq:smooth-covariance}
to \(F\) and \(G\), we first compute the limits of
\(\mathbb E_Q[F_{\diamond,\kappa}(a)]\) and
\(\mathbb E_Q[G_{\diamond',\kappa}(-\overline a)]\) as \(Q\to\infty\)
for fixed \(\kappa\) and then let \(\kappa\downarrow0\).}

We now compute these limits by approximating the cutoffs in \eqref{eq:smooth-rectangle} by step functions.
As in the proof of Corollary~\ref{cor:moment-transfer}, on the truncated time window we may use \(\Xi_Q^+(a)\) and \(\Xi_Q^-(a)\) in \eqref{eq:smooth-f} and \eqref{eq:smooth-g}, respectively, with \(b=Q-\overline a\) in the second formula. Choose a compact rectangle \(D\subset E_\eta^{\mathrm{core}}\) containing the supports of all the cutoffs.
Applying \eqref{eq:truncated-moments} to the single rectangle \(D\), we get convergence of all the factorial moments of \(\Xi_Q^\sigma(D)\). Since \(n^H\) is a linear combination of \((n)_h\) for \(0\leq h\leq H\), we have, for every integer \(H\geq1\),
\[
  \sup_{Q\geq2}\mathbb E_Q\bigl[\Xi_Q^\sigma(D)^H\bigr]<\infty,
  \qquad \sigma\in\{+,-\}.
\]

We now approximate the cutoffs uniformly by step functions on a common partition of \(D\) into rectangles, keeping the time indicators unchanged. For step functions, we expand \eqref{eq:mixed-count} and group the indices assigned to the same rectangle. Since the atoms must be distinct, each group gives a descending factorial of the count in that rectangle. We can therefore apply \eqref{eq:truncated-moments} term by term.

If the uniform error is at most \(\epsilon\) and the step functions take values in \([0,1]\), replacing one factor at a time gives an error of at most \(H\epsilon\,\Xi_Q^\sigma(D)^H\) for a product of total order \(H\geq1\). The moment bound above makes the expected error tend to zero uniformly in \(Q\). Thus
\begin{align}
 \mathbb E_Q[F_{\diamond,\kappa}(a)]
 &\xrightarrow[Q\to\infty]{}
   \prod_{i=1}^m\left(\int_E \mathbf 1^{\diamond}_{A_i^{\mathrm{core}},\kappa}\,d\lambda\right)^{r_i},
 \label{eq:smooth-f-limit}\\
 \mathbb E_Q[G_{\diamond',\kappa}(-\overline a)]
 &\xrightarrow[Q\to\infty]{}
   \prod_{{j}=1}^n
     \left(\int_E \mathbf 1^{\diamond'}_{B_j^{\mathrm{core}},\kappa}\,d\lambda\right)^{s_{{j}}}.
 \label{eq:smooth-g-limit}
\end{align}
Combining these limits with
\eqref{eq:smooth-covariance} gives
\begin{equation}
\begin{gathered}
 \mathbb E_Q[F_{\diamond,\kappa}(a)
                 G_{\diamond',\kappa}(-\overline a)]
 \xrightarrow[Q\to\infty]{} \prod_{i=1}^m\left(\int_E \mathbf 1^{\diamond}_{A_i^{\mathrm{core}},\kappa}\,d\lambda\right)^{r_i}
 \prod_{{j}=1}^n
   \left(\int_E \mathbf 1^{\diamond'}_{B_j^{\mathrm{core}},\kappa}\,d\lambda\right)^{s_{{j}}}.
\end{gathered}
 \label{eq:smooth-mixed-limit}
\end{equation}

{Applying \eqref{eq:smooth-bounds}
to \(F(a)\) and \(G(-\overline a)\) gives}
\begin{equation}
 \label{eq:product-bounds}
 F_{-,\kappa}(a)G_{-,\kappa}(-\overline a)
 \leq {F(a)G(-\overline a)}
 \leq F_{+,\kappa}(a)G_{+,\kappa}(-\overline a).
\end{equation}
The cutoff bounds \eqref{eq:rectangle-integral}
give
\[
 \int_E \mathbf 1^{\pm}_{A_i^{\mathrm{core}},\kappa}\,d\lambda\longrightarrow
   \lambda(A_i^{\mathrm{core}}),
 \qquad
 \int_E \mathbf 1^{\pm}_{B_j^{\mathrm{core}},\kappa}\,d\lambda\longrightarrow
   \lambda(B_{{j}}^{\mathrm{core}})
 \qquad(\kappa\downarrow0).
\]
We first take expectations in \eqref{eq:product-bounds}.
For fixed \(\kappa\), we let \(Q\to\infty\) and apply
\eqref{eq:smooth-mixed-limit} with
\((\diamond,\diamond')=(-,-)\) for the lower bound and \((+,+)\) for the upper bound.
Letting \(\kappa\downarrow0\), we get the same limit for both bounds. Thus
\begin{equation}
  \label{eq:mixed-limit}
  \mathbb E_Q\!\left[
    {\prod_{i=1}^m
      \bigl(\Xi_Q^+(a)(A_i^{\mathrm{core}})\bigr)_{r_i}
    \prod_{{j}=1}^n
      \bigl(\Xi_Q^-({a})
        (B_{{j}}^{\mathrm{core}})\bigr)_{s_{{j}}}}
  \right]
  \xrightarrow[Q\to\infty]{}
  \prod_{i=1}^m\lambda(A_i^{\mathrm{core}})^{r_i}
  \prod_{{j}=1}^n
    \lambda(B_{{j}}^{\mathrm{core}})^{s_{{j}}}.
\end{equation}
Together with the {limits for the two halves} in
\eqref{eq:truncated-moments}, this gives the
covariance estimate \eqref{eq:covariance},
and hence \eqref{eq:fourier-goal}.

{

Note that these mixed factorial moments are those of independent Poisson random variables with means \(\lambda(A_i^{\mathrm{core}})\) and \(\lambda(B_j^{\mathrm{core}})\). Since the moments determine their joint distribution, the counts converge jointly in distribution. The boundaries of the rectangles have zero intensity. Thus by the convergence criterion for point processes in terms of counts, we have for every fixed $\eta\in(0,1/2)$,
\begin{equation}
  \label{eq:joint-truncated-limit}
  \left(\left.\Xi_Q^+\right|_{E_\eta^{\mathrm{core}}},
        \left.\Xi_Q^-\right|_{E_\eta^{\mathrm{core}}}\right)
  \xRightarrow[Q\to\infty]{\,\mathrm{vague}\,}
  \left(\left.\Pi^+\right|_{E_\eta^{\mathrm{core}}},
        \left.\Pi^-\right|_{E_\eta^{\mathrm{core}}}\right).
\end{equation}

{We now extend the above convergence to the whole interval \([0,1/2]\).} We argue as in the proof of
Theorem~\ref{thm:poisson-halves}.
Fix nonnegative $f_+,f_-\in C_c([0,1/2]\times\mathbb R)$ and choose
$M>0$ so that both supports lie in $[0,1/2]\times[-M,M]$.
The integrands in the joint Laplace functionals with and without
{the restriction to the truncated time window} agree whenever {neither $\Xi_Q^+$ nor $\Xi_Q^-$} has an atom in {\([1/2-\eta,1/2]\times[-M,M]\)}.
Since both integrands take values in $[0,1]$, the union bound and
\eqref{eq:endpoint-probability} give
\begin{align*}
  &\limsup_{Q\to\infty}\left|
    \mathbb E_Q e^{-\langle\Xi_Q^+,f_+\rangle
                         -\langle\Xi_Q^-,f_-\rangle}
   -\mathbb E_Q e^{-\langle\Xi_Q^+,f_+\mathbf1_{E_\eta^{\mathrm{core}}}\rangle
                         -\langle\Xi_Q^-,f_-\mathbf1_{E_\eta^{\mathrm{core}}}\rangle}
    \right|\\
  \qquad\leq &
    \sum_{\sigma\in\{+,-\}}\limsup_{Q\to\infty}
      \mathbb P_Q\!\left(
        \Xi_Q^\sigma({[1/2-\eta,1/2]\times[-M,M]})\geq1\right)
    \ll_M\eta.
\end{align*}
{
For the limiting pair \((\Pi^+,\Pi^-)\), we can bound the difference in the same way by
\[
  \sum_{\sigma\in\{+,-\}}
    \mathbb E\bigl[\Pi^\sigma({[1/2-\eta,1/2]\times[-M,M]})\bigr]
  =\frac{4M\eta}{\zeta(2)}
  \longrightarrow0
  \qquad(\eta\downarrow0).
\]}
For fixed $\eta$, it follows from \eqref{eq:joint-truncated-limit} that
the {joint Laplace functionals on the
truncated time window} converge. Letting first
$Q\to\infty$ and then $\eta\downarrow0$, we get
\[
  \mathbb E_Q e^{-\langle\Xi_Q^+,f_+\rangle
                       -\langle\Xi_Q^-,f_-\rangle}
  \xrightarrow[Q\to\infty]{}
  \mathbb E e^{-\langle\Pi^+,f_+\rangle
                     -\langle\Pi^-,f_-\rangle}.
\]
The convergence of the joint Laplace functionals implies convergence
in the product vague topology.
}
\end{proof}
}
\begin{proof}[Proof of Theorem~\ref{thm:cauchy-limit}]
Fix $0<\varepsilon<1$. For $a\in U_Q$ chosen according to the uniform measure $\mathbb P_Q$, we define the normalized alternating sum and its large-digit part by
\[
  X_Q(a):=\frac{S_{\mathrm{alt}}(a/Q)}{\log Q},\qquad
  X_{Q,\varepsilon}(a):=\frac1{\log Q}\sum_{i=1}^r(-1)^ia_i
    \mathbf1_{\{a_i>\varepsilon\log Q\}}.
\]

The idea is to express $X_{Q,\varepsilon}$ as an integral against a
Poisson point process as in {Proposition~\ref{prop:poisson-representations}}{. Since the contribution}
of the small digits is negligible by
Proposition~\ref{prop:small-digits}, we obtain
the limiting Cauchy {distribution} for $X_Q$.

Instead of {transferring} the Poisson limit {Theorem~\ref{thm:joint-poisson}}
from the small divisor process to the corresponding large continued
fraction {digit} process, we will directly compare
$X_{Q,\varepsilon}$ with the small divisor sum
\[
  Y_{Q,\varepsilon}(a):=-\frac1{\log Q}
    \sum_{\substack{(q,n)\in\mathbb Z_{\mathrm{prim}}^2\,,\ 1\leq q< Q\\
                    |(\log Q)q(qa/Q-n)|<\varepsilon^{-1}}}
      \frac1{q(qa/Q-n)}.
\]

The entire proof consists of three steps:

First, we decompose $Y_{Q,\varepsilon}$ into two parts, corresponding to {the first and second halves of the point process, which we study via $\Xi_Q^+$ and $\Xi_Q^-$, respectively}. We also need to show that the difference between $Y_{Q,\varepsilon}$ and {the sum of the integrals of $-1/v$} against $\Xi_Q^{+}$ and $\Xi_Q^{-}$ {over $[0,1/2]\times\{0<|v|<\varepsilon^{-1}\}$} is diminishing in probability.

{Then we show that $X_{Q,\varepsilon}-Y_{Q,\varepsilon}$
tends to zero in probability. The summands in $X_{Q,\varepsilon}$ and $Y_{Q,\varepsilon}$ form matching pairs by {Legendre's criterion}. Each matched pair of summands contributes an error
$O(1/\log Q)$, and the number of summands is tight by the Poisson limit {Theorem~\ref{thm:joint-poisson}}.

}

Finally, combining {Proposition~\ref{prop:small-digits}} and {Proposition~\ref{prop:poisson-representations}}, we prove the limiting Cauchy distribution for $X_Q$ by letting $\varepsilon\downarrow 0$.
\vspace{+0.2cm}

\noindent\emph{Decomposition of $Y_{Q,\varepsilon}$ into {contributions from the first and second halves}.}

{
{Recall that $\Xi_Q^{+,2}(a)$ uses $a/Q$ and $\Xi_Q^-(a)$ uses $(Q-\overline a)/Q$.}
}

{{To express the contribution of the second half ($Q^{1/2}<q<Q$) to $Y_{Q,\varepsilon}$ in terms of $\Xi_Q^-$}, we first show
that for every primitive pair $(q,n)$ selected by $Y_{Q,\varepsilon}$
with $q>Q^{1/2}$, there exists a unique primitive pair $(q',n')$ satisfying
\begin{equation}
  \label{eq:matching}
  1\leq q'<Q^{1/2},
  \qquad
  -q'\left(q'\frac{Q-\overline a}{Q}-n'\right)=q(qa/Q-n).
\end{equation}
The minus sign in the definition of $\Xi_Q^-$ makes {the marks of the paired points in $\Xi_Q^{+,2}({a})$ and $\Xi_Q^-({a})$ equal}.}

{Suppose} $q>Q^{1/2}$ and $(q,n)$ is such a pair. {Write $c=(1-a\overline a)/Q\in\mathbb Z$, and set}\footnote{Taking $s=(\log Q)/2$ in \eqref{eq:lattice-symmetry} and using $JAJ^{-1}=A^{-T}$ for $A\in\operatorname{SL}_2(\mathbb Z)$ with $J=\begin{pmatrix}0&1\\-1&0\end{pmatrix}$, we get $\mathbb Z^2 u_{a/Q}g_{1/\sqrt Q}J=\mathbb Z^2 u_{-\overline a/Q}g_{1/\sqrt Q}$. Indeed, $(q,-n)u_{a/Q}g_{1/\sqrt Q}J=(-q',q)/\sqrt Q=(-q',n')u_{(Q-\overline a)/Q}g_{1/\sqrt Q}$.}
\[
  q'=Q(qa/Q-n)=aq-Qn,
  \qquad n'=q'+cq+\overline a n.
\]
The above integer map $(q,n)\mapsto(q',n')$ has determinant
$a\overline a+Qc=1$, so it preserves primitivity, and
{
\[
  q'\frac{Q-\overline a}{Q}-n'=-\frac qQ,
  \qquad
  -q'\left(q'\frac{Q-\overline a}{Q}-n'\right)=q(qa/Q-n).
\]
Here $q'$ may be negative, so replacing $(q',n')$ by
$(|q'|,\operatorname{sgn}(q')n')$ gives the positive first coordinate and leaves the above identity unchanged.

} In particular, for $Q$ sufficiently large,
\begin{equation}
  \label{eq:matched-times}
  {q|q'|=Qq|qa/Q-n|<\frac {Q}{\varepsilon \log Q}<Q},
\end{equation}
thus $|q'|<\frac Qq< Q^{1/2}$, and the existence of the matching pair is proved.
{For uniqueness, if $(q',n')$ and $(q'',n'')$
are two such pairs, the matching identity \eqref{eq:matching} gives
\[
  (Q-\overline a)\bigl((q')^2-(q'')^2\bigr)
    =Q(q'n'-q''n'').
\]
Since $(Q-\overline a,Q)=1$, we have that $Q$ divides $(q')^2-(q'')^2$. Because
$1\leq q',q''<Q^{1/2}$, this forces $q'=q''$ and then $n'=n''$.}

{Conversely, for every primitive pair $(q',n')$ with
\[
  1\leq q'<Q^{1/2},
  \qquad
  \left|q'\left(q'\frac{Q-\overline a}{Q}-n'\right)\right|<\frac1{\varepsilon \log Q},
\]
choose similarly
\[q=|q'(Q-\overline a)-n'Q|,
  \quad {n=\mathrm{sgn}\!\bigl(q'(Q-\overline a)-n'Q\bigr)
    \bigl((a+c)q'-an'\bigr)}{,}
\]
we have that $(q,n)$ is primitive, and
\[
-q'\left(q'\frac{Q-\overline a}{Q}-n'\right)=q(qa/Q-n).
\]
Therefore $q>Q^{1/2}$ is equivalent to $|q'(Q-\overline a)-n'Q|>Q^{1/2}$.} This will be the additional {inequality} for the summation in $Y_{Q,\varepsilon}^{{(2)}}$ below.

Using the above matching pairs, the decomposition can be written as \(Y_{Q,\varepsilon}
    =Y_{Q,\varepsilon}^{{(1)}}
      +Y_{Q,\varepsilon}^{{(2)}}\), where
{
\begin{align}
  \label{eq:large-digit-split}
  Y_{Q,\varepsilon}^{{(1)}}(a)
    &:=-\frac1{\log Q}
      \sum_{\substack{(q,n)\in\mathbb Z_{\mathrm{prim}}^2\,
                     1\leq q\leq Q^{1/2}\\
                     0<|(\log Q)q(qa/Q-n)|<\varepsilon^{-1}}}
        \frac1{q(qa/Q-n)}
  \\
  &=\int_{[0,1/2]\times\{0<|v|<\varepsilon^{-1}\}}
        -\frac1v\,\Xi_Q^+(a)(dT\,dv),
  \notag\\
  Y_{Q,\varepsilon}^{{(2)}}(a)
    &:=-\frac1{\log Q}
      \sum_{\substack{(q,n)\in\mathbb Z_{\mathrm{prim}}^2, \,
                     Q^{1/2}<q<Q\\
                     0<|(\log Q)q(qa/Q-n)|<\varepsilon^{-1}}}
        \frac1{q(qa/Q-n)}
  \notag\\
   &=-{\frac1{\log Q}
      \sum_{\substack{(q',n')\in\mathbb Z_{\mathrm{prim}}^2\,,\
                     1\leq q'<Q^{1/2}\\
                     0<|(\log Q)q'(q'(Q-\overline a)/Q-n')|<\varepsilon^{-1}\\
                     {Q^{1/2}<|q'(Q-\overline a)-n'Q|}
                    }}
        \frac{-1}{q'(q'(Q-\overline a)/Q-n')}}
  \notag\\
    &=\int_{\substack{0\leq T<1/2\,,\ \log Q/Q^{1/2-T}<|v|<\varepsilon^{-1}}}
      {-\frac1v}\,\Xi_Q^-({a})(dT\,dv).
  \notag
\end{align}
}
{The sum over the first half} is exactly the reciprocal integral against
$\Xi_Q^+(a)$ {over $[0,1/2]\times\{0<|v|<\varepsilon^{-1}\}$}. {The sum over the second half} is the corresponding
integral against $\Xi_Q^-({a})$,
 except that atoms whose
{original denominator} also satisfies $q\leq Q^{1/2}$ must be omitted
to avoid counting them twice.

By equation \eqref{eq:large-digit-split}, the difference between $Y^{{(2)}}$ and
\[
\int_{{[0,1/2]\times\{0<|v|<\varepsilon^{-1}\}}}
      {-\frac1v}\,\Xi_Q^-({a})(dT\,dv),\]
is the same integral over the domain
\[
  \begin{aligned}
  C_{Q,\varepsilon}:={}&\{1/2\}\times
    \{v:0<|v|<\varepsilon^{-1}\}\\
    &{}\cup\left\{(T,v):0\leq T<1/2,\quad
      0<|v|<\varepsilon^{-1},\quad
      |v|\leq\frac{\log Q}{Q^{1/2-T}}\right\}.
  \end{aligned}
\]

When $Q^{1/2-T}>(\log Q)^2$, $|v|<1/\log Q$. Thus we have that
\[
  \begin{aligned}
  C_{Q,\varepsilon}\subset C'_{Q,\varepsilon}
    :=\;&\left[\frac12-\frac{2\log\log Q}{\log Q},\frac12\right]
           \times[-\varepsilon^{-1},\varepsilon^{-1}]\\
       &{}\cup[0,1/2]\times[-1/\log Q,1/\log Q].
  \end{aligned}
\]
For each fixed $\rho$ such that $0<\rho<\min\{1/2,(2\varepsilon)^{-1}\}$, the set $C'_{Q,\varepsilon}$ is eventually contained in
\[
  C_{\rho,\varepsilon}
    :=[1/2-\rho,1/2]\times[-\varepsilon^{-1},\varepsilon^{-1}]
       \;\cup\;[0,1/2]\times[-\rho,\rho].
\]
The vague convergence in {Theorem~\ref{thm:joint-poisson}} gives
\[
  \Xi_Q^-(C_{\rho,\varepsilon})
    \xRightarrow[Q\to\infty]{}
      \operatorname{Poisson}\!\left(\lambda(C_{\rho,\varepsilon})\right).
\]
Consequently,
\begin{align*}
  \limsup_{Q\to\infty}
    \mathbb P_Q\!\left(
      \Xi_Q^-(C_{Q,\varepsilon})>0\right)
  &\leq 1-e^{-\lambda(C_{\rho,\varepsilon})}\\
  &\leq \frac{(2\varepsilon^{-1}+1)\rho}{\zeta(2)}.
\end{align*}
Letting $\rho\downarrow0$ shows that the probability of any duplicate
tends to zero. For every $u>0$,
\begin{align*}
  &\mathbb P_Q\!\left(
    \left|Y_{Q,\varepsilon}
      -{\sum_{\sigma\in\{+,-\}}
        \int_{[0,1/2]\times\{0<|v|<\varepsilon^{-1}\}}
          -\frac1v\,\Xi_Q^\sigma(dT\,dv)}\right|>u\right)\\
  &\qquad\leq
    \mathbb P_Q\!\left(
      \Xi_Q^-(C_{Q,\varepsilon})>0\right)
      \xrightarrow[Q\to\infty]{}0.
\end{align*}

\noindent\emph{Difference in probability between $X_{Q,\varepsilon}$ and $Y_{Q,\varepsilon}$.}

{
For sufficiently large $Q$, every primitive pair $(q,n)$ selected by
$Y_{Q,\varepsilon}$ satisfies
\[
  q|qa/Q-n|<\frac1{\varepsilon\log Q}<\frac12.
\]
Legendre's criterion identifies it with a convergent $(q_i,p_i)$,
$0\leq i<r$; the final convergent $(Q,a)$ has zero mark and is excluded.
{
For $1\leq j\leq r$, taking $k=q_{j-1}$ and $n=p_{j-1}$, we have
\begin{equation}
  \label{eq:reciprocal-comparison}
  a_j\le \frac{q_j}{q_{j-1}}\le \frac{1}{k\lvert k{\frac aQ}-n\rvert}\le \frac{q_j+q_{j-1}}{q_{j-1}}\le a_j+2.
\end{equation}
}

Put $v_i=(\log Q)q_i(q_i a/Q-p_i)$. Then
\eqref{eq:reciprocal-comparison} gives
\[
  a_{i+1}\leq\frac{\log Q}{|v_i|}\leq a_{i+1}+2,
  \qquad
\left|\frac{(-1)^{i+1}a_{i+1}}{\log Q}
    +\frac1{v_i}\right|\leq \frac2{\log Q}.
\]
}

{
For every $u>0$ and all sufficiently large $Q$, we have
\begin{align*}
  \mathbb P_Q\!\left(
    |X_{Q,\varepsilon}-Y_{Q,\varepsilon}|>u\right)
  &\leq
    \mathbb P_Q\!\left(\frac{2N_{Q,\varepsilon}}{\log Q}>u\right)
  +
    \mathbb P_Q\!\left(
      \sum_{\sigma\in\{+,-\}}\Xi_Q^\sigma(B_{Q,\varepsilon})>0\right),
\end{align*}
where
\begin{align*}
  N_{Q,\varepsilon}
    &:=\sum_{\sigma\in\{+,-\}}
      \Xi_Q^\sigma\!\left(
        [0,1/2]\times[-\varepsilon^{-1},\varepsilon^{-1}]\right),\\
  B_{Q,\varepsilon}
    &:=[0,1/2]\times
      \left\{v:
        \frac{1}{\varepsilon+2/\log Q}
          \leq |v|\leq\frac 1\varepsilon\right\}.
\end{align*}

Indeed, every digit selected by $X_{Q,\varepsilon}$ is selected by
$Y_{Q,\varepsilon}$, and the two selections can differ only for {points}
{in $B_{Q,\varepsilon}$. Each selected convergent gives a point in at least}
{one of the two point processes $\Xi_Q^+$ and $\Xi_Q^-$}, so the number of selected convergents is bounded
by $N_{Q,\varepsilon}$. {If neither process has a point in $B_{Q,\varepsilon}$}, the selections
agree and the continued-fraction comparison gives
\[
  |X_{Q,\varepsilon}-Y_{Q,\varepsilon}|
    \leq\frac{2N_{Q,\varepsilon}}{\log Q}.
\]

The {joint vague convergence on \([0,1/2]\times\mathbb R\)} in
Theorem~\ref{thm:joint-poisson}
{
gives, for every bounded Borel set \(D\) with \(\lambda(\partial D)=0\),
\[
  \bigl(\Xi_Q^+(D),\Xi_Q^-(D)\bigr)
  \xRightarrow[Q\to\infty]{\,\mathrm d\,}
  \bigl(\Pi^+(D),\Pi^-(D)\bigr).
\]}
In particular, as $Q\to\infty$,
\[
  N_{Q,\varepsilon}\Rightarrow
    \operatorname{Poisson}\!\left(
      \frac{2}{\varepsilon\zeta(2)}\right),
  \qquad\text{thus }
  \mathbb P_Q\!\left(
    \frac{2N_{Q,\varepsilon}}{\log Q}>u\right)\longrightarrow0.
\]
For $0<\rho<\min\{1/2,(2\varepsilon)^{-1}\}$, put
\[
  B_{\rho,\varepsilon}
    :=[0,1/2]\times
      \{v:\bigl||v|-\varepsilon^{-1}\bigr|\leq\rho\}.
\]
Since $B_{Q,\varepsilon}\subset B_{\rho,\varepsilon}$ for sufficiently
large $Q$, and
\[
  \sum_{\sigma\in\{+,-\}}\Xi_Q^\sigma(B_{\rho,\varepsilon})
    \xRightarrow[Q\to\infty]{}
      \operatorname{Poisson}\!\left(\frac{4\rho}{\zeta(2)}\right),
\]
we obtain
\[
  \limsup_{Q\to\infty}
    \mathbb P_Q\!\left(
      \sum_{\sigma\in\{+,-\}}\Xi_Q^\sigma(B_{Q,\varepsilon})>0\right)
    \leq 1-e^{-4\rho/\zeta(2)}.
\]
Letting $\rho\downarrow0$ in this bound and using the initial
probability inequality proves
\[
  \mathbb P_Q\!\left(
    |X_{Q,\varepsilon}-Y_{Q,\varepsilon}|>u\right)\xrightarrow[Q\to\infty]{}0
  \qquad(u>0).
\]
}

\noindent\emph{The convergence to Poisson point process integrals and limiting Cauchy distribution.}

{By
Theorem~\ref{thm:joint-poisson},
\[
  (\Xi_Q^+,\Xi_Q^-)
    \xRightarrow[Q\to\infty]{\,\mathrm{vague}\,}(\Pi^+,\Pi^-).
\]
Almost surely, each limiting process $\Pi^{+/-}$ has finitely many atoms in
$[0,1/2]\times[-\varepsilon^{-1},\varepsilon^{-1}]$ and none on
$v=0$ or $v=\pm\varepsilon^{-1}$.
Thus the function
\[
-\frac 1v \mathbf 1_{[0,1/2]\times((-\varepsilon^{-1},0)\cup(0,\varepsilon^{-1}))},
\]
seen as a functional on the space of locally finite point measures on $\mathbb R^2$, is continuous with respect to the vague topology except for a zero probability set of point configurations for $\Pi^{+/-}$.

The continuous-mapping
theorem and the {approximation of $Y_{Q,\varepsilon}$ by the sum of the two integrals} established in the first step
give $Y_{Q,\varepsilon}\xRightarrow[Q\to\infty]{} Z_\varepsilon$, with
\[Z_\varepsilon:=
    {\sum_{\sigma\in\{+,-\}}
      \int_{[0,1/2]\times\{0<|v|<\varepsilon^{-1}\}}
        -\frac1v\,\Pi^\sigma(dT\,dv)}.\]
Since the second step proves
$X_{Q,\varepsilon}-Y_{Q,\varepsilon}\to0$ in probability,
Slutsky's theorem gives}
\begin{equation}
  \label{eq:reciprocal-functional}
  X_{Q,\varepsilon}\xRightarrow[Q\to\infty]{}Z_\varepsilon.
\end{equation}

{Projecting {each limiting point process} to the mark coordinate gives
intensity $(2\zeta(2))^{-1}dv$. Their independent superposition
therefore has intensity $1/\zeta(2)\,dv$, where $1/\zeta(2)=6/\pi^2$.
}
Then Proposition~\ref{prop:poisson-representations} gives
\[
  Z_\varepsilon\xRightarrow[\varepsilon\downarrow0]{}
  \operatorname{Cauchy}(0,\pi c)
  =\operatorname{Cauchy}(0,6/\pi).
\]
Since
\[
  X_Q-X_{Q,\varepsilon}
    =\frac1{\log Q}\sum_{i=1}^r(-1)^ia_i
      \mathbf1_{\{a_i\leq\varepsilon\log Q\}},
\]
{
Proposition~\ref{prop:small-digits}
makes this difference negligible in probability as first $Q\to\infty$
and then $\varepsilon\downarrow0$.
}
The converging-together argument proves
\[
  X_Q=\frac{S_{\mathrm{alt}}(a/Q)}{\log Q}
    \xRightarrow[Q\to\infty]{}
    \operatorname{Cauchy}(0,6/\pi).
\]
Finally, \eqref{eq:dedekind-identity} gives,
uniformly in $a\in U_Q$,
\[
  \frac{2\pi D(a/Q)}{\log Q}
    =-\frac\pi6 X_Q+O\!\left(\frac1{\log Q}\right).
\]
Slutsky's theorem gives the standard Cauchy law.
\end{proof}
}

\section{The crucial Kloosterman sums estimates}
\label{sec:sifted-sums}

Our goal is to prove the power-saving estimate in
Theorem~\ref{thm:primitive-pairs}
for the bilinear form in Kloosterman sums over primitive pairs for arbitrary moduli. We restate the theorem here as a reminder.

\begin{quote}
  \itshape
  For every $\eta>0$, there are constants $C(\eta),\delta_0(\eta)>0$ with
  the following property. Let $d\geq1$, let
  $w\in(\mathbb{Z}/d\mathbb{Z})^{\times}$, and let
  $I_d,J_d\subset\mathbb{Z}/d\mathbb{Z}$ be translated intervals of lengths
  $M_d,N_d\leq d^{1-\eta}$. If $(\alpha_u)$ and $(\beta_v)$ are arbitrary
  complex sequences supported on $I_d$ and $J_d$, respectively, then
  \[
    \left\lvert
      \sum_{\substack{u\in I_d,\ v\in J_d\\(u,v,d)=1}}
        \alpha_u\beta_v S_d(wu,v)
    \right\rvert
    \leq C(\eta)d^{1-\delta_0(\eta)}
      \lVert\alpha\rVert_2\lVert\beta\rVert_2,
  \]
  where we recall that $\lVert\cdot\rVert_2$ denotes the $\ell^2$ norm.
  The constants are independent of the factorization of $d$.
\end{quote}

As mentioned in the introduction in Section~\ref{sec:introduction}, our strategy is similar to \cite{Shkredov2021}, with two key ingredients, the sifted representation of the Kloosterman matrix from \cite{Pascadi2025NonAbelian} and the $\ell^2$-flattening argument from \cite{Zhang2026Expansion}. A heuristic explanation is that {since the original intervals have length at most $d^{1-\eta}$, after Fourier transform we obtain averages over intervals of length at least $d^\eta$ in the dual variables.}
These long intervals allow us to verify the required trace non-concentration estimates after \(TT^*\) symmetrization. Iterated \(\ell^2\)-flattening, combined with the dimension bounds for the sifted representation, then yields a power saving.
If there is no confusion from the context, we will omit the lower index $d$ for $I_d$ and $J_d$.

The organization of the section is the following:

First, we introduce the \emph{sifted} Kloosterman matrix
from \cite{Pascadi2025NonAbelian}, which is \emph{almost} the same as
the matrix corresponding to the bilinear form in Kloosterman sums in
\eqref{eq:primitive-pair-bound}.
Pascadi's completion theorem, Theorem~\ref{thm:sifted-completion}, allow us to control the operator norm of this sifted matrix, bounding it using the $\ell^2$ norm of a probability measure on $\operatorname{SL}_2(\mathbb{Z}/d\mathbb{Z})$.

More specifically, Pascadi's completion theorem  controls the sifted matrix by the operator norm of the Fourier transform
of a complex function $\Theta$ on
$\operatorname{SL}_2(\mathbb{Z}/d\mathbb{Z})$, evaluated at a \emph{sifted representation}. The operator norm of this Fourier
transform can be further reduced to the irreducible components of the
sifted representation, all of which have a large dimension.

Finally, the Plancherel identity for finite groups
and the $TT^{\ast}$
self-adjointization argument
bound each irreducible component by the $\ell^2$ norm of a probability measure on $\operatorname{SL}_2(\mathbb{Z}/d\mathbb{Z})$, which is a positive majorant of $|\Theta|$.

In the second step, to achieve a power saving, we apply Zhang's $\ell^2$-flattening argument, Theorem~\ref{thm:flattening}. The $TT^{\ast}$ argument in the first step is essential for verifying the trace non-concentration condition
in order to apply $\ell^2$-flattening iteratively, which provides a power saving for the majorant probability measure on $\operatorname{SL}_2(\mathbb{Z}/d\mathbb{Z})$ from Section~\ref{sec:representation-bound}. This concludes the proof for Theorem~\ref{thm:primitive-pairs}.

\subsection{Pascadi's representation theoretical bound}
\label{sec:representation-bound}

Let \[
  G_d=\operatorname{SL}_2(\mathbb{Z}/d\mathbb{Z}).\]
We will start by recalling Pascadi's bound
in \cite[Corollary~4.11]{Pascadi2025NonAbelian}
on the operator norm of a slightly modified version of the
matrix corresponding to the bilinear form in Kloosterman sums appearing in
Theorem \ref{thm:primitive-pairs}.

We first need to introduce some notation.
For every $d\geq1$, let
  \[
    \rho_d^{\circ}:G_d\longrightarrow U(V_d^{\circ})
  \]
be the (unitary) representation introduced in \cite[Def.\ 4.5]{Pascadi2025NonAbelian}.
Here $V_d^{\circ}$ is a finite-dimensional Hilbert space.
By \cite[Prop.\ 4.6]{Pascadi2025NonAbelian}, every irreducible component $\sigma$ of $\rho_d^{\circ}$ satisfies
\begin{align}\label{eq:dimension-bound}
    \dim\sigma\gg d^{1-o(1)}.
\end{align}

Given any finite group $G$,
a function $\theta:G\to\mathbb{C}$ and
a finite-dimensional unitary representation $\rho:G\to U(V)$,
we define the Fourier coefficient $\widehat{\theta}(\rho)$ by
\begin{equation}
\label{eq:measure-transform}
\widehat\theta(\rho)=\sum_{g\in G}\theta(g)\rho(g)
\in\operatorname{End}(V).
\end{equation}
In our application, we will take $G=G_d$ and $\rho=\rho_d^{\circ}$.

For any $r\geq1$ we write
\[
  \nu_r=\prod_{p\mid r}\frac{-1}{p^2-1}.
\]
We also write
\[
    T=\begin{pmatrix}1&1\\0&1\end{pmatrix},
    \qquad
    S=\begin{pmatrix}0&-1\\1&0\end{pmatrix}.
\]

The following is \cite[Corollary~4.11]{Pascadi2025NonAbelian}.
\begin{theorem}
  \label{thm:sifted-completion}
Let $d\geq1$ and write $d=d_1d_2$ where $d_1$ is square-free, $d_2$ is square-full, and $(d_1,d_2)=1$.
  Let $I,J\subset\mathbb{Z}/d\mathbb{Z}$ be translated intervals of lengths $M,N\leq d$, and let $w\in U_d$.
Define the matrix
  \begin{equation}
    \label{eq:sifted-matrix}
    K_{m,n}^{I,J,\circ}
    =S_d(wm,n)\nu_{(m,n,d_1)}
    \mathbf{1}_{(m,n,d_2)=1},
    \qquad m\in I,\ n\in J.
  \end{equation}
  For every fixed $\delta_{\mathrm{sm}}>0$, set
  \[
    Y_1=\frac{d^{1+\delta_{\mathrm{sm}}}}{M},
    \qquad
    Y_2=\frac{d^{1+\delta_{\mathrm{sm}}}}{N},
\qquad\text{and}\qquad
\mathcal Y_i=\{y\in\mathbb{Z}:|y|\leq Y_i\}\quad(i=1,2).
  \]
  Then there exist absolutely bounded complex weights
$z_y\ll1 $ for $y\in\mathcal Y_1$
and $w_y\ll1 $ for $y\in\mathcal Y_2$, such that, for the function
  $\Theta:G_d\to\mathbb{C}$ defined by
  \begin{equation}\label{eq:theta}
    \Theta=\frac{1}{Y_1Y_2}
    \sum_{\substack{y_1\in\mathcal Y_1\\ y_2\in\mathcal Y_2}}
    z_{y_1}w_{y_2}
    \delta_{T^{\overline{w}y_1}ST^{y_2}},
  \end{equation}
  one has
  \begin{equation}
    \label{eq:completion-bound}
    \bigl\lVert K^{I,J,\circ}\bigr\rVert_{\mathrm{op}}
    \leq d^{1+2\delta_{\mathrm{sm}}}
      \bigl\lVert\widehat\Theta(\rho_d^{\circ})\bigr\rVert_{\mathrm{op}}
      +O_{\delta_{\mathrm{sm}}}(d^{-100}).
  \end{equation}
\end{theorem}

For the $\ell^2$-flattening argument in the next step, we will not use the bound of $\ell^2$-norm of $\Theta$ directly. Instead, we will first apply a standard $TT^{\ast}$/self-adjointization argument, which both provides a measure majorizing $|\Theta|$, and allows us to prove the anti-concentration property required for the $\ell^2$-flattening argument.

We first introduce some definitions.

\begin{definition}
  \label{def:convolution}
  Let $G$ be a finite group. For functions $f_1,f_2:G\to\mathbb{C}$,
  define the convolution $f_1*f_2:G\to\mathbb{C}$ and the inversion involution $\check{f_1}:G\to\mathbb{C}$ by
  \begin{equation}
    \label{eq:convolution}
    (f_1*f_2)(g)=\sum_{u\in G}f_1(u)f_2(u^{-1}g),
    \qquad
    \check f_1(g)=f_1(g^{-1}).
  \end{equation}
  For $L\geq1$, write $f_1^{*L}$ for the $L$-fold convolution power of
  $f_1$. Let $\operatorname{Prob}(G)$ denote the set of nonnegative
  functions $\mathfrak{m}:G\to\mathbb{R}$ satisfying
  $\sum_{g\in G}\mathfrak{m}(g)=1$. We use the $\ell^2$ norm
  \[
    \lVert f_1\rVert_2
    =\left(\sum_{g\in G}|f_1(g)|^2\right)^{1/2}.
  \]
  Thus $\operatorname{Prob}(G)$ is naturally identified with the space of
  probability measures on $G$, whose Fourier transforms are defined as in
  \eqref{eq:measure-transform}.
\end{definition}

\begin{lemma}
  \label{lem:spectral-transfer}
  Let $G$ be a finite group and let $\sigma:G\to U(V_\sigma)$ be an irreducible
  unitary representation.
Let $\theta:G\to\mathbb{C}$,
and let $\mathfrak{m}\in\operatorname{Prob}(G)$ and $C>0$ be such that
  \[
    |\theta(g)|\leq C\mathfrak{m}(g)\qquad(g\in G).
  \]
Put
  $\varpi=\mathfrak{m}*\check{\mathfrak{m}}$. Then, for every positive
  integer $L$,
  \begin{equation}
    \label{eq:spectral-transfer}
    \bigl\lVert\widehat\theta(\sigma)\bigr\rVert_{\mathrm{op}}^{2L}
    \leq C^{2L}
      \left(\frac{|G|}{\dim\sigma}\right)^{1/2}
      \bigl\lVert\varpi^{*L}\bigr\rVert_2.
  \end{equation}
\end{lemma}

{
\begin{proof}
Introduce the adjoint involution
\[
  \theta^\dagger(g):=\overline{\theta(g^{-1})},
  \qquad
  \zeta:=\theta*\theta^\dagger.
\]
With the convolution and Fourier conventions above, direct substitution
gives
\[
  \widehat{f_1*f_2}(\sigma)
  =\widehat f_1(\sigma)\widehat f_2(\sigma),
  \qquad
  \widehat{\theta^\dagger}(\sigma)
  =\widehat\theta(\sigma)^*.
\]
Here \(\widehat\theta(\sigma)^*=\sum_{g\in G}\overline{\theta(g)}\sigma(g^{-1})\)
denotes the Hermitian adjoint of the operator \(\widehat\theta(\sigma)\) on \(V_\sigma\).
Thus
\begin{equation}
  \widehat{\zeta^{*L}}(\sigma)=(\widehat\theta(\sigma)\widehat\theta(\sigma)^*)^{L}.
  \label{eq:fourier-product}
\end{equation}

The pointwise majorization of \(\theta\) implies
\[
 \begin{aligned}
  |\zeta(g)|
  &\leq \sum_{u\in G}|\theta(u)|\,|\theta(g^{-1}u)|\\
  &\leq C^2\sum_{u\in G}
      \mathfrak m(u)\mathfrak m(g^{-1}u)
   =C^2\varpi(g).
 \end{aligned}
\]
Since \(\varpi\) is nonnegative, induction under convolution gives
$|\zeta^{*L}(g)|\leq C^{2L}\varpi^{*L}(g)$ for each $g\in G$,
and hence
\begin{equation}  \label{eq:convolution-bound}
\|\zeta^{*L}\|_2\leq C^{2L}\|\varpi^{*L}\|_2.
\end{equation}

Because \(\widehat\theta(\sigma)\widehat\theta(\sigma)^*\) is positive semidefinite,
\[
 \|\widehat\theta(\sigma)\|_{\mathrm{op}}^{2L}
 =\|(\widehat\theta(\sigma)\widehat\theta(\sigma)^*)^{L}\|_{\mathrm{op}}
 \leq\bigl\|\widehat{\zeta^{*L}}(\sigma)\bigr\|_{\mathrm{HS}}.
\]
Now by the Plancherel identity (see e.g.\ \cite[Chapter~15, {p.~257}]{Terras1999}),
\begin{equation}
    \sum_{\rho\in\widehat G}(\dim\rho)
      \bigl\lVert\widehat{\zeta^{*L}}(\rho)\bigr\rVert_{\mathrm{HS}}^2
    =|G|\,\|\zeta^{*L}(g)\|_2^2,
\end{equation}
where $\widehat G$ is a complete set of irreducible representations of $G$ up to isomorphism.
Keeping only the \(\sigma\)-term yields
\[
 \bigl\|\widehat{\zeta^{*L}}(\sigma)\bigr\|_{\mathrm{HS}}
 \leq
 \left(\frac{|G|}{\dim\sigma}\right)^{1/2}
 \|\zeta^{*L}\|_2.
\]
Combining this inequality with
\eqref{eq:convolution-bound} proves
\eqref{eq:spectral-transfer}.
\end{proof}
}

\begin{corollary}   \label{cor:spectral-bound}
  Under the hypotheses and notation of
  Theorem~\ref{thm:sifted-completion},
  suppose that $|\Theta(g)|\leq C\mathfrak m(g)$ for all $g\in G_d$,
  for some $\mathfrak m\in\operatorname{Prob}(G_d)$ and some $C>0$.
  Put $\varpi=\mathfrak m*\check{\mathfrak m}$. Then, for every
  positive integer $L$,
  \begin{equation}
    \label{eq:spectral-bound}
    \bigl\lVert K^{I,J,\circ}\bigr\rVert_{\mathrm{op}}
    \ll_{\delta_{\mathrm{sm}}}
    C d^{1+2\delta_{\mathrm{sm}}+\frac{1+o(1)}{2L}}
      \bigl\lVert\varpi^{*L}\bigr\rVert_2^{\frac{1}{2L}}+d^{-100}.
  \end{equation}
\end{corollary}

\begin{proof}
For each irreducible component $\sigma$ of $\rho_d^{\circ}$,
we have by
Lemma \ref{lem:spectral-transfer}
combined with \eqref{eq:dimension-bound} and the fact that$|G_d|\leq d^3$,
\begin{align*}
\bigl\lVert\widehat\Theta(\sigma)\bigr\rVert_{\mathrm{op}}^{2L}
\ll C^{2L} d^{1+o(1)} \bigl\lVert\varpi^{*L}\bigr\rVert_2.
\end{align*}
Hence $\bigl\lVert\widehat\Theta(\sigma)\bigr\rVert_{\mathrm{op}}
\ll C d^{\frac{1+o(1)}{2L}} \bigl\lVert\varpi^{*L}\bigr\rVert_2^{\frac1{2L}}$.
Now $\bigl\lVert\widehat\Theta(\rho_d^{\circ})\bigr\rVert_{\mathrm{op}}$
equals the maximum of
$\bigl\lVert\widehat\Theta(\sigma)\bigr\rVert_{\mathrm{op}}$
as $\sigma$ runs over all irreducible components of $\rho_d^{\circ}$
(see, e.g., \cite[Lemma~3.12]{Pascadi2025NonAbelian}); hence we also have
\begin{align*}
\bigl\lVert\widehat\Theta(\rho_d^{\circ})\bigr\rVert_{\mathrm{op}}
\ll C d^{\frac{1+o(1)}{2L}} \bigl\lVert\varpi^{*L}\bigr\rVert_2^{\frac1{2L}}.
\end{align*}
Combining this with the bound \eqref{eq:completion-bound}
in Theorem \ref{thm:sifted-completion},
we obtain \eqref{eq:spectral-bound}.
\end{proof}

In view of Corollary \ref{cor:spectral-bound},
our goal is now to obtain a power saving bound on $\bigl\lVert\varpi^{*L}\bigr\rVert_2$.

\subsection{Zhang's flattening theorem}
Using the uniform boundedness of the weights of $\Theta$ in
\eqref{eq:theta}, it is easy to construct a majorant probability
measure $\mathfrak{m}$ on $G_d$
satisfying the assumption of Corollary \ref{cor:spectral-bound}.
The goal of this section is to show that
the associated symmetric measure
$\varpi=\mathfrak{m}*\check{\mathfrak{m}}$ satisfies the hypotheses of the
following $\ell^2$-flattening theorem. The resulting power saving can then be
transferred to the sifted Kloosterman in \eqref{eq:sifted-matrix}
matrix via the Corollary \ref{cor:spectral-bound}.

Let us call a
matrix $h\in\operatorname{Mat}_2(\mathbb{Z}/d\mathbb{Z})$
\emph{admissible} if $h\not\equiv0\pmod p$ for every prime $p\mid d$.

\begin{theorem}\cite[Theorem~2.4]{Zhang2026Expansion}
  \label{thm:flattening}
  For every $\gamma,\kappa>0$, there exist
  {$\omega=\omega(\gamma,\kappa)>0$,
  $\delta_{\mathrm Z}=\delta_{\mathrm Z}(\gamma,\kappa)>0$
  and an integer $d_0=d_0(\gamma,\kappa)\ge 1$},
  such that the following holds for {every $d\ge d_0$ and every
  $\varpi\in\operatorname{Prob}(G_d)$}. Suppose
  that
  \[
    \lVert\varpi\rVert_2>d^{-3/2+\gamma}.
  \]
  Assume that, for every admissible matrix
  $h\in\operatorname{Mat}_2(\mathbb{Z}/d\mathbb{Z})$, every   divisor $d_1\mid d$ with $d_1>d^\omega$, and every
  $z\in\mathbb{Z}/d_1\mathbb{Z}$,
  \begin{equation}
    \label{eq:trace-condition}
    \varpi\{x\in G_d:\operatorname{Tr}(hx)\equiv z\pmod{d_1}\}
    <{d_1}^{-\kappa}.
  \end{equation}
  Then
  \begin{equation}
    \label{eq:flattening}
    \lVert\varpi*\varpi\rVert_2<d^{-\delta_{\mathrm Z}}\lVert\varpi\rVert_2.
  \end{equation}
\end{theorem}

Note that condition~\eqref{eq:trace-condition}
is preserved when $\varpi$ is convolved on either side with an
arbitrary probability measure on $G_d$.
Indeed, this follows from the cyclic invariance of the
trace and the fact that, for every admissible matrix $h$
and every $g\in G_d$, both $gh$ and $hg$ are admissible.

The construction of the majorant measure $\mathfrak{m}$ mentioned above is as follows.
For $s,t\in\mathbb{Z}/d\mathbb{Z}$, put
\begin{equation}
  \label{eq:generators}
  A(s,t)=T^sST^t
  =\begin{pmatrix}s&st-1\\1&t\end{pmatrix}\in G_d.
\end{equation}
Given any $Y_1,Y_2\geq1$, we write
\begin{align*}
\mathcal{Y}_1  =\{y\in\mathbb{Z}:|y|\leq Y_1\}
\qquad\text{and}\qquad
\mathcal{Y}_2  =\{y\in\mathbb{Z}:|y|\leq Y_2\},
\end{align*}
as in the statement of Theorem~\ref{thm:sifted-completion}.
Given also a fixed unit $w\in U_d$, let $\mathfrak{m}$ be the push-forward measure on $G_d$ of the uniform probability measure on
$\mathcal{Y}_1\times\mathcal{Y}_2$ under
the map $(y_1,y_2)\mapsto A(\overline{w}y_1,y_2)$.
If $Y_1$ and $Y_2$ are chosen as in Theorem \ref{thm:sifted-completion},
it follows from \eqref{eq:theta},
\(|\mathcal Y_1||\mathcal Y_2|\asymp Y_1Y_2\),
and the fact that the weights
$z_y$ and $w_y$ are uniformly bounded,
that a
pointwise bound
\begin{align}\label{eq:theta-bound}
|\Theta(g)|\leq C\mathfrak{m}(g)
\end{align}
with an absolute constant $C>0$
holds as required in
Corollary \ref{cor:spectral-bound}.

\begin{remark}
  The measure $\mathfrak{m}$ cannot be used directly in Zhang's
  theorem due to an obvious trace-fibre concentration. Indeed, if
  \[
    E_{12}=\begin{pmatrix}0&1\\0&0\end{pmatrix},
  \]
  then every matrix $A(s,t)$ in
  \eqref{eq:generators}
  lies on the same trace hyperplane,
  \[
    \operatorname{Tr}\!\left(E_{12}A(s,t)\right)=1.
  \]
The symmetrization avoids this trace-hyperplane
  concentration.
\end{remark}

\begin{lemma}
  \label{lem:trace-concentration}
Given any $\eta>0$, there exist $\kappa>0$ and $D_0\geq 1$ such that the following holds.
For any integer $d\geq1$ and $w\in U_d$,
and any real numbers $Y_1,Y_2\geq1$ with $Y_*:=\min(Y_1,Y_2)\geq d^{\eta}$,
if $\mathfrak{m}$ is the push-forward measure on $G_d$ of the uniform probability measure on
$\mathcal{Y}_1\times\mathcal{Y}_2$ under $(y_1,y_2)\longmapsto A(\overline{w}y_1,y_2)$,
and if $\varpi=\mathfrak{m}*\check{\mathfrak{m}}$,
then for every $d_1\geq D_0$ dividing $d$, every admissible
$h\in\operatorname{Mat}_2(\mathbb{Z}/d\mathbb{Z})$, and every $z\in\mathbb{Z}/d_1\mathbb{Z}$,
  \begin{equation}
    \label{eq:trace-concentration}
    \varpi\!\left\{x\in G_d:
      \operatorname{Tr}(hx)\equiv z\pmod{d_1}
    \right\}
    <d_1^{-\kappa}.
  \end{equation}
\end{lemma}

\begin{proof}[Proof of Lemma~\ref{lem:trace-concentration}]
We may assume that $0<\eta\leq1$, since the assertion for $\eta>1$ follows from that for $\eta=1$. Fix $d_1\mid d$, an admissible matrix $h$, and $z\in\mathbb Z/d_1\mathbb Z$.
Let $(s,t)$ and $(s',t')$ be independent copies of the random pair obtained
from the uniform probability measure on
$\mathcal{Y}_1\times\mathcal{Y}_2$ by the map
$(y_1,y_2)\mapsto(\overline{w}y_1,y_2)$. Then the random matrix
\[
  X=A(s,t)A(s',t')^{-1}
\]
has law $\varpi=\mathfrak{m}*\check{\mathfrak{m}}$. Put $\Delta=t-t'$.
Direct multiplication gives
\begin{equation}
  \label{eq:relative-matrix}
  A(s,t)A(s',t')^{-1}
  =
  \begin{pmatrix}
    1-s\Delta & s-s'+ss'\Delta\\
    -\Delta   & 1+s'\Delta
  \end{pmatrix}.
\end{equation}
If
\[
  h=\begin{pmatrix}
    h_1&h_2\\
    h_3&h_4
  \end{pmatrix},
\]
define
\begin{equation}
  \label{eq:bilinear-polynomial}
  L_h(s,s')=(h_3s+h_4)s'-(h_1s+h_2).
\end{equation}
Taking the trace after left multiplication by $h$ yields
\begin{equation}
  \label{eq:trace-polynomial}
  \operatorname{Tr}\!\left(hA(s,t)A(s',t')^{-1}\right)
  =h_1+h_4+h_3(s-s')+\Delta L_h(s,s').
\end{equation}
Therefore, for every divisor $r\mid d_1$ and every residue
$z\in\mathbb{Z}/d_1\mathbb{Z}$,
\begin{align}
  \label{eq:trace-probability}
\varpi\{x\in G_d:\operatorname{Tr}(hx)\equiv z\pmod{d_1}\}
 \leq \varpi\{x\in G_d:\operatorname{Tr}(hx)\equiv z\pmod r\}
\hspace{30pt}
\\\notag
    =
\mathbb{P}\!\bigl(
      h_1+h_4+h_3(s-s')
      +\Delta L_h(s,s')\equiv z\pmod r
    \bigr),
\end{align}
where $\mathbb{P}$ is the
law of the random variables $(s,t)$ and $(s',t')$ introduced above.

We will bound the probability on the right for a suitably chosen divisor $r$ of $d_1$. The following lemma gives the estimates we need, for arbitrary moduli $r\leq Y_*$ and for primes $r\geq Y_*$.

\begin{lemma}
\label{lem:root-counts}
Let $h\in\operatorname{Mat}_2(\mathbb Z/d\mathbb Z)$ be admissible, let $r\mid d$, and recall that $\tau(n)$ denotes the number of divisors of $n$. Then, for every $\ell\mid r$,
\begin{equation}
\label{eq:bilinear-roots}
\#\{(s,s')\bmod\ell:L_h(s,s')\equiv0\pmod\ell\}\leq \ell\tau(\ell).
\end{equation}
Moreover, for every residue class $z\bmod r$,
\begin{equation}
\label{eq:trace-roots}
\begin{aligned}
\#\bigl\{(s,s',\Delta)\bmod r:\;&h_1+h_4+h_3(s-s')\\
&+\Delta L_h(s,s')\equiv z\pmod r\bigr\}\leq r^2\tau(r)^2.
\end{aligned}
\end{equation}
With respect to the probability measure $\mathbb P$ introduced above, if $r\leq Y_*$, then
\begin{equation}
\label{eq:composite-trace}
\mathbb P\!\left(h_1+h_4+h_3(s-s')+\Delta L_h(s,s')\equiv z\pmod r\right)\leq \frac{8\tau(r)^2}{r}.
\end{equation}
Finally, if $r$ is prime and $r\geq Y_*$, then
\begin{equation}
\label{eq:prime-trace}
\mathbb P\!\left(h_1+h_4+h_3(s-s')+\Delta L_h(s,s')\equiv z\pmod r\right)\leq \frac 6{Y_*}.
\end{equation}
\end{lemma}
\begin{proof}
By the Chinese remainder theorem, both sides of \eqref{eq:bilinear-roots} are multiplicative functions of $\ell$; hence it suffices to prove \eqref{eq:bilinear-roots} when $\ell$ is a prime power, say $\ell=p^k$. For each $s\bmod p^k$, the number of $s'\bmod p^k$ satisfying $L_h(s,s')\equiv0\pmod{p^k}$ is at most $\gcd(h_3s+h_4,p^k)$; hence the left hand side of \eqref{eq:bilinear-roots} is bounded above by
\begin{equation}
\label{eq:gcd-sum}
\sum_{s\bmod p^k}\gcd(h_3s+h_4,p^k).
\end{equation}
If $h_3$ is a unit modulo $p$, then $h_3s+h_4$ runs through all residue classes modulo $p^k$, so that the last sum equals
\[
\sum_{u\bmod p^k}\gcd(u,p^k)\leq(k+1)p^k=p^k\tau(p^k),
\]
and so \eqref{eq:bilinear-roots} holds. If $p\mid h_3$ but $h_4$ is a unit modulo $p$, then each term in \eqref{eq:gcd-sum} equals $1$, so that \eqref{eq:bilinear-roots} again holds.

Finally, suppose that $p\mid h_3,h_4$. Since $h$ is admissible, either $h_1$ or $h_2$ is a unit modulo $p$. Rewriting
\[
L_h(s,s')=(h_3s'-h_1)s+(h_4s'-h_2),
\]
we see that if $h_1$ is a unit modulo $p$, then for each $s'\bmod p^k$ there is exactly one $s\bmod p^k$ satisfying $L_h(s,s')\equiv0\pmod{p^k}$. If $p\mid h_1$, then $h_2$ is a unit modulo $p$ and $L_h(s,s')\not\equiv0\pmod p$ for all $s,s'$. Hence \eqref{eq:bilinear-roots} holds in all cases.

Next we prove \eqref{eq:trace-roots}. For fixed $s,s'\bmod r$, the number of $\Delta\bmod r$ satisfying the congruence relation in \eqref{eq:trace-roots} is at most $\gcd(L_h(s,s'),r)$. Hence the left hand side of \eqref{eq:trace-roots} is bounded above by
\begin{equation}
\label{eq:double-gcd-sum}
\begin{aligned}
\sum_{s,s'\bmod r}\gcd(L_h(s,s'),r)
=\sum_{\ell\mid r}\varphi(\ell)\,\#\{(s,s')\bmod r:L_h(s,s')\equiv0\pmod\ell\},
\end{aligned}
\end{equation}
where the last equality follows by using the formula
\[
\gcd(u,r)=\sum_{\ell\mid\gcd(u,r)}\varphi(\ell)=\sum_{\ell\mid r}\varphi(\ell)\,\mathbf 1_{\ell\mid u}
\]
and then changing the order of summation. It follows from \eqref{eq:bilinear-roots} that the sum in \eqref{eq:double-gcd-sum} is bounded above by
\[
\sum_{\ell\mid r}\varphi(\ell)\left(\frac r\ell\right)^2\ell\tau(\ell)\leq r^2\sum_{\ell\mid r}\tau(\ell)\leq r^2\tau(r)^2.
\]
This proves \eqref{eq:trace-roots}.

To prove \eqref{eq:composite-trace} and \eqref{eq:prime-trace}, we first note that the reduction modulo $r$ of the uniform measure on $\mathcal Y_i$ has atoms of mass at most $1/r+1/Y_i$. Since multiplication by the unit $\overline{w}$ permutes the residue classes modulo $r$, and convolution does not increase the largest atom,
\begin{equation}
\label{eq:trace-atom}
\text{the laws of $s,s',\Delta$ modulo $r$ all have atoms of mass at most }\:
\frac1r+\frac1{Y_*}.
\end{equation}
Furthermore, $s,s',\Delta$ are mutually independent.

If $r\leq Y_*$, then by \eqref{eq:trace-atom} and independence, every triple of residue classes $(s,s',\Delta)\bmod r$ has probability at most $(2/r)^3$. Hence, by \eqref{eq:trace-roots},
\[
\begin{aligned}
\mathbb P\!\left(h_1+h_4+h_3(s-s')+\Delta L_h(s,s')\equiv z\pmod r\right)
\leq\left(\frac2r\right)^3r^2\tau(r)^2=\frac{8\tau(r)^2}{r}.
\end{aligned}
\]
This proves \eqref{eq:composite-trace}.

Finally, suppose that $r$ is prime and $r\geq Y_*$. By \eqref{eq:trace-atom} and independence, any event which, upon fixing two of the variables $s,s',\Delta$ modulo $r$, allows at most one residue class for the remaining variable has probability at most $2/Y_*$.

In particular, the probability that the trace congruence holds and $L_h(s,s')\not\equiv0\pmod r$ is at most $2/Y_*$, since for each such pair $s,s'$ the trace congruence determines $\Delta\bmod r$ uniquely.

It remains to bound $\mathbb P(L_h(s,s')\equiv0\pmod r)$. Suppose first that $(h_3,h_4)\not\equiv(0,0)\pmod r$. Then the congruence $h_3s+h_4\equiv0\pmod r$ allows at most one residue class for $s$, while for each $s$ not satisfying this congruence, the congruence $L_h(s,s')\equiv0\pmod r$ determines $s'\bmod r$ uniquely. Hence
\[
\mathbb P(L_h(s,s')\equiv0\pmod r)\leq \frac4{Y_*}.
\]
If instead $(h_3,h_4)\equiv(0,0)\pmod r$, then by admissibility, $(h_1,h_2)\not\equiv(0,0)\pmod r$. In this case
\[
L_h(s,s')\equiv-(h_1s+h_2)\pmod r,
\]
so that $L_h(s,s')\equiv0\pmod r$ allows at most one residue class for $s$, and hence has probability at most $2/Y_*$.

Combining these estimates gives \eqref{eq:prime-trace}.
\end{proof}

We now choose a divisor $r\mid d_1$ to which one of the two
probability estimates applies.

\noindent\emph{Case 1.}
Suppose that there is a prime $p\mid d_1$ with $p\geq Y_*$.
Applying
\eqref{eq:prime-trace}
with $r=p$ in
\eqref{eq:trace-probability},
we obtain
\[
\varpi\{x\in G_d:\operatorname{Tr}(hx)\equiv z\pmod{d_1}\}
\leq 6Y_*^{-1}\leq 6d^{-\eta}\leq 6d_1^{-\eta}.
\]

\noindent\emph{Case 2.}
Suppose that every prime factor of $d_1$ is smaller than $Y_*$.
We claim that there is a divisor $r\mid d_1$ with
\[
d_1^{\eta/2}\leq r\leq Y_*.
\]
Indeed, if some prime factor $p$ of $d_1$ satisfies
$p\geq d_1^{\eta/2}$, we take $r=p$.
Otherwise, multiplying the prime factors of $d_1$, with
multiplicity, until the product first reaches or exceeds
$d_1^{\eta/2}$ gives a divisor $r\mid d_1$ satisfying
\[
d_1^{\eta/2}\leq r<d_1^\eta\leq d^\eta\leq Y_*.
\]
Applying
\eqref{eq:composite-trace}
with this choice of $r$ in
\eqref{eq:trace-probability},
we obtain
\[
\varpi\{x\in G_d:\operatorname{Tr}(hx)\equiv z\pmod{d_1}\}
\leq \frac{8\tau(r)^2}{r}
< r^{-1/2}\leq d_1^{-\eta/4},
\]
provided $d_1$ is sufficiently large in terms of $\eta$,
since $\tau(r)=r^{o(1)}$.

Combining the two cases, we see that
\eqref{eq:trace-concentration}
holds with $\kappa=\eta/4$, provided $D_0$ is chosen
sufficiently large in terms of $\eta$.
This completes the proof of Lemma \ref{lem:trace-concentration}.
\end{proof}

\subsection{Concluding the proof}
\label{sec:conclusion}

We will now complete the proof of Theorem \ref{thm:primitive-pairs}. The key step is to apply the $\ell^2$-flattening
Theorem~\ref{thm:flattening} iteratively
to the measure $\varpi=\mathfrak{m}*\check{\mathfrak{m}}$ and its convolution powers, where
$\mathfrak{m}$ majorizes $|\Theta|$.
This leads to the following bound on the modified Kloosterman sum matrix
$K^{I,J,\circ}$ defined in \eqref{eq:sifted-matrix}.

\begin{theorem}   \label{thm:sifted-contraction}
For every \(\eta>0\), there exists
  \(\delta=\delta(\eta)>0\) with the following property.
Let $d\geq1$, let $I,J\subset\mathbb{Z}/d\mathbb{Z}$ be translated intervals of lengths $|I|,|J|\leq d^{1-\eta}$,
  and let \(w\in U_d\).  Then for the sifted Kloosterman sum matrix $K^{I,J,\circ}$ defined in \eqref{eq:sifted-matrix}, we have
  \begin{equation}
    \label{eq:sifted-contraction}
    \bigl\lVert K^{I,J,\circ}\bigr\rVert_{\mathrm{op}}
    \ll_{\eta}d^{1-\delta}.
  \end{equation}
\end{theorem}

\begin{proof}
Fix \(\eta>0\) and \(\gamma=1/4\).  Let
\(\kappa=\kappa(\eta)>0\) and \(D_0=D_0(\eta)\geq1\) be as in
Lemma~\ref{lem:trace-concentration},
and let \(\omega,\delta_{\mathrm Z}>0\) be the constants in
Theorem~\ref{thm:flattening}
for the given values of \(\gamma\) and \(\kappa\). Let
\[
 J_0:=\left\lceil\frac{3/2-\gamma}{\delta_{\mathrm Z}}\right\rceil,
 \qquad L_0:=2^{J_0},
\]
and choose
\[
 \delta:=\frac{1/2-\gamma}{8L_0}=\frac1{32L_0},
 \qquad
 \delta_{\mathrm{sm}}:=\frac{\delta}{2}=\frac1{64L_0}.
\]
These parameters depend only on \(\eta\). We may assume
that \(d\) is sufficiently large in terms of \(\eta\), in particular
that \(d^\omega\geq D_0\).

Put $M=|I|$ and $N=|J|$. If $MN=0$, there is nothing to prove.
Thus we may assume $M,N\geq1$.
Let $\Theta$ be as in
Theorem~\ref{thm:sifted-completion},
with $\delta_{\mathrm{sm}}$ as above.
Recall that
\[
 Y_1=\frac{d^{1+\delta_{\mathrm{sm}}}}{M},
 \qquad
 Y_2=\frac{d^{1+\delta_{\mathrm{sm}}}}{N}.
\]
Since $M,N\leq d^{1-\eta}$, we have
\begin{equation}
  \min(Y_1,Y_2)\geq d^{\eta+\delta_{\mathrm{sm}}}\geq d^{\eta}.
  \label{eq:shift-bound}
\end{equation}

For these choices of $Y_1,Y_2$, and for the given $w\in U_d$,
let \(\mathfrak m\in\operatorname{Prob}(G_d)\) be the majorant measure
constructed just below the statement of Theorem \ref{thm:flattening}.
By \eqref{eq:theta-bound}, there is an absolute
constant \(C_1\) such that
\begin{equation}
  |\Theta(g)|\leq C_1\mathfrak m(g)
  \qquad(g\in G_d).
  \label{eq:theta-majorant}
\end{equation}
Define
\[
 \varpi_0:=\mathfrak m*\check{\mathfrak m},
 \qquad
 \varpi_j:=\varpi_0^{*2^j}\quad(j\geq0).
\]

By \eqref{eq:shift-bound} and
Lemma~\ref{lem:trace-concentration},
the measure \(\varpi_0\) satisfies
\eqref{eq:trace-concentration}
for every divisor \(d_1\mid d\) with \(d_1\geq D_0\).
Since \(d^\omega\geq D_0\), it follows that \(\varpi_0\) satisfies the
trace-hyperplane condition
\eqref{eq:trace-condition}
with the above choices of \(\kappa\) and \(\omega\).
We have noted that the condition \eqref{eq:trace-condition}
is preserved when $\varpi$ is convolved with an arbitrary probability measure;
hence every \(\varpi_j\) satisfies the same condition.  Thus, whenever
\(\|\varpi_j\|_2>d^{-3/2+\gamma}\), Theorem \ref{thm:flattening} gives
\[
 \|\varpi_{j+1}\|_2\leq d^{-\delta_{\mathrm Z}}\|\varpi_j\|_2.
\]
On the other hand, Young's inequality gives
\(\|\varpi_{j+1}\|_2\leq\|\varpi_j\|_2\), since \(\varpi_j\) is a
probability measure.  If the scale \(d^{-3/2+\gamma}\) is reached before
the \(J_0\)-th iteration, it is therefore preserved in all subsequent
iterations.  Otherwise, using \(\|\varpi_0\|_2\leq\|\varpi_0\|_1=1\),
we obtain
\[
 \|\varpi_{J_0}\|_2\leq d^{-J_0\delta_{\mathrm Z}}
 \leq d^{-3/2+\gamma}.
\]
In either case,
\begin{equation}
 \|\varpi_0^{*L_0}\|_2\leq d^{-3/2+\gamma}.
 \label{eq:convolution-flattening}
\end{equation}

Applying Corollary~\ref{cor:spectral-bound}
with \(C=C_1\) and \(L=L_0\), and using
\eqref{eq:theta-majorant} and
\eqref{eq:convolution-flattening}, we obtain
\[
 \begin{aligned}
 \|K^{I,J,\circ}\|_{\mathrm{op}}
 &\ll_{\eta}
 d^{1+2\delta_{\mathrm{sm}}+\frac{1+o(1)}{2L_0}}
 \left(d^{-3/2+\gamma}\right)^{1/(2L_0)}+d^{-100}\\
 &= O_\eta\left(d^{1-3\delta+\frac{o(1)}{2L_0}}+d^{-100}\right)
 \ll_\eta d^{1-\delta},
 \end{aligned}
\]
for all sufficiently large \(d\) in terms of \(\eta\), by our choices
of \(\delta\) and \(\delta_{\mathrm{sm}}\).
This proves
\eqref{eq:sifted-contraction}.
The finitely many small moduli are absorbed into the implied constant.
\end{proof}

\begin{proof}[Proof of
Theorem~\ref{thm:primitive-pairs}]
Let $d\geq1$ be given, and write $d=d_1d_2$ with $d_1$
square-free, $d_2$ square-full, and $(d_1,d_2)=1$, as in
Theorem~\ref{thm:sifted-completion}.
Let
\[
 K^{\mathrm{prim}}
 :=\left(
   S_d(wu,v)\mathbf1_{(u,v,d)=1}
   \right)_{u\in I_d,\ v\in J_d}.
\]
For each divisor $q\mid d_1$, define
\[
 I_q:=\{u\in I_d:(u,d_1)=q\},
 \qquad
 J_q:=\{v\in J_d:(v,q)=1\}.
\]
Then we have the disjoint decomposition
\[
 \{(u,v)\in I_d\times J_d:(u,v,d_1)=1\}
 =\bigsqcup_{q\mid d_1} I_q\times J_q.
\]
Recall that the sifted Kloosterman matrix in
\eqref{eq:sifted-matrix} vanishes whenever
$(u,v,d_2)>1$, and that $\nu_1=1$.
Hence, letting $P_{I_q}$ and $P_{J_q}$ denote the
orthogonal projections in $\ell^2(I_d)$ and $\ell^2(J_d)$
onto the coordinate subspaces corresponding to $I_q$
and $J_q$, respectively, we have
\begin{equation}
 K^{\mathrm{prim}}
 =\sum_{q\mid d_1}P_{I_q}K^{I_d,J_d,\circ}P_{J_q}.
 \label{eq:local-decomposition}
\end{equation}
Since the projections have operator norm at most one,
Theorem~\ref{thm:sifted-contraction}
gives, with some $\delta=\delta(\eta)>0$,
\begin{equation}
 \label{eq:restricted-norm}
 \left\|P_{I_q}K^{I_d,J_d,\circ}P_{J_q}\right\|_{\mathrm{op}}
 \leq \left\|K^{I_d,J_d,\circ}\right\|_{\mathrm{op}}
 \ll_\eta d^{1-\delta}.
\end{equation}
Using the triangle inequality and the standard bound
$\tau(d_1)\ll_\xi d^\xi$ for every $\xi>0$, we obtain
\[
 \|K^{\mathrm{prim}}\|_{\mathrm{op}}
 \ll_\eta \tau(d_1)d^{1-\delta}
 \ll_\eta d^{1-\delta/2}.
\]
Finally, Cauchy--Schwarz gives
\[
 \left|
 \sum_{\substack{u\in I_d,\ v\in J_d\\(u,v,d)=1}}
  \alpha_u\beta_vS_d(wu,v)
 \right|
 \leq
 \|K^{\mathrm{prim}}\|_{\mathrm{op}}
 \|\alpha\|_2\|\beta\|_2.
\]
This proves
\eqref{eq:primitive-pair-bound}
with $\delta_0(\eta)=\delta(\eta)/2$.
\end{proof}

\section{Appendix}
\label{app:converging-together}

{
Recall that for a locally finite point measure \(\nu\) and \(f\in C_c(E)\), we write
\[
  \langle \nu,f\rangle:=\int_E f\,d\nu.
\]
The following lemma supplies the detailed converging-together argument
used to obtain \eqref{eq:half-limit}
in the proof of Theorem~\ref{thm:poisson-halves}.  In that
application,
\[
  b=\frac12,\qquad n=Q,\qquad
  \xi_Q=\Xi_Q^\sigma,\qquad
  \xi=\PPP\!\left(\zeta(2)^{-1}\,dT\,dv\right).
\]

\begin{lemma}
  \label{lem:converging-together}
  Let \(b>0\), let \(E=[0,b]\times\mathbb R\), and let
  \(\xi_n,\xi\) be random locally finite point measures on \(E\).  For
  \(\eta\in(0,b)\) and \(M>0\), put
  \[
    E_\eta=[0,b-\eta]\times\mathbb R,\qquad
    D_{\eta,M}=[b-\eta,b]\times[-M,M].
  \]
  Suppose that, for every fixed \(\eta\in(0,b)\),
  \begin{equation}
    \label{eq:restricted-limit}
    \left.\xi_n\right|_{E_\eta}
    \xRightarrow[n\to\infty]{\,\mathrm{vague}\,}
    \left.\xi\right|_{E_\eta},
  \end{equation}
  and that, for every \(M>0\),
  \begin{align}
    \lim_{\eta\downarrow0}\limsup_{n\to\infty}
      \mathbb P\bigl(\xi_n(D_{\eta,M})>0\bigr)&=0,
      \label{eq:prelimit-hit}\\
    \lim_{\eta\downarrow0}
      \mathbb P\bigl(\xi(D_{\eta,M})>0\bigr)&=0.
      \label{eq:limit-hit}
  \end{align}
  Then
  \[
    \xi_n\xRightarrow[n\to\infty]{\,\mathrm{vague}\,}\xi
    \qquad\text{on }E.
  \]
\end{lemma}

\begin{proof}
Fix \(f\in C_c(E)\), and choose \(M>0\) such that the second-coordinate
projection of \(\operatorname{supp}f\) is contained in \([-M,M]\).
For \(0<\eta<b/2\), choose a continuous function
\(\chi_\eta:[0,b]\to[0,1]\) which equals \(1\) on
\([0,b-2\eta]\) and \(0\) on \([b-\eta,b]\), and define
\[
  f_\eta(T,v):=f(T,v)\chi_\eta(T).
\]
Since \(f_\eta\) is supported in \(E_\eta\), the assumed vague
convergence in distribution \eqref{eq:restricted-limit} and the continuous-mapping theorem give
\begin{equation}
  \langle\xi_n,f_\eta\rangle
  \xRightarrow[n\to\infty]{}
  \langle\xi,f_\eta\rangle.
  \label{eq:cutoff-integrals}
\end{equation}
Moreover,
\[
  \{\langle\xi_n,f\rangle\neq\langle\xi_n,f_\eta\rangle\}
  \subseteq\{\xi_n(D_{2\eta,M})>0\},
\]
and the analogous inclusion holds with \(\xi\) in place of \(\xi_n\).
Consequently by \eqref{eq:prelimit-hit} and \eqref{eq:limit-hit}, for every \(\varepsilon>0\),
\begin{align}
  \lim_{\eta\downarrow0}\limsup_{n\to\infty}
  \mathbb P\!\left(
    |\langle\xi_n,f\rangle-\langle\xi_n,f_\eta\rangle|>\varepsilon
  \right)&=0,
  \label{eq:prelimit-error}\\
  \lim_{\eta\downarrow0}
  \mathbb P\!\left(
    |\langle\xi,f\rangle-\langle\xi,f_\eta\rangle|>\varepsilon
  \right)&=0.
  \label{eq:limit-error}
\end{align}

Let \(H:\mathbb R\to\mathbb R\) be a bounded Lipschitz function. For every
\(\varepsilon>0\), we have
\[
  \begin{aligned}
  &\bigl|\mathbb E H(\langle\xi_n,f\rangle)
    -\mathbb E H(\langle\xi_n,f_\eta\rangle)\bigr|\\
  &\qquad\leq \operatorname{Lip}(H)\varepsilon
    +2\|H\|_\infty
      \mathbb P\bigl(|\langle\xi_n,f\rangle-\langle\xi_n,f_\eta\rangle|>\varepsilon\bigr),
  \end{aligned}
\]
and the same bound holds for \(\langle\xi,f\rangle\) and \(\langle\xi,f_\eta\rangle\). By
\eqref{eq:cutoff-integrals},
\[
  \mathbb E H(\langle\xi_n,f_\eta\rangle)\longrightarrow\mathbb E H(\langle\xi,f_\eta\rangle)
  \qquad(n\to\infty)
\]
for every fixed \(\eta\). By letting first
\(n\to\infty\), then \(\eta\downarrow0\), and finally
\(\varepsilon\downarrow0\), we get from
\eqref{eq:prelimit-error}--\eqref{eq:limit-error} that
\[
  \mathbb E H(\langle\xi_n,f\rangle)\longrightarrow\mathbb E H(\langle\xi,f\rangle).
\]
By the bounded-Lipschitz criterion, we conclude that
\begin{equation}
  \langle\xi_n,f\rangle\Rightarrow\langle\xi,f\rangle
  \qquad\text{for every }f\in C_c(E).
  \label{eq:test-function-limit}
\end{equation}

This is already an equivalent definition that \(\xi_n\Rightarrow\xi\) vaguely in distribution. A more standard argument using the Laplace functionals is now straightforward. For
\(f\in C_c^+(E)\), both integrals in
\eqref{eq:test-function-limit} are
nonnegative, and the function \(x\mapsto e^{-x}\) belongs to
\(C_b([0,\infty))\). Hence the continuous-mapping theorem and
\eqref{eq:test-function-limit} give the
Laplace-functional convergence
\[
  \mathbb E e^{-\langle\xi_n,f\rangle}
  \longrightarrow
  \mathbb E e^{-\langle\xi,f\rangle}
\]
for every \(f\in C_c^+(E)\). This is the standard
Laplace-functional characterization of vague
convergence for random locally finite measures. Hence
\(\xi_n\Rightarrow\xi\) vaguely.
\end{proof}
}

\bibliographystyle{alpha}
\bibliography{references}

\bigskip
\begin{samepage}
\small\raggedright
\textsc{Daniel El-Baz}\\
Grazer Wechselseitige Versicherung AG (GRAWE), Graz, Austria\\
\emph{Email:} \href{mailto:daniel.elbaz.88@gmail.com}{\nolinkurl{daniel.elbaz.88@gmail.com}}\par
\medskip
\textsc{Andreas Str\"ombergsson}\\
Department of Mathematics, Uppsala University, Box 524, SE-751 20 Uppsala, Sweden\\
\emph{Email:} \href{mailto:andreas.strombergsson@math.uu.se}{\nolinkurl{andreas.strombergsson@math.uu.se}}\par
\medskip
\textsc{Hao Wu}\\
Institute of Analysis and Number Theory, Graz University of Technology\\
Kopernikusgasse 24/II, 8010 Graz, Austria\\
\emph{Email:} \href{mailto:hao.wu@tugraz.at}{\nolinkurl{hao.wu@tugraz.at}}\par
\end{samepage}

\end{document}